\documentclass[11pt,letterpaper]{article}
\usepackage[
  left=1.13in,right=1.13in,top=1.06in,bottom=1.10in,
  headheight=15pt,headsep=17pt,footskip=27pt
]{geometry}
\usepackage[T1]{fontenc}
\usepackage{lmodern}
\usepackage{microtype}

\usepackage{amsmath,amssymb,amsthm,mathtools}
\usepackage{enumitem}
\usepackage{fancyhdr}
\usepackage{xcolor}
\usepackage{hyperref}
\usepackage{amscd}

\hypersetup{
  colorlinks=true,
  allcolors=blue!32!black,
  bookmarksopen=true,
  bookmarksdepth=3,
  pdfdisplaydoctitle=true
}

\setlist[itemize]{topsep=.35em,itemsep=.2em,parsep=0pt,leftmargin=1.8em}
\setlist[enumerate]{topsep=.35em,itemsep=.2em,parsep=0pt,leftmargin=2.2em}

\AtBeginDocument{%
  \setlength{\abovedisplayskip}{9pt plus 3pt minus 2pt}%
  \setlength{\belowdisplayskip}{9pt plus 3pt minus 2pt}%
  \setlength{\abovedisplayshortskip}{4pt plus 2pt minus 1pt}%
  \setlength{\belowdisplayshortskip}{6pt plus 2pt minus 1pt}%
  \setlength{\jot}{4pt}%
}

\newcommand{\thesischapterlabel}[1]{%
  {\normalfont\normalsize\bfseries\MakeUppercase{Chapter #1}}%
}
\fancypagestyle{thesis}{%
  \fancyhf{}%
  \fancyhead[L]{\small\nouppercase{\leftmark}}%
  \fancyhead[R]{\small\thepage}%
}
\fancypagestyle{thesisopening}{%
  \fancyhf{}%
  \fancyfoot[C]{\small\thepage}%
}

\makeatletter
\renewcommand{\section}{\@startsection{section}{1}{\z@}%
  {-20pt plus -3pt minus -2pt}{11pt plus 2pt}%
  {\normalfont\Large\bfseries}}
\renewcommand{\subsection}{\@startsection{subsection}{2}{\z@}%
  {-15pt plus -2pt minus -2pt}{5pt plus 1pt}%
  {\normalfont\large\bfseries}}
\renewcommand{\paragraph}{\@startsection{paragraph}{4}{\z@}%
  {9pt plus 2pt minus 1pt}{-.6em}{\normalfont\normalsize\bfseries}}

\renewcommand{\maketitle}{%
  \thispagestyle{empty}%
  \begingroup
    \centering
    \setlength{\parskip}{0pt}%
    \vspace*{0.16\textheight}%
    {\fontsize{20}{26}\selectfont\bfseries \@title\par}%
    \vspace{38pt}%
    {\Large \@author\par}%
    \vspace{18pt}%
    {\large\itshape Ph.D. Thesis\par}%
    \vfill
    {\large School of Mathematical Sciences\\[3pt]
     Zhejiang University\par}%
    \vspace{24pt}%
    {\large \@date\par}%
    \vspace*{0.085\textheight}%
  \endgroup
  \clearpage
}
\renewcommand*{\l@section}[2]{%
  \addpenalty{-\@highpenalty}%
  \addvspace{5pt plus 1pt}%
  \begingroup\bfseries\@dottedtocline{1}{0pt}{0pt}{#1}{#2}\endgroup
}
\renewcommand*{\l@subsection}{\@dottedtocline{2}{1.25em}{0pt}}
\renewcommand*{\l@subsubsection}{\@dottedtocline{3}{2.5em}{0pt}}
\renewenvironment{proof}[1][\proofname]{%
  \par\pushQED{\qed}\normalfont
  \topsep7pt plus 2pt minus 2pt\relax
  \trivlist\item[\hskip\labelsep\itshape #1\@addpunct{.}]\ignorespaces
}{\popQED\endtrivlist\@endpefalse}
\makeatother

\newcommand{\thesistitle}{Vector-Valued Gelfand-Kazhdan Criterion\texorpdfstring{\\}{ }and Its Applications}
\newcommand{\chapterheading}[2]{%
  \clearpage
  \thispagestyle{thesisopening}%
  \markboth{Chapter #1}{}%
  \section*{\thesischapterlabel{#1}\\[4pt]#2}%
  \addcontentsline{toc}{section}{Chapter #1: #2}%
}
\newcommand{\chaptertitle}[1]{%
  \subsection*{#1}\addcontentsline{toc}{subsection}{#1}%
}

\newcommand{\Ctest}{\mathrm{C}^{\infty}_{c}}
\newcommand{\Cschwartz}{\mathrm{C}^{\varsigma}}
\newcommand{\Dschwartz}[1][]{%
  \mathrm{D}^{\varsigma}\if\relax\detokenize{#1}\relax\else_{#1}\fi}
\newcommand{\Dtemp}[1][]{%
  \mathrm{D}^{-\xi}\if\relax\detokenize{#1}\relax\else_{#1}\fi}
\newcommand{\Dens}{\operatorname{Dens}}
\newcommand{\Cgen}{\mathrm{C}^{-\infty}}
\newcommand{\Ctemp}{\mathrm{C}^{-\xi}}

\newtheoremstyle{thesisplain}%
  {8pt plus 2pt minus 1pt}{8pt plus 2pt minus 1pt}%
  {\itshape}{0pt}{\bfseries}{.}{.55em}{}
\newtheoremstyle{thesisdefinition}%
  {8pt plus 2pt minus 1pt}{8pt plus 2pt minus 1pt}%
  {\normalfont}{0pt}{\bfseries}{.}{.55em}{}
\theoremstyle{thesisplain}
\newtheorem{summaryTheorem}{Theorem}

\newtheorem*{supportedPullback}{Lemma (Pullback along a support)}

\theoremstyle{thesisdefinition}
\newtheorem{chapterTwoDefinition}{Definition}

\theoremstyle{thesisplain}

\newtheorem{chapterOneProposition}{Proposition}

\newtheorem{chapterOneLemma}[chapterOneProposition]{Lemma}
\newtheorem{chapterOneTheorem}[chapterOneProposition]{Theorem}

\newtheorem{chapterTwoTheorem}[chapterTwoDefinition]{Theorem}

\newtheorem{chapterThreeTheorem}{Theorem}

\newtheorem{chapterThreeLemma}[chapterThreeTheorem]{Lemma}
\newtheorem{chapterThreeProposition}[chapterThreeTheorem]{Proposition}

\theoremstyle{thesisplain}
\newtheorem{chapterFourTheorem}{Theorem}
\newtheorem{chapterFourProposition}[chapterFourTheorem]{Proposition}
\newtheorem{chapterFourLemma}[chapterFourTheorem]{Lemma}
\theoremstyle{thesisdefinition}
\newtheorem{chapterFourRemark}[chapterFourTheorem]{Remark}

\newcommand{\chapterFourStatementNumbering}[1]{%
  \def\chapterFourStatementPrefix{#1}%
  \setcounter{chapterFourTheorem}{0}%
}
\newcommand{\chapterFourEquationNumbering}[1]{%
  \def\chapterFourPaperNumber{#1}%
  \setcounter{equation}{0}%
}

\makeatletter
\newcommand{\chapterFourHeading}[3]{%
  \csname #1\endcsname*{#2 #3}%
  \def\@currentlabel{#2}%
  \addcontentsline{toc}{#1}{#2 #3}%
}
\newcommand{\chapterFourAppendix}[2]{%
  \clearpage
  \chapterFourStatementNumbering{#1}%
  \chapterFourEquationNumbering{#1}%
  \section*{{\normalfont\normalsize\bfseries\MakeUppercase{Appendix #1}}\\[4pt]#2}%
  \markboth{Appendix #1}{}%
  \def\@currentlabel{#1}%
  \addcontentsline{toc}{section}{Appendix #1: #2}%
}
\makeatother

\title{\thesistitle}
\author{Yixiang Weng}
\date{2027}
\hypersetup{pdftitle={\thesistitle},pdfauthor={Yixiang Weng}}

\begin{document}
\pagestyle{thesisopening}
\maketitle
\thispagestyle{thesisopening}

\section*{Summary}
\addcontentsline{toc}{section}{Summary}

The classical Gelfand--Kazhdan criterion relates uniqueness of
invariant linear functionals to a symmetry of distributions on a group.
Many local periods are bilinear forms in a representation vector and
an auxiliary vector, often a Schwartz function. The question is whether
any two nonzero periods are proportional by a scalar independent of
both vectors.

We give a vector-valued Gelfand--Kazhdan criterion that allows
infinite-dimensional coefficient representations. It pairs a period
of a representation with a period of its contragredient and reduces
the multiplicity bound to a symmetry of invariant trilinear forms.
We apply the criterion to the local Asai
Rankin--Selberg period and to three families of periods on general
linear groups.

We write \(\mathrm B_H\) for the space of
separately continuous \(H\)-invariant bilinear forms
(\hyperref[sec:representation-tools]{Section~1.10}).
At Archimedean places, admissible smooth representations are
understood in the sense of Casselman and Wallach.

\begin{summaryTheorem}[Vector-valued Gelfand--Kazhdan criterion]\label{summary:A}
Let \(G\) be a real reductive group or a second-countable totally disconnected
locally compact Hausdorff group. Let \(H_i\) be topological groups with continuous
injective homomorphisms into \(G\), and
let \(\omega_i\) be continuous \(H_i\)-representations on quasi-complete
Hausdorff locally convex complex vector spaces. Give the space
\(\Dschwartz(G)\) of Schwartz densities the action induced by
\(g\mapsto h_1gh_2^{-1}\). In the totally disconnected case, use the finest
locally convex topologies on \(\pi,\pi^\vee,\Dschwartz(G)\). Suppose a
topological anti-automorphism
\(\sigma\) of \(G\) and topological linear isomorphisms
\(\sigma_1:\omega_1\to\omega_2\) and \(\sigma_2:\omega_2\to\omega_1\) satisfy
\[
  L(a,x,y)=L(\sigma_*a,\sigma_2y,\sigma_1x)
\]
for every separately continuous \(H_1\times H_2\)-invariant trilinear form
\(L\) on \(\Dschwartz(G)\times\omega_1\times\omega_2\). Then for every irreducible
admissible smooth representation \(\pi\) of \(G\),
\[
 \dim \mathrm B_{H_1}(\pi\times\omega_1,\mathbb C)\,
 \dim \mathrm B_{H_2}(\pi^\vee\times\omega_2,\mathbb C)\leq 1 .
\]
If a Chevalley automorphism \(\sigma'\) induces an isomorphism
\(H_1\to H_2\) and a topological linear isomorphism \(\phi:\omega_1\to\omega_2\)
satisfies
\(\phi(hx)=\sigma'(h)\phi(x)\), then \(\dim \mathrm B_{H_i}(\pi\times\omega_i,\mathbb C)\leq 1\)
for each \(i=1,2\). Here \(\sigma'\) is Chevalley if it is a topological automorphism
and each such \(\pi\) admits a topological linear isomorphism
\(J_\pi:\pi\to\pi^\vee\) with \(J_\pi(gu)=\sigma'(g)J_\pi(u)\).
\end{summaryTheorem}

Under these additional hypotheses, pullback by \(J_\pi\times\phi\)
identifies the two period spaces. The product bound then shows
that their common dimension is at most one.

\newpage
\begin{summaryTheorem}[Multiplicity one for local Asai Rankin--Selberg periods]\label{summary:B}
Let \(k'/k\) be a quadratic extension of local fields of characteristic zero
and let \(n\geq 1\). Embed \(H=\mathrm{GL}_n(k)\) in
\(G=\mathrm{GL}_n(k')\), and put \(E=k^{n\times1}\) and \(E^t=k^{1\times n}\).
Let \(H\) act on \(\Cschwartz(E^t)\) by \((h\varphi)(v)=\varphi(vh)\).
For every irreducible admissible smooth representation \(\pi\) of \(G\),
\[
 \dim\operatorname{Hom}_H\bigl(\pi\widehat\otimes\Cschwartz(E^t),
                              \mathbb C\bigr)\leq 1 .
\]
\end{summaryTheorem}

Thus any two nonzero Asai periods for a fixed \(\pi\) are proportional,
with the same scalar for every vector of \(\pi\) and every Schwartz function on
\(k^{1\times n}\).

\begin{summaryTheorem}[Multiplicity one for general linear periods]\label{summary:C}
Let \(k\) be a local field of characteristic zero, let \(p,q\geq 0\),
and put \(H=\mathrm{GL}_p(k)\times\mathrm{GL}_q(k)\), with
\(\mathrm{GL}_0(k)=\{1\}\). The ambient groups, coefficient spaces, and actions are
\[
\begin{array}{@{}l@{\qquad}l@{\qquad}l@{\qquad}l@{}}
 & G & E & (a,b)\cdot x\\ \hline
\mathrm{I} & \mathrm{GL}_{p+q}(k) & k^{p\times1} & ax\\
\mathrm{II} & \mathrm{GL}_{p+1}(k)\times\mathrm{GL}_q(k)
            & k^{p\times q} & axb^{-1}\\
\mathrm{III} & \mathrm{GL}_p(k)\times\mathrm{GL}_q(k)
             & k^{p\times(q+1)} & ax\,\operatorname{diag}(b^{-1},1)
\end{array}
\]
The embeddings of \(H\) are block diagonal in the first case,
\((a,b)\mapsto(\operatorname{diag}(a,1),b)\) in the second, and the identity
in the third. In each case, for every irreducible admissible smooth
representation \(\pi\) of \(G\) and every smooth character \(\eta\) of \(H\),
\[
  \dim\operatorname{Hom}_H\bigl(\pi\widehat\otimes\Cschwartz(E),\eta\bigr)\leq 1.
\]
Here \(H\) acts on \(\Cschwartz(E)\) by \((h\varphi)(x)=\varphi(h^{-1}\cdot x)\).
The completed projective tensor product \(\widehat\otimes\) agrees
with the algebraic tensor product in the non-Archimedean cases
considered here. All intertwining maps are continuous.
\end{summaryTheorem}

In family~I, evaluation at the zero vector gives an \(H\)-equivariant
quotient \(\Cschwartz(E)\to\mathbb C\). Theorem~\ref{summary:C}
therefore also gives uniqueness of twisted linear periods.

Both applications use Theorem~\ref{summary:A} to reduce uniqueness
to transpose invariance of tempered generalized functions. Generalized
Harish--Chandra descent reduces this symmetry to problems on matrix
spaces. For Theorem~\ref{summary:B}, the enhanced matrix transpose
theorem suffices. For Theorem~\ref{summary:C}, two of the resulting
problems involve matrix pencils \(sC+tB\). On the singular locus,
the Kronecker decomposition describes the normal spaces to the strata.
Equivariance and the support of the partial Fourier transform then
give incompatible bounds on the same scaling eigenvalue, forcing the
relevant generalized functions to vanish.

For suitable ranks, Theorem~\ref{summary:C} covers six of the twelve
infinite families of strongly tempered reductive models listed by Mao,
Wan, and Zhang \cite[Tables~21 and~22]{MaoWanZhang} in the relative
Langlands framework of Ben-Zvi, Sakellaridis, and Venkatesh.
Section~0.2 gives the corresponding ranks in each family.

\clearpage
\begingroup
\setlength{\parskip}{0pt}
\hypersetup{linkcolor=black}
\tableofcontents
\endgroup

\chapterheading{0}{Introduction}
\label{sec:introduction}
\pagestyle{thesis}

The modern theory of local multiplicity one grew out of the study of
Whittaker models. Following the work of
Jacquet and Langlands on \(\mathrm{GL}_2\) \cite{JacquetLanglands},
Gel'fand and Kazhdan proved local Whittaker uniqueness for
\(\mathrm{GL}_n\) over non-Archimedean fields, and Shalika proved the
Archimedean counterpart \cite{GelfandKazhdan,GelfandKazhdanProceedings,ShalikaMultiplicity}.
If \(N\) is a maximal unipotent subgroup and \(\psi\) is a
nondegenerate character of \(N\), then
\[
 \dim\operatorname{Hom}_N(\pi,\psi)\leq 1
\]
for every irreducible admissible smooth representation \(\pi\) of
\(\mathrm{GL}_n\).
At the global level, Piatetski-Shapiro and Shalika independently used
Whittaker expansions to prove multiplicity one in the cuspidal
spectrum of \(\mathrm{GL}_n\) \cite{PiatetskiShapiroEuler,ShalikaMultiplicity}.
Local uniqueness also gives the factorization of a global Whittaker
functional as a restricted tensor product.

Gel'fand and Kazhdan's method compares the period spaces of a
representation and its contragredient through an anti-automorphism
of the group acting on equivariant distributions. This approach
extends to other subgroups. In 1996, Jacquet and Rallis proved
uniqueness of linear periods for
\(\mathrm{GL}_p\times\mathrm{GL}_q\subset\mathrm{GL}_{p+q}\)
over non-Archimedean local fields of characteristic zero
\cite{JacquetRallis}. In 2009, Aizenbud and Gourevitch proved the
Archimedean analogue using generalized Harish--Chandra descent
\cite{AGDescent}. This technique passes from equivariant
distributions on a variety to distributions on normal spaces to
closed orbits. Sun and Zhu formulated a general Archimedean
criterion using generalized matrix coefficients \cite{SunZhu}.

For equal block sizes, Chen and Sun extended uniqueness of linear
periods to all but a countable set of character twists
\cite{ChenSunTwisted}. Other models involve a second representation
of the subgroup. Examples include the branching problems for
classical groups studied in \cite{AGRS,SunZhuArch} and the
Fourier--Jacobi models, which also involve an oscillator
representation \cite{SunFJ,SunZhuArch}. This raises a natural
question. How can one use a symmetry of distributions to prove
uniqueness when a period depends on an auxiliary vector as well
as a vector of \(\pi\)?

Ben-Zvi, Sakellaridis, and Venkatesh place multiplicity-one
questions in the framework of relative Langlands duality
\cite{BZSV}. They propose a duality between anomaly-free
hyperspherical Hamiltonian spaces for a reductive algebraic
group \(\mathrm{G}\) and for its Langlands dual
\(\widehat{\mathrm{G}}\). On the arithmetic side, the dual data
specify the central \(L\)-values to which periods on
\(\mathrm{G}\) are conjecturally related. Local multiplicity one
is one motivation for the geometric hypersphericity condition
\cite[Remark~1.2.2]{BZSV}.

The local question we study has the following form. Let \(k\) be
a local field of characteristic zero, let \(\mathrm{H}\) be a
reductive algebraic subgroup of \(\mathrm{G}\), and put
\(G=\mathrm{G}(k)\) and \(H=\mathrm{H}(k)\). For a smooth
representation \(\omega\) of \(H\) and a smooth character \(\eta\)
of \(H\), we ask whether
\[
 \dim\operatorname{Hom}_H(\pi\widehat\otimes\omega,\eta)\leq 1
\]
for every irreducible admissible smooth representation \(\pi\) of
\(G\). The tensor product carries the diagonal \(H\)-action and
uses the conventions of \hyperref[sec:representation-tools]{Section~1.10}.
This bound is the Gelfand-pair property of
\((G,H,\eta^{-1}\otimes\omega)\) in Definition~\ref{def:gelfand-pair}.

The BZSV data explain the origin of the coefficient representation
\(\omega\). A quadruple
\(\Delta=(\mathrm{G},\mathrm{H},\rho_{\mathrm{H}},\iota)\)
includes a symplectic representation \(\rho_{\mathrm{H}}\) of
\(\mathrm{H}\) and a homomorphism
\(\iota:\mathrm{SL}_2\to\mathrm{G}\) whose image centralizes
\(\mathrm{H}\). The homomorphism \(\iota\) specifies the nilpotent datum for a
Whittaker coefficient. The models studied here have \(\iota=1\)
and a polarization \(\rho_{\mathrm{H}}=E\oplus E^\vee\) for an
algebraic \(\mathrm{H}\)-module \(E\). The corresponding
Hamiltonian space is the cotangent bundle of
\(\mathrm{G}\times^{\mathrm{H}}E\). The global period integrates
the restriction of an automorphic form to the adelic points of
\(\mathrm{H}\) against a theta series. The local Schr\"odinger
model gives \(\omega=\Cschwartz(E)\), with a determinant character
in the normalization of the \(H\)-action that can be absorbed into
\(\eta\).

Mao, Wan, and Zhang list the strongly tempered models up to isogeny.
In this case the group \(\widehat{\mathrm{H}}'\) of the dual
quadruple satisfies
\(\widehat{\mathrm{G}}=\widehat{\mathrm{H}}'Z(\widehat{\mathrm{G}})\),
so the dual Hamiltonian space is essentially a symplectic vector
space. Their Tables~21 and~22 list the reductive cases. They compare
unramified relative characters or Rankin--Selberg factors with the
predicted \(L\)-factors and deduce global nonvanishing results
using the relevant Gan--Gross--Prasad conjectures where applicable
\cite[Definition~1.8 and Theorems~1.13 and~1.15]{MaoWanZhang}.

Our approach keeps both coefficient variables in the symmetry
problem. This lets us treat the local Asai period and the three
general linear models by the same criterion. In each application,
the main task is to prove a transpose symmetry for generalized
functions.

\chaptertitle{0.1 The vector-valued Gelfand--Kazhdan criterion}

The vector-valued criterion, obtained in joint work with Fulin Chen
and Binyong Sun \cite{CSW}, turns the problem of bounding period
spaces into a symmetry problem for trilinear forms. Let \(H_1,H_2\)
be topological groups with continuous injective homomorphisms into
\(G\), and let \(\omega_1,\omega_2\) be coefficient representations
as in \hyperref[sec:vector-gk]{Chapter~3}. Consider separately continuous
\(H_1\times H_2\)-invariant trilinear forms
\[
 L:\Dschwartz(G)\times\omega_1\times\omega_2\longrightarrow\mathbb C.
\]
The symmetry in Theorem~\ref{thm:vector-gk} is
\[
 L(\mu,x,y)=L(\sigma_*\mu,\sigma_2 y,\sigma_1 x)
\]
for every such \(L\), where \(\sigma\) is a topological
anti-automorphism of \(G\) and
\(\sigma_1:\omega_1\to\omega_2\), \(\sigma_2:\omega_2\to\omega_1\)
are linear homeomorphisms. For every irreducible admissible smooth
representation \(\pi\) of \(G\), the theorem gives
\[
 \dim\mathrm B_{H_1}(\pi\times\omega_1,\mathbb C)\,
 \dim\mathrm B_{H_2}(\pi^\vee\times\omega_2,\mathbb C)\leq 1 ,
\]
where \(\mathrm B_H\) denotes the space of separately continuous
\(H\)-invariant bilinear forms. A Chevalley automorphism
\(\sigma'\) carrying \(H_1\) onto \(H_2\),
together with a compatible topological isomorphism from
\(\omega_1\) to the \(\sigma'\)-twist of \(\omega_2\),
identifies the two period spaces. The common dimension is then
at most one by Theorem~\ref{thm:vector-gk-single}.

In the proof, a nonzero period from each space produces a
trilinear form. Fixing the coefficient vectors gives generalized
vectors on the two sides, which can be paired after convolving
one of them with a Schwartz density. The symmetry of the resulting
form relates their convolution annihilators. Holding one period fixed,
one finds that any two choices for the other have the same
annihilators on corresponding slices. Cyclicity and Schur's lemma
give proportionality on each slice. Bilinearity then gives one
scalar for the entire period. With one-dimensional coefficients,
the same argument yields the character-twisted scalar criterion
of Theorem~\ref{thm:scalar-gk-twisted}.

The local Asai Rankin--Selberg period illustrates the criterion.
For a quadratic extension \(k'/k\) of local fields of characteristic
zero, take \(G=\mathrm{GL}_n(k')\), \(H=\mathrm{GL}_n(k)\), and
\(E=k^{n\times1}\). The representation on \(\Cschwartz(E^t)\)
has action \((h\varphi)(v)=\varphi(vh)\).
Theorem~\ref{thm:asai} gives
\[
 \dim\operatorname{Hom}_H
 \bigl(\pi\widehat\otimes\Cschwartz(E^t),\mathbb C\bigr)\leq 1
\]
for every irreducible admissible smooth representation \(\pi\) of
\(G\). The proof takes Schwartz densities on \(E\) and \(E^t\) as the two
coefficient representations. The associated kernels are tempered
generalized functions on \(G\times E\times E^t\), where the required
symmetry is invariance under transpose. Descent reduces this
symmetry to the enhanced matrix transpose theorem. Finally,
Fourier transform for the pairing \((u,v)\mapsto vu\) identifies
the density representation on \(E\) with \(\Cschwartz(E^t)\).

\chaptertitle{0.2 Multiplicity one for general linear groups}

The enhanced matrix transpose theorem (Theorem~\ref{thm:gl-linear-transpose})
enters both the Asai proof and the proof for the three general linear
families below. The general linear results are joint work with Fulin
Chen and Binyong Sun \cite{GLMultiplicity}. Put
\(H=\mathrm{GL}_p(k)\times\mathrm{GL}_q(k)\) for \(p,q\geq0\), with
\(\mathrm{GL}_0(k)=\{1\}\). The table gives the ambient group \(G\),
the matrix space \(E\), and the \(H\)-action.
\[
\begin{array}{@{}l@{\qquad}l@{\qquad}l@{\qquad}l@{}}
 & G & E & (a,b)\cdot x\\ \hline
 \mathrm{I} & \mathrm{GL}_{p+q}(k) & k^{p\times1} & ax\\
 \mathrm{II} & \mathrm{GL}_{p+1}(k)\times\mathrm{GL}_q(k)
     & k^{p\times q} & axb^{-1}\\
 \mathrm{III} & \mathrm{GL}_p(k)\times\mathrm{GL}_q(k)
     & k^{p\times(q+1)} & ax\operatorname{diag}(b^{-1},1)
\end{array}
\]
The embeddings of \(H\) are block diagonal in family~I,
\((a,b)\mapsto(\operatorname{diag}(a,1),b)\) in family~II,
and the identity in family~III. Equip \(\Cschwartz(E)\) with
the action \((h\varphi)(x)=\varphi(h^{-1}\cdot x)\).
For every \(p,q\geq0\) in each family,
Theorem~\ref{thm:gl-multiplicity} of \hyperref[sec:gl-multiplicity]{Chapter~4} gives
\[
 \dim\operatorname{Hom}_H
 \bigl(\pi\widehat\otimes\Cschwartz(E),\eta\bigr)\leq 1
\]
for every irreducible admissible smooth representation \(\pi\) of
\(G\) and every smooth character \(\eta\) of \(H\).

For \(\rho_{\mathrm{H}}=E\oplus E^\vee\) and \(\iota=1\), the
following rank choices identify six of the twelve infinite
families in the reductive tables of Mao, Wan, and Zhang
\cite[Section~7.1 and Tables~21--22]{MaoWanZhang}.
\[
\begin{array}{@{}llcl@{}}
 \text{Family} & \text{Table of Mao, Wan, and Zhang} & \text{Model} & (p,q)\\ \hline
 \mathrm{I}   & 22 & 6  & (m,m)\\
 \mathrm{I}   & 22 & 7  & (m+1,m)\\
 \mathrm{II}  & 21 & 19 & (n,n)\\
 \mathrm{II}  & 21 & 21 & (n-1,n-2)\\
 \mathrm{III} & 21 & 18 & (n,n)\\
 \mathrm{III} & 21 & 20 & (n,n-1)
\end{array}
\]
We use the defining quadruples in Section~7.1 of that work,
in particular (33)--(36) for the four entries in Table~21.
In families~II and~III, pulling back along inverse transpose
on the second general linear factor identifies the tensor-product
summand in their list with the matrix space on which
\((a,b)\cdot x=axb^{-1}\).
The same local bound also applies to the low-rank data of
Table~22, Model~8 (family~I with \((p,q)=(2,1)\)), and
Table~21, Model~26 (family~III with \((p,q)=(2,1)\)).

For example, the dual symplectic representation in Models~6 and~7
of Table~22 is
\(T(\bigwedge^2\mathrm{Std})\oplus T(\mathrm{Std})\), where
\(T(U)=U\oplus U^\vee\) and \(\mathrm{Std}\) has dimension \(p+q\).
The associated global periods are specializations of the
Bump--Friedberg integrals \cite[Section~7.1]{MaoWanZhang}.

In family~I, evaluation at the origin gives a quotient
\(\Cschwartz(E)\to\mathbb C\), so the theorem implies uniqueness of
twisted linear periods. In family~III, evaluation at zero in the
last column, followed by contragredient pairing, gives the
multiplicity-one bound for the local theta correspondence of
general linear groups.

A nonzero local theta map onto a representation of
\(\mathrm{GL}_p(k)\) also allows one to pull Bessel periods back
to family~II and Fourier--Jacobi periods back to family~III.
The theorem thus recovers their multiplicity-one bounds.
These implications are detailed in
Remarks~\ref{glpaper:linearp}--\ref{glpaper:linearp4} of
\hyperref[sec:gl-multiplicity]{Chapter~4}.

The criterion reduces the local bound to transpose invariance of
tempered generalized functions on \(G\times E\times E^t\) that
are equivariant under \(H\times H\) by a character trivial on
the diagonal. The involution is
\((g,u,v)\mapsto(g^t,v^t,u^t)\). Descent at closed double orbits
reduces this symmetry to three linear problems on normal spaces.

Two of the three problems lead to a matrix pencil, a family
\(sC+tB\) of linear maps with a common source and target. In the
first problem we use a partial Fourier transform and a full theta
lift to pass to a Grassmannian. Writing a frame for a subspace
as a block column \(\binom{C}{B}\) gives the pencil. In the second
problem a partial Fourier transform produces the pair \((C,B)\)
directly.

The distinction between regular and singular pencils is central
to both proofs. If some linear combination of \(C\) and \(B\) is
invertible, the enhanced matrix transpose theorem applies.
For singular pencils, rank-one perturbations constrain the support
of a putative counterexample. The Kronecker decomposition then
describes the normal spaces to the relevant strata. In
\hyperref[app:equivariant-vanishing]{Appendix~D} we use support
conditions on the generalized function and its Fourier transform
to derive incompatible bounds on a scaling eigenvalue.

\chaptertitle{0.3 Organization of the thesis}

\hyperref[sec:preliminaries]{Chapter~1} sets up the analytic tools for invariant distributions,
including normal coefficients, descent, and partial Fourier
transform. \hyperref[sec:multiplicities]{Chapter~2} introduces Gelfand pairs with coefficients
and derives the character-twisted scalar criterion.

\hyperref[sec:vector-gk]{Chapter~3} proves the vector-valued criterion and applies it to
the local Asai period. \hyperref[sec:gl-multiplicity]{Chapter~4} proves multiplicity one for the
three general linear families.

\hyperref[app:kronecker]{Appendices~A} and~\hyperref[app:pencil-strata]{B} describe the Kronecker decomposition and the
stratification of matrix pencils. \hyperref[app:pencil-normal]{Appendix~C} computes normal
spaces and constructs the local submersions used in descent.
\hyperref[app:equivariant-vanishing]{Appendix~D} proves the vanishing theorem needed for the pencils.

\paragraph*{Acknowledgments.}
I am deeply grateful to Professor~Binyong Sun and Professor~Fulin Chen for their generous
help throughout this work. I have learned a great deal from our many
mathematical discussions and from our collaboration on the results
presented in Chapters~3 and~4.

\chapterheading{1}{Tools for invariant distributions}
\label{sec:preliminaries}

The proofs in Chapters~3 and~4 repeatedly pass from a group action
to the action of a stabilizer. We first set up the test spaces
needed for this passage in the Archimedean and non-Archimedean
cases. Sections~1.5--1.8 explain how equivariance and support
behave under descent. Section~1.9 relates support to Fourier
transform and scaling, and Section~1.10 translates the resulting
statements into the language of representations.
We follow \cite[Chapter~1]{GourevitchThesis} for the organization
and \cite[Section~2]{GLMultiplicity} for the density conventions.

\chaptertitle{1.1 Local fields, densities, and distributions}
\label{sec:distribution-conventions}

Throughout, \(k\) is a local field of characteristic zero.
When both an algebraic group and its group of \(k\)-points occur,
write \(\mathrm{G}\) for the algebraic group and \(G=\mathrm{G}(k)\)
for its group of \(k\)-points, and similarly for subgroups.
The notation \(|\cdot|_k\) denotes the normalized absolute value
for Haar measure, so \(|z|_{\mathbb C}=z\bar z\). Write \(k^{i\times j}\)
for the space of \(i\)-by-\(j\) matrices over \(k\), \(x^t\) for
transpose, and \(x^{-t}=(x^t)^{-1}\) for an invertible matrix \(x\).
The algebraic dual of a vector space or bundle is denoted by \(\vee\).
At an Archimedean place we take tangent spaces in the real
analytic category, including on complex varieties. \hyperref[sec:nash-manifolds]{Section~1.2}
specifies the Nash structures used at these places.
Over a non-Archimedean field we use locally analytic manifolds as
in \hyperref[sec:locally-analytic-manifolds]{Section~1.3}.

For each \(r\in\mathbb C\), let \(\mathbb C_r\) be the complex line
on which \(\mathbb R_{>0}^{\times}\) acts by \(a\cdot z=a^r z\).
For a finite-dimensional \(k\)-vector space \(U\), let \(\Dens(U)\)
be the line of Haar densities and \(\Dens^+(U)\) its positive ray.
Define
\[
 \Dens^r(U):=\Dens^+(U)\times_{\mathbb R_{>0}^{\times}}\mathbb C_r
   =\mathbb R_{>0}^{\times}\backslash
        \bigl(\Dens^+(U)\times\mathbb C_r\bigr),
\]
where \(a\) acts on \((du,z)\) by \((a^{-1}du,a^r z)\).
The elements of \(\Dens^r(U)\) are called \(r\)-densities on \(U\).
For another finite-dimensional \(k\)-vector space \(V\), there are
canonical identifications
\[
 \begin{aligned}
 \Dens^0(U)&=\mathbb C, &\Dens^1(U)&=\Dens(U),\\
 \Dens^r(U)\otimes\Dens^{r'}(U)&\simeq\Dens^{r+r'}(U),
 &\Dens^r(U)\otimes\Dens^r(V)&\simeq\Dens^r(U\oplus V).
 \end{aligned}
\]
More generally, an exact sequence \(0\to U_1\to U\to U_2\to0\)
identifies \(\Dens^r(U)\) with
\(\Dens^r(U_1)\otimes\Dens^r(U_2)\).

For a Nash vector bundle or a locally analytic \(k\)-vector bundle
\(\mathcal N\) over \(X\), put
\[
 \Dens^r(\mathcal N):=\bigsqcup_{x\in X}\Dens^r(\mathcal N_x),
 \qquad
 \Dens^r_X:=\Dens^r(TX).
\]
This is a tempered complex line bundle in the Nash case and a
locally constant complex line bundle in the locally analytic case.
Write \(\Dens_X=\Dens^1_X\). For a linear isomorphism \(a\) of \(U\),
geometric pushforward on a Haar \(r\)-density multiplies it by
\(|\det a|_k^{-r}\).

Let \(\mathrm D_c^\infty(X)\) be the space of compactly supported
smooth densities with its test topology. An \emph{ordinary
generalized function} is an element of
\(\Cgen(X)=\mathrm D_c^\infty(X)'\).
A distribution on functions is a continuous functional on
\(\Ctest(X)\). A nowhere-zero density identifies these two test
spaces by multiplication. It also identifies their Schwartz
analogues when the density and its inverse define compatible
Schwartz trivializations. The resulting change of equivariance
character is given in
\hyperref[sec:harish-chandra-descent]{Section~1.8}.

\chaptertitle{1.2 Nash manifolds and Schwartz test spaces}
\label{sec:nash-manifolds}

At an Archimedean place the test spaces are defined in the real Nash
category. When \(k=\mathbb C\), we use real and imaginary parts as
real coordinates. The definitions below follow
\cite[Sections~2--5]{AGNash}.

\paragraph{Semialgebraic sets and Nash maps.}
A subset of \(\mathbb R^n\) is \emph{semialgebraic} if it is given by
a finite Boolean combination of polynomial equalities and strict
polynomial inequalities with real coefficients. A map between
semialgebraic sets is semialgebraic if its graph is semialgebraic.
The Tarski--Seidenberg theorem says that coordinate projections
preserve semialgebraic sets. In particular, images and inverse images
under semialgebraic maps are semialgebraic, and such maps can be
composed. On an open semialgebraic set, a \emph{Nash function} is a
smooth real-valued function with semialgebraic graph. Such a function
is real analytic, and all its partial derivatives are Nash
\cite[Section~3.1]{AGNash}. For example, \(x\mapsto\sqrt{1+x^2}\)
is Nash, as its graph is given by \(y^2=1+x^2\), \(y>0\).

\paragraph{Nash manifolds and the restricted topology.}
A smooth semialgebraic submanifold of \(\mathbb R^n\) carries the
induced Nash structure. An \emph{affine Nash manifold} is one that
admits a Nash realization as a closed smooth semialgebraic
submanifold of some \(\mathbb R^n\). Every smooth semialgebraic
submanifold admits such a realization. A \emph{Nash manifold} is
obtained by gluing finitely many affine Nash charts along open
semialgebraic subsets by Nash diffeomorphisms. A \emph{Nash map}
is a smooth map that is semialgebraic in affine charts, and a
\emph{Nash diffeomorphism} has a Nash inverse. A subset is
semialgebraic if it is semialgebraic in each chart. The
\emph{restricted topology} uses the open semialgebraic subsets,
called \emph{Nash open} subsets, and finite open covers. This
finiteness is used when assembling global Schwartz sections from
local ones \cite[Theorem~3.1.4 and Sections~3.2--3.3]{AGNash}.

The group \(\mathrm{GL}_n(\mathbb R)\) is affine Nash, as the map
\(A\mapsto(A,1/\det A)\) identifies it with the closed manifold
defined by \(t\det A=1\). The real Grassmannian of \(d\)-planes
in \(\mathbb R^n\) can be realized by the orthogonal projection
matrices \(P\) with \(P^t=P\), \(P^2=P\), and \(\operatorname{tr}P=d\).
A \emph{Nash group} has Nash multiplication and inversion. Its
action on a Nash manifold is a \emph{Nash action} if the action
map is Nash. In particular, the matrix actions used in \hyperref[sec:gl-multiplicity]{Chapter~4}
are Nash at Archimedean places.

\paragraph{Submanifolds, submersions, and bundles.}
A \emph{Nash submanifold} is a semialgebraic smooth submanifold.
In Nash coordinates adapted to it, an embedded submanifold is
locally given by the vanishing of some coordinates. A \emph{Nash
submersion} is a Nash map \(p:Y\to X\) for which
\(d p_y:T_yY\to T_{p(y)}X\) is surjective at every \(y\).
On a finite Nash open cover of \(Y\), it has the local form of
a coordinate projection \cite[Theorem~B.2.3]{AGDescent}. In
particular, its fibers are Nash submanifolds and
\(\ker(dp)\) is the tangent bundle along the fibers. These
coordinates give the local model for integration of test
densities along fibers.

A rank-\(d\) \emph{Nash vector bundle} \(E\to X\) has
fiberwise linear trivializations \(E|_{U_i}\simeq U_i\times\mathbb R^d\)
over a finite Nash open cover. The transition matrices are Nash maps
from the overlaps to \(\mathrm{GL}_d(\mathbb R)\). A Nash section is
a section that is Nash in these trivializations. Complex bundles
use \(\mathbb C^d\) and \(\mathrm{GL}_d(\mathbb C)\) in real
coordinates. The tangent and cotangent bundles are Nash bundles.
For a Nash submanifold \(Z\subset X\), the normal bundle
\(TX|_Z/TZ\) and its dual, the conormal bundle, are Nash bundles
as well. These are the bundles used for the leading transverse
coefficients in \hyperref[sec:normal-coefficients]{Section~1.6}
\cite[Theorem~3.4.3]{AGNash}.

\paragraph{Nash differential operators and growth.}
A Nash vector field is a Nash section of \(TX\).
On an affine Nash manifold \(X\), the \emph{Nash differential
operators} form the algebra generated by multiplication by Nash
functions and differentiation along Nash vector fields. A smooth
function \(f\) belongs to \(\Cschwartz(X)\) if
\[
 p_D(f)=\sup_{x\in X}|Df(x)|<\infty
 \qquad\text{for every Nash differential operator }D.
\]
The seminorms \(p_D\) define the Schwartz topology. For
\(X=\mathbb R^n\) this is the usual Schwartz space with seminorms
\(\sup_x|x^\alpha\partial^\beta f(x)|\). The behavior toward
the boundary of a Nash open chart also matters. On \((0,\infty)\),
for instance, multiplication by \(x^{-m}\) is a Nash differential
operator of order zero for every \(m\geq0\). Thus the seminorms
require rapid vanishing at \(0\) as well as decay at infinity.

A smooth function \(a\) on an affine Nash manifold is
\emph{tempered} if, for every Nash differential operator \(D\),
the function \(|Da|\) is bounded above by a nonnegative Nash
function. On a general Nash manifold this condition is checked
on a finite affine Nash cover. By the product rule, multiplication
by a tempered function is a continuous endomorphism of the Schwartz
space \cite[Sections~3.5, 4.1, and~4.2]{AGNash}.

\paragraph{Schwartz sections and densities.}
Choose a finite affine Nash cover \((U_i)\) trivializing \(E\).
In each trivialization, take tuples of Schwartz functions on
\(U_i\). The space \(\Cschwartz(X,E)\) is the image of their
direct sum under the map that extends the local sections by
zero and adds them. It carries the quotient topology. Tempered
partitions of unity adapted to finite Nash open covers give
independence of the choice of cover and trivializations
\cite[Sections~4.4 and~5.1]{AGNash}.

The same construction applies to a finite-rank \emph{tempered
vector bundle}. Its smooth trivializations on a finite Nash
open cover have transition matrices whose entries, together with
those of their inverses, are tempered on the overlaps
\cite[Sections~2 and~6]{ChenSunSchwartz}. For the density power
\(\Dens^r_X\) of \hyperref[sec:distribution-conventions]{Section~1.1}, these transitions are powers
\(a^r\) of positive Nash functions \(a\) given by absolute
Jacobians. For any \(r\in\mathbb C\), differentiation expresses
each derivative of \(a^r\) as a sum of \(a^r\) times Nash
functions. Taking an integer \(m\geq|\operatorname{Re} r|\)
gives \(|a^r|\leq a^m+a^{-m}\), and the same argument applies
to \(a^{-r}\). This supplies Schwartz-compatible trivializations
for the density powers.

On a real reductive group we use the Schwartz densities of
\cite[Section~1]{SunZhu}.

\chaptertitle{1.3 Non-Archimedean analytic manifolds and test spaces}
\label{sec:locally-analytic-manifolds}

In this section \(k\) is non-Archimedean. We use locally
\(k\)-analytic manifolds for the geometric operations and
compactly supported locally constant sections as tests.

\paragraph{Charts and rational points.}
An open subset of \(k^n\) carries its analytic structure from
convergent power series. A map between such open subsets is
\emph{locally analytic} if each of its components is given near
every point by a convergent power series in the coordinates
centered at that point. An \(n\)-dimensional \emph{locally
\(k\)-analytic manifold} is a Hausdorff space with an atlas of
homeomorphisms onto open subsets of \(k^n\) whose transition
maps are locally analytic. A map of manifolds is locally analytic
if it is so in charts \cite[Chapter~II, Sections~7--8]{SchneiderPadic}.
For a smooth \(k\)-variety \(X\), the implicit function theorem
applied to local equations gives this structure on \(X(k)\)
in its analytic topology. In particular, \(\mathrm{GL}_n(k)\)
is the open submanifold of invertible matrices in \(k^{n\times n}\).
Multiplication and inversion are locally analytic.

\paragraph{Tangent spaces and submersions.}
The tangent space \(T_xX\) of an analytic manifold has a copy of
\(k^n\) in each chart around \(x\), with changes of coordinates
given by the Jacobian matrices at \(x\). For the space \(X(k)\)
of points of a smooth variety, this tangent space is canonically
the space of \(k\)-points of the algebraic tangent space.
A locally analytic map \(p:Y\to X\) is a \emph{submersion} if
\(dp_y:T_yY\to T_{p(y)}X\) is surjective at each \(y\).
Near such a point one can split the source coordinates into
\((u,v)\) so that the derivative of \(p\) in \(u\) is invertible.
The inverse function theorem applied to \((u,v)\mapsto(p(u,v),v)\)
then gives coordinates in which \(p\) is the projection onto the
first factor \cite[Chapter~II, Proposition~9.3]{SchneiderPadic}.
Thus a fiber is a locally analytic submanifold with tangent space
\(\ker dp_y\). For an embedded locally analytic submanifold
\(Z\subset X\), the quotient \(TX|_Z/TZ\) is its normal bundle.
These are the local models for fiber integration and for the
normal spaces used in descent.

\paragraph{Tests and densities.}
A test function is locally constant and compactly supported.
A test supported inside a chart is a finite linear combination
of characteristic functions of compact open sets. The test topology is the
inductive limit over finite-dimensional spaces specified by a
compact open support and a finite partition into compact open
sets on which the tests are constant. A test density in a
chart is \(f(x)|dx|\) for such a test function \(f\), where
\(|dx|\) is a Haar density on the coordinate space. Under an
analytic change of coordinates \(y=g(x)\), the pullback is
\[
 g^*\bigl(f(y)|dy|\bigr)
 = f(g(x))\,|\det Dg(x)|_k\,|dx|.
\]
The factor \(|\det Dg(x)|_k\) is locally constant because the
Jacobian is nonzero and the absolute value is locally constant
on \(k^\times\). In the projection coordinates of a submersion,
the pushforward is integration in the fiber variables. On
characteristic functions of compact open rectangles this amounts
to multiplying the test on the base by the Haar volume of the
fiber factor. This gives the local formula for
Proposition~\ref{prop:prelim-submersion}.

For these test spaces \(\Cschwartz(X)=\Ctest(X)\) and
\(\Dschwartz(X)=\mathrm D_c^\infty(X)\). For a locally constant
bundle \(E\), we write \(\Cschwartz(X,E)\) for its compactly
supported locally constant sections. The description of generalized
sections supported on a submanifold is given in
\hyperref[sec:normal-coefficients]{Section~1.6}.

\chaptertitle{1.4 Generalized sections and operations on test spaces}
\label{sec:schwartz-operations}

We give the density and duality conventions for both the Nash and
locally analytic categories, followed by restriction, products,
and integration along fibers.

Let \(E\) be a finite-rank tempered complex vector bundle in
the Nash case \cite[Section~2.4]{ChenSunSchwartz}, or a finite-rank
locally constant complex vector bundle in the locally analytic case.
Write \(\Cschwartz(X,E)\) for the space of Schwartz sections of \(E\);
in the locally analytic case these are the locally constant,
compactly supported sections. Put
\[
 \begin{aligned}
 \Dschwartz[r](X,E)
   &:=\Cschwartz(X,E\otimes\Dens^r_X),\\
 \Dtemp[r](X,E)
   &:=\bigl(\Cschwartz(X,E^\vee\otimes\Dens^{1-r}_X)\bigr)'.
 \end{aligned}
\]
The prime denotes the continuous dual equipped with the strong
dual topology. The pairing by integration identifies
\(\Dschwartz[r](X,E)\) with a subspace of
\(\Dtemp[r](X,E)\).
In particular, \(\Dschwartz[0](X,E)=\Cschwartz(X,E)\)
and \(\Ctemp(X,E):=\Dtemp[0](X,E)\) is the space of
tempered generalized sections of \(E\). We omit \(E\) for the
trivial line and the subscript \(r\) when \(r=1\), so that
\(\Ctemp(X)=\Dschwartz(X)'\) and
\(\Dtemp(X)=\Cschwartz(X)'\).

\paragraph{Restriction.}
Compactly supported smooth densities are dense in
\(\Dschwartz(X)\), so a tempered generalized function is
determined by its ordinary generalized function. A Nash open
inclusion \(U\hookrightarrow X\) induces extension by zero on
Schwartz tests. Its image consists of the Schwartz sections on
\(X\) that vanish to all orders along \(X\setminus U\). Transposing
the extension map gives restriction of tempered generalized
functions \cite[Theorem~5.4.3]{AGNash}.
Over a non-Archimedean field, extension by zero holds for
compactly supported locally constant tests on open subsets.

\paragraph{Products.}
For Nash manifolds the Schwartz kernel theorem identifies the
Schwartz space on a product with the completed projective tensor
product of the Schwartz spaces on the factors, including density
lines. In Euclidean charts this is the Schwartz kernel theorem
for Euclidean spaces. The product assertion on Nash manifolds
follows by localization with finite Schwartz partitions of unity
and extension by zero in the charts, as in \cite[Sections~4--5]{AGNash}.
The Archimedean test spaces are nuclear Fr\'echet. Separately
continuous scalar multilinear forms on finitely many Fr\'echet
spaces are jointly continuous, by the Baire category theorem.
Over a non-Archimedean field a compactly supported locally constant
test on a product is a finite sum of tests on compact open
rectangles, so the tensor product is algebraic. In either case a
generalized function on a product is determined by its values on
product tests. Thus, if a group acts on just one factor, we can
test against arbitrary densities in the other variables and
study equivariance on that factor alone.

\begin{chapterOneProposition}[The submersion principle]
\label{prop:prelim-submersion}
A Nash submersion \(p:M\to X\), or a locally analytic submersion
over a non-Archimedean field, induces a continuous pullback
\[
 p^*:\Ctemp(X,E)\longrightarrow\Ctemp(M,p^*E).
\]
It is defined by transposing integration along the fibers,
\[
 p_*:\Dschwartz(M,p^*(E^\vee))\longrightarrow
       \Dschwartz(X,E^\vee),
 \qquad
 \langle p^*T,\mu\rangle=\langle T,p_*\mu\rangle .
\]
For ordinary generalized sections with smooth coefficients, the same
construction gives \(p^*:\Cgen(X,E)\to\Cgen(M,p^*E)\), using
compactly supported smooth test densities with values in the dual
bundles. If \(p\) is surjective, then in each case \(p_*\) is
surjective and \(p^*\) is injective.
\end{chapterOneProposition}

\begin{proof}
For Nash Schwartz tests, apply \cite[Theorem~B.2.4]{AGDescent}
in bundle trivializations on a finite Nash cover. On compactly
supported tests, fiber integration is continuous in projection
coordinates by differentiation on fixed compact supports or by
the locally constant test-space topology of
\hyperref[sec:locally-analytic-manifolds]{Section~1.3}.
For surjective \(p\), use a partition of unity in such charts and
lift each piece \(\nu\) to \(\nu\boxtimes\lambda\) with a compactly
supported fiber density \(\lambda\) of integral one.
Transposing \(p_*\) gives the assertions about pullback.
\end{proof}

A distribution on test functions admits pushforward along a
smooth map proper on its support. One tests against the pulled-back
function with a cutoff equal to one near the part of the support
that meets the pullback of the test support. For scalar generalized
functions this operation requires density data. In the applications
to incidence varieties the maps are submersions with compact fibers,
and the chosen fiber densities specify the operators.

\chaptertitle{1.5 Equivariance and involutions}
\label{sec:equivariance}

For a group \(H\) acting on \(X\), write \(h_*\) and \(h^*\)
for pushforward and pullback along \(x\mapsto h\cdot x\).
The actions on functions, densities, and generalized functions are
\[
 (h\cdot\phi)(x)=\phi(h^{-1}\cdot x),
 \qquad h\cdot\mu=h_*\mu,
 \qquad (h\cdot T)(\mu)=T((h^{-1})_*\mu).
\]
For a character \(\chi\) of \(H\), use
\[
 \Ctemp(X)^\chi=\{T\in\Ctemp(X):h\cdot T=\chi(h)T
                                     \text{ for all }h\in H\}.
\]
The superscript \(H\) denotes invariants. If more than one group
acts, we write \(\Ctemp(X)^{H,\chi}\) when the acting group
needs to be specified. The same notation applies to
\(\Dtemp[r](X,E)\) for an \(H\)-equivariant bundle \(E\).
Since \((h^*T)(\mu)=T(h_*\mu)=(h^{-1}\cdot T)(\mu)\),
the equivariance condition is equivalently
\[
 h^*T=\chi(h)^{-1}T.
\]
For a density trivialization \(dx\) with \(h^*dx=J(h)\,dx\)
and constant \(J(h)>0\), one has
\[
 h_*(\phi\,dx)=J(h)^{-1}(h\cdot\phi)\,dx.
\]
This is the factor needed when converting an equivariance identity
on test densities to one on test functions. For bundle
coefficients the action also uses the given maps on the fibers.

Suppose an involution \(\tau\) normalizes the action and preserves
the character \(\chi\) under conjugation. Then \(\tau^*\) acts on
the \(\chi\)-eigenspace. Its odd part is the image of
\((1-\tau^*)/2\). Equivalently this is the eigenspace for the
character \(\breve\chi\) on
\(\breve H=\langle\tau\rangle\ltimes H\) with
\(\breve\chi|_H=\chi\) and \(\breve\chi(\tau)=-1\). This realizes a symmetry problem
as a vanishing problem. If \(\tau\) acts on a base variety and
on auxiliary variables, both actions enter the extended group
action and hence the stabilizer calculation.

\chaptertitle{1.6 Support, normal spaces, and transverse order}
\label{sec:normal-coefficients}

Let \(Z\) be a locally closed subset of \(X\), semialgebraic at
Archimedean places. When \(Z\) is closed,
\(\Dtemp[r](X;Z,E)\) denotes the space of elements of
\(\Dtemp[r](X,E)\) supported on \(Z\). For example,
\(\Ctemp(X;Z)\) is the kernel of restriction to \(X\setminus Z\)
when the complement is Nash open. In general, writing
\(\overline Z\) for the closure of \(Z\) in \(X\), put
\[
 \Dtemp[r](X;Z,E):=
 \frac{\Dtemp[r](X;\overline Z,E)}
      {\Dtemp[r](X;\overline Z\setminus Z,E)}.
\]
If \(Y\subset X\) is a smooth locally closed submanifold, its normal
bundle is \(N_{Y/X}=TX|_Y/TY\). For a smooth orbit \(Y=H\cdot x\),
the normal fiber \(N_x\) and its dual \(N_x^\vee\), the annihilator
of \(T_xY\) in \((T_xX)^\vee\), carry actions of the stabilizer \(H_x\).

At an Archimedean place, work in an open set where \(Y\) is
closed. An \(E\)-valued generalized section supported on \(Y\)
has locally finite transverse order. In coordinates \((y,z)\)
with \(Y=\{z=0\}\), it acts on a test by applying functionals in
\(y\) to the finite Taylor coefficients in \(z\). This is the
structure theorem for supported distributions
\cite[Theorem~2.3.5]{Hormander}. At order \(j\) the leading
coefficient is a generalized section of
\[
 E|_Y\otimes
 \operatorname{Sym}^j(N_{Y/X}\otimes_{\mathbb R}\mathbb C)
 \otimes \Dens^{-1}(N_{Y/X}).
\]
The symmetric-power factor records the transformation of the
highest normal derivatives. The inverse-density factor comes from
the decomposition
\[
 \Dens_X|_Y=\Dens_Y\otimes\Dens(N_{Y/X}).
\]
Thus a linear normal map \(a\) acts by
\(|\det a|^{-1}\operatorname{Sym}^j(a^{-1})\) on the order-\(j\)
coefficient under pullback.
Terms from nonlinear changes of coordinates contribute only at
lower normal order. The Schwartz version of the filtration is
described in \cite[Lemma~5.5.3 and Corollary~5.5.4]{AGNash}.

At a non-Archimedean place only restriction to \(Y\) occurs.
A locally constant test vanishing on \(Y\) vanishes on a neighborhood
of every point of \(Y\), so its support is disjoint from \(Y\).
In local product coordinates for a closed submanifold, a compactly
supported locally constant test on \(Y\) extends by multiplying by
a compactly supported cutoff in the normal directions equal to one
near zero. Thus the density factor in the order-zero term remains
in the density-dual convention.

For support on \(Y\times W\), with \(W\) an auxiliary vector space,
only the base coordinates are differentiated normally. In a compactly
localized base chart \((y,z)\) with \(Y=\{z=0\}\), finitely many
Schwartz seminorms bound the functional. Let \(d\) bound their
derivative orders. If the normal jets of a test through order \(d\)
vanish, multiply it by a cutoff \(\rho(z/\epsilon)\) equal to one
near zero. The functional has the same value on this product.
Taylor's formula and the product rule bound its controlling
seminorms by \(O(\epsilon)\), including the Schwartz weights in \(W\).
The localized functional thus depends on jets through order \(d\),
uniformly in \(W\). The coefficients are generalized functions
in the tangential and auxiliary variables. Fourier transform
in \(W\) acts on these coefficients and commutes with the normal
filtration.

\chaptertitle{1.7 Frobenius descent and slice pullbacks}
\label{sec:frobenius-descent}

For an associated bundle \(H\times_{H_0}Z\), the descent of
equivariant generalized functions takes place along the submersion
\(q:H\times Z\to H\times_{H_0}Z\). In the density-dual
convention, the pullback of a \(\chi\)-equivariant scalar
generalized function is of the form
\(\chi^{-1}\otimes S\). The dependence on the first variable is
forced by left equivariance, and \(S\) satisfies
\(a_{h_0}^*S=\chi(h_0)^{-1}S\). Indeed the pullback is invariant
under \((h,z)\mapsto(hh_0^{-1},h_0z)\), and this identity imposes
the displayed condition on \(S\). Conversely, this condition
makes the product expression independent of local trivialization,
so it descends to the associated bundle. The same argument works
with pulled-back equivariant bundles. For the function-dual
formulation, the tangent density of the homogeneous base accounts
for the relative modular factor. See
\cite[Theorem~2.5.7 and Appendix~B.3]{AGDescent} for the
ordinary and Schwartz forms of Frobenius descent.

\hypertarget{paper.source.lemma.2.1}{}%
\noindent\textbf{Slice pullback.}
Suppose that \(G\) acts on \(M\) and a subgroup \(H\subset G\)
acts on \(N\) in the relevant category. Let
\(\varphi:G\times N\to M\) be a submersion satisfying
\[
 \varphi(gg',n)=g\cdot\varphi(g',n),
 \qquad
 \varphi(g,h\cdot n)=\varphi(gh,n)
 \qquad (g,g'\in G,\ h\in H,\ n\in N).
\]
For every character \(\chi\) of \(G\) there is a unique linear map
\[
 \operatorname{res}^{\chi}_{\varphi}:
 \Ctemp(M)^\chi\longrightarrow \Ctemp(N)^{\chi|_H}
\]
characterized by
\[
 \varphi^*T=\chi^{-1}\otimes\operatorname{res}^{\chi}_{\varphi}(T).
\]
See \cite[Lemma~2.7 and Section~2.3]{JiangSunZhu}.
The first equivariance identity forces the factor \(\chi^{-1}\)
on \(G\), and the second gives the transformation law on \(N\).
The coefficient on \(N\) is recovered by tensoring each test on \(N\)
with a compactly supported density \(\mu\) on \(G\) satisfying
\(\int_G\chi(g)^{-1}\,d\mu(g)=1\).
Proposition~\ref{prop:prelim-submersion} gives temperedness, and
injectivity of pullback shows that vanishing of the coefficient implies
vanishing on the image of \(\varphi\).
The same construction on products applies to auxiliary variables.
\hyperref[app:pencil-normal]{Appendix~C} gives the local maps for the
pencil strata.

\phantomsection
\label{lem:supported-schwartz-pullback}
\begin{supportedPullback}
Let \(f:M\to X\) be Nash or locally analytic, in the corresponding
setting of Proposition~\ref{prop:prelim-submersion}. Let \(S\subset M\)
and \(Z\subset X\) be closed, and suppose that an open neighborhood
\(U\) of \(S\) satisfies \(f^{-1}(Z)\cap U=S\) and that \(f|_U\)
is a submersion. In the Nash case the sets are semialgebraic.
Then there is a unique pullback
\[
 f^*:\Ctemp(X;Z)\longrightarrow\Ctemp(M;S)
\]
whose restriction to \(U\) is the ordinary submersion pullback.
For \(T\in\Ctemp(X;Z)\) its support is
\(S\cap f^{-1}(\operatorname{supp}T)\).
\end{supportedPullback}

\begin{proof}
The submersion pullback on \(U\) is tempered. Testing in projection
coordinates with product densities of fiber integral one gives its
exact support \(S\cap f^{-1}(\operatorname{supp}T)\).
Choose \(\alpha=1\) near \(S\) from a tempered partition subordinate
to \(U,M\setminus S\) \cite[Theorems~5.2.1 and~5.4.3]{AGNash},
or a disjoint compact open refinement in the locally analytic case.
In both cases \(\mu\mapsto(\alpha\mu)|_U\) is continuous on Schwartz
tests. Pairing with \((f|_U)^*T\) gives the required extension,
since the cutoff is one near \(S\). Its support lies in \(S\subset U\),
so the restriction determines it uniquely.
\end{proof}

In the locally closed case one first works in an open set in which
the supports are closed, as in the supported pullback of
\cite[Lemma~5.4]{SunZhuArch}. In
\hyperlink{paper.source.lemma.C.6}{Lemma~C.6} and
\hyperlink{paper.source.remark.C.7}{Remark~C.7} of
\hyperref[app:pencil-normal]{Appendix~C}, the source support is the
zero section in the transverse variables and the target support is
the chosen pencil stratum times the auxiliary space. The tangent-space
conditions there give the submersion near the source support.

For a generalized section supported on a single Archimedean orbit,
equivariance transports a local bound on normal order along the orbit.
Frobenius descent tests its leading normal coefficient in the
stabilizer eigenspace of the bundle fiber in \hyperref[sec:normal-coefficients]{Section~1.6}. With
auxiliary variables this is the eigenspace of generalized sections
on the auxiliary space with values in that fiber. Vanishing at
each order gives vanishing on the orbit by downward induction.
The non-Archimedean test uses only order zero.

\chaptertitle{1.8 Generalized Harish--Chandra descent}
\label{sec:harish-chandra-descent}

Let a reductive algebraic \(k\)-group \(\mathrm{L}\), possibly disconnected,
act algebraically on a smooth affine \(k\)-variety \(X\).
Put \(L=\mathrm{L}(k)\).
A point \(x\in X(k)\) is called \emph{semisimple} if \(L\cdot x\)
is closed in the analytic topology. This is equivalent to closedness
of the algebraic orbit in \(X\) \cite[Theorem~2.3.8]{AGDescent}.
Write \(\mathrm{L}_x\) for the algebraic stabilizer,
\(L_x=\mathrm{L}_x(k)\) for its group of \(k\)-points, and
\(\mathbf N_x=T_xX/T_x(\mathrm{L}\cdot x)\) for the algebraic normal space.
By \cite[Corollary~2.3.5]{AGDescent}, its \(k\)-points identify with
the analytic normal space
\[
 N_x=\mathbf N_x(k)\simeq T_x(X(k))/T_x(L\cdot x).
\]
The group \(L_x\) acts on \(N_x\) by the differential at \(x\).
The analytic Luna slice theorem gives an equivariant retraction
from an invariant open neighborhood of the orbit onto the orbit.
Its fiber at \(x\) identifies equivariantly with a saturated
open neighborhood of \(0\) in \(N_x\), meaning a preimage of an
open set under the map \(q_x:N_x\to(\mathbf N_x/\!/\mathrm{L}_x)(k)\)
induced by the affine quotient \cite[Theorem~2.3.17]{AGDescent}.

For an action on a manifold, a positive density \(\mu\) has
\emph{pullback Jacobian character} \(J\) if \(h^*\mu=J(h)\mu\).
Two density trivializations on the ambient and normal spaces have
matching Jacobian characters if the normal character is the
restriction of the ambient character to the corresponding stabilizer.

\begin{chapterOneTheorem}[Generalized Harish--Chandra descent]
\label{thm:generalized-hc-descent}
Let \(\mathrm{L}\) act on \(X\) as above. In each part assume the ambient
space and each normal space in the implication admit positive smooth
densities with matching Jacobian characters. In \textup{(ii)} assume
also that multiplication by these densities identifies Schwartz
functions with Schwartz densities.
\begin{enumerate}[label=\textup{(\roman*)}]
\item Let \(K\subseteq L\) be an open subgroup and let \(\chi\)
  be a smooth character of \(K\). Set \(K_x=K\cap L_x\).
  If
  \[
   \Cgen(N_x)^{K_x,\chi|_{K_x}}=0
   \qquad\text{for every semisimple }x\in X(k),
  \]
  then \(\Cgen(X(k))^{K,\chi}=0\).
\item Let \(Z\) be another smooth affine \(k\)-variety with an
  algebraic \(\mathrm{L}\)-action, and let \(\chi\) be a smooth character of
  \(L\). Use the diagonal actions on \(X(k)\times Z(k)\) and
  \(N_x\times Z(k)\).
  If
  \[
   \Ctemp(N_x\times Z(k))^{L_x,\chi|_{L_x}}=0
   \qquad\text{for every semisimple }x\in X(k),
  \]
  then \(\Ctemp(X(k)\times Z(k))^{L,\chi}=0\).
\end{enumerate}
\end{chapterOneTheorem}

\begin{proof}
By \hyperref[sec:equivariance]{Section~1.5},
\((h^{-1})_*(\phi\mu)=J(h)(h^{-1}\cdot\phi)\mu\). Thus
\(T\mapsto[\phi\mapsto T(\phi\mu)]\) turns \(\chi\)-equivariance
into \(\eta=\chi J^{-1}\)-equivariance on test functions.
Matching Jacobians give the restriction of \(\eta\) on each normal
space. Apply \cite[Theorem~3.1.4]{AGDescent} for \textup{(i)} and
\cite[Theorem~2.2.15]{AGGLBranching} for Archimedean \textup{(ii)}.

For non-Archimedean \textup{(ii)}, let \(D\) be an
\(\eta\)-equivariant distribution on test functions. For semisimple
\(x\), use the Luna retraction \(U_x\times Z(k)\to L\cdot x\) and
Frobenius descent \cite[Theorem~2.5.7]{AGDescent}. Since \(L\) and
its reductive stabilizer \(L_x\) are unimodular, \(D|_{U_x\times Z(k)}\)
corresponds to an \(\eta|_{L_x}\)-equivariant distribution \(D_x\)
on the slice \(q_x^{-1}(V)\times Z(k)\), where \(V\) is open in the
quotient. If \(D_x(\phi)\ne0\), choose a compact open subset of \(V\)
containing the image of \(\operatorname{supp}\phi\) under
\((n,z)\mapsto q_x(n)\). Multiplying global tests by the pullback of
its indicator and restricting to the slice gives compactly
supported slice tests. The resulting equivariant distribution on
the full normal product is nonzero on the zero extension of
\(\phi\), contrary to the hypothesis. Thus \(D\) vanishes on every
\(U_x\times Z(k)\). The invariant open union of the \(U_x\)
contains every closed orbit and is therefore all of \(X(k)\)
\cite[Corollary~2.3.7]{AGDescent}.
\end{proof}

\paragraph{The Jacobian for double orbits.}\phantomsection
\label{sec:double-orbit-jacobian}
In \hyperref[sec:asai-period]{Section~3.3} and
\hyperref[paper:descent]{Section~4.5.1}, the base is a
matrix group \(G\) and the auxiliary space is \(E\times E^t\).
Write \(\mathbb H=H\times H\) and
\(\delta_E(h)=|\det(h|_E)|_k\). The trace pairing identifies \(E^t\)
with the dual of \(E\) for the specified actions. The pullback
Jacobian of the product of Haar density on \(G\) and additive
densities on \(E\times E^t\) is therefore
\[
 J(h_1,h_2)=\delta_E(h_1)\delta_E(h_2)^{-1}.
\]
Transposition has Jacobian one. It preserves the two-sided Haar
density on \(G\) and acts by a linear involution on \(E\times E^t\).
At a closed orbit with a symmetric representative \(g\), both
\(\mathbb H\) and \(\mathbb H_g\) are unimodular. Thus the
stabilizer acts on \(T_g(\mathbb H\cdot g)\) with determinant of
absolute value one. Its action on \(T_gG\) also has determinant
of absolute value one, by Haar invariance. The exact sequence
of orbit, ambient, and normal tangent spaces gives the same
property on \(N_g\). Transposition fixes \(g\) and acts by an
involution on \(N_g\), so its absolute determinant there is one.
The normal-product Jacobian on \(N_g\times E\times E^t\) is
therefore \(J\) restricted to the stabilizer in the extended group.
These are the matching Jacobian characters required in
Theorem~\ref{thm:generalized-hc-descent}\textup{(ii)}.

For more general vector systems, compatibility
means that the original system on the slice is the pullback of
the normal system along the slice embedding. The corresponding
descent theorem, including its Schwartz form for \(B\)-analytic
data, is \cite[Definition~3.1.5 and Theorem~3.1.6]{AGDescent}.

For the stronger variant, the affine quotient of a linear
representation \(W\) by \(L\) defines its null cone as the fiber
over the image of \(0\). The stronger form of descent takes an
additional implication on a normal quotient by its fixed vectors,
relating the complement of its null cone to the full quotient
\cite[Corollary~3.2.2]{AGDescent}. The arguments below use the
full normal spaces as input.

\chaptertitle{1.9 Fourier transform, support, and scaling}
\label{sec:fourier-tools}

We first define the Fourier transform on densities. We then
explain how the choice of test space affects the determinant
factor in the change of variables formula.
Fix a nontrivial unitary additive character \(\psi:k\to\mathbb C^\times\).
Let \(B:U\times V\to k\) be a nondegenerate bilinear form.
Define its Fourier transform by
\hypertarget{paper.source.equation.2.1}{}%
\begin{equation}\tag{2.1}
 \mathcal F_B:\Dschwartz(U)\longrightarrow\Cschwartz(V),
 \qquad
 \mu\longmapsto\left(v\longmapsto
      \int_U(\psi\circ B)(u,v)\,d\mu(u)\right).
\end{equation}
Let \(B^t:V\times U\to k\) be given by \(B^t(v,u)=B(u,v)\).
Haar densities \(\mu_U\in\Dens^+(U)\) and
\(\mu_V\in\Dens^+(V)\) are dual with respect to \(\psi\circ B\) if
\[
 \mathcal F_{B^t}\bigl((\mathcal F_B(f\mu_U))\mu_V\bigr)
   =f\circ m_{-1}
 \qquad (f\in\Cschwartz(U)),
\]
where \(m_{-1}(u)=-u\). Dual Haar densities give the identifications
\[
 \Dens(U)\otimes\Dens(V)\simeq\mathbb C,
 \qquad
 \Dens^r(U)\simeq\Dens^{-r}(V).
\]
Tensoring the density-to-function transform with
\(\Dens^{-1/2}(U)\simeq\Dens^{1/2}(V)\) gives the
topological linear isomorphism
\hypertarget{paper.source.equation.2.2}{}%
\begin{equation}\tag{2.2}
 \mathcal F_B:\Dschwartz[1/2](U)\longrightarrow
                  \Dschwartz[1/2](V).
\end{equation}
It extends by duality to the topological linear isomorphism
\hypertarget{paper.source.equation.2.3}{}%
\begin{equation}\tag{2.3}
 \mathcal F_B:\Dtemp[1/2](U)\longrightarrow
                  \Dtemp[1/2](V).
\end{equation}
Using \(\mu_U\) instead gives the topological linear isomorphism
\hypertarget{paper.source.equation.2.4}{}%
\begin{equation}\tag{2.4}
 \mathcal F_B:\Cschwartz(U)\longrightarrow\Cschwartz(V),
 \qquad f\longmapsto\mathcal F_B(f\mu_U).
\end{equation}
Its extension to tempered generalized functions is the topological
linear isomorphism
\hypertarget{paper.source.equation.2.5}{}%
\begin{equation}\tag{2.5}
 \mathcal F_B:\Ctemp(U)\longrightarrow\Ctemp(V),
\end{equation}
obtained by transposing the transform with pairing \(B^t\) on test
densities. For a symmetric pairing on \(U=V\), the self-dual Haar density
gives \(\Dens(U)\simeq\mathbb C\) and hence
\(\Dens^r(U)\simeq\mathbb C\). On \(k^{i\times1}\) we use the
standard symmetric bilinear form.

Let \(X\) be a Nash manifold at an Archimedean place and a locally
analytic \(k\)-manifold at a non-Archimedean place. The transform on
tempered generalized functions induces the topological linear
isomorphism
\hypertarget{paper.source.equation.2.6}{}%
\begin{equation}\tag{2.6}
 \mathcal F_B:\Ctemp(X\times U)\longrightarrow\Ctemp(X\times V),
\end{equation}
called the partial Fourier transform. For closed \(Z\subseteq X\times U\)
and \(Z'\subseteq X\times V\), write
\[
 \Ctemp_{\mathcal F_B}(X\times U;Z,Z')
 :=\{T\in\Ctemp(X\times U):\operatorname{supp}T\subseteq Z,\
          \operatorname{supp}\mathcal F_B T\subseteq Z'\}.
\]
We omit the transform subscript when it is fixed by the context.
Partial Fourier transform
commutes with restriction in \(X\). In particular, base support in
\(Y\times U\) becomes base support in \(Y\times V\).
Support on a zero section in selected vector variables gives,
after Fourier transform in those variables, polynomial dependence
on the dual variables at an Archimedean place and constant
dependence at a non-Archimedean place. This follows by transforming
the delta derivatives of \hyperref[sec:normal-coefficients]{Section~1.6}. The other variables remain
parameters of the generalized-function coefficients.

For \(a\in\mathrm{GL}(U)\), let \(a^t\in\mathrm{GL}(V)\) be its
transpose relative to \(B\), so \(B(au,v)=B(u,a^t v)\).
A change of variables gives
\[
 \mathcal F_B(f\circ a^{-1})
    =|\det a|_k(\mathcal F_B f)\circ a^t.
\]
For tempered generalized functions this becomes
\[
 (a^{-t})^*\mathcal F_B T
     =|\det a|_k\,\mathcal F_B(a^*T).
\]
On half-densities the scalar Jacobian is absorbed by the two
half-density lines, so \(\mathcal F_B\) intertwines pushforward by
\(a\) with pushforward by \(a^{-t}\).

\begin{chapterOneProposition}[Contraction at a supported zero section]
\label{prop:prelim-contraction}
Let \(T\) be a distribution on test functions on \(X\times W\)
supported on \(X\times\{0\}\). Suppose that for
\(b_t(x,w)=(x,t^{-1}w)\) one has
\(T(\phi\circ b_t)=c(t)T(\phi)\), where \(|c(t)|\to\infty\) as
\(|t|_k\to\infty\) along a sequence, with \(t>0\) at an
Archimedean place. Then \(T=0\).
\end{chapterOneProposition}

\begin{proof}
Let \(\rho(w)\) be a compactly supported smooth cutoff equal to one
near zero. The tests \(\rho(w)\phi(x,t^{-1}w)\) converge on a fixed
compact support to \(\rho(w)\phi(x,0)\), with all derivatives in the
Archimedean case and by eventual equality in the locally constant
case. By the support of \(T\), their values under \(T\) are
\(c(t)T(\phi)\). Boundedness and \(|c(t)|\to\infty\) give \(T(\phi)=0\).
\end{proof}

For comparison, the pullback by \(w\mapsto tw\) on a normal
delta derivative of order \(j\) in a \(d\)-dimensional \(k\)-space
has factor \(|t|_k^{-d}t^{-j}\), for positive real \(t\) in the
Archimedean case. In the non-Archimedean case it has factor
\(|t|_k^{-d}\) at order zero. These rules are used in \hyperref[app:equivariant-vanishing]{Appendix~D} after the normal
coefficient is recovered by descent.

\chaptertitle{1.10 Smooth representations, periods, and coinvariants}
\label{sec:representation-tools}

At an Archimedean place an admissible smooth representation of a
reductive group means a Casselman--Wallach representation, a smooth
Fr\'echet representation of moderate growth with a finitely generated
admissible Harish--Chandra module of $K$-finite vectors. We use the
Casselman--Wallach equivalence in the form recalled in
\cite[Section~1]{SunZhu}. The corresponding contragredient
$\pi^\vee$ is the Casselman--Wallach globalization of the
$K$-finite dual of the Harish--Chandra module. Over a non-Archimedean field we use smooth
representations, in which every vector is fixed by a compact open
subgroup. Admissibility means that every such fixed-vector space has
finite dimension. The contragredient is the smooth part of the
algebraic dual. In both cases the contragredient has a nondegenerate
invariant pairing with $\pi$. At Archimedean places all
intertwining maps are understood to be continuous.

In period and multiplicity statements, \(\widehat\otimes\) denotes
the completed projective tensor product. Over a non-Archimedean
field it agrees with the algebraic tensor product for the
countable-dimensional spaces with finest locally convex topologies
used in these statements.
The completed projective tensor product represents continuous
bilinear maps into complete locally convex spaces. For Fr\'echet
spaces a separately continuous scalar bilinear form is jointly
continuous by the Baire category theorem. \hyperref[sec:vector-gk]{Chapter~3} specifies
the topologies and uses separately continuous forms in its
abstract criterion.

\paragraph{Characters and coefficient periods.}
A continuous character \(\eta:H\to\mathbb C^\times\) also denotes the
one-dimensional representation on which \(h\) acts by multiplication
by \(\eta(h)\). We write \(\mathbb C\) for the trivial representation
and \(V|_H\) for restriction of a \(G\)-representation to \(H\).
Thus \(\operatorname{Hom}_H(V,\eta)\) is the space of
\(\eta\)-equivariant linear functionals on \(V\), including when \(V\)
is a tensor product.

For an \(H\)-representation \(\omega\), let
\(\mathrm B_H(\pi\times\omega,\mathbb C)\) be the space of separately
continuous bilinear forms \(B\) with
\[
 B(\pi(h)v,\omega(h)w)=B(v,w)\qquad(h\in H).
\]
In the local-field applications this is
\(\operatorname{Hom}_H(\pi\widehat\otimes\omega,\mathbb C)\), using
the tensor-product conventions above. Twisting a coefficient
representation \(S\) by \(\eta^{-1}\)
identifies
\[
 \operatorname{Hom}_H
 \bigl(\pi\widehat\otimes(\eta^{-1}\otimes S),\mathbb C\bigr)
 \simeq \operatorname{Hom}_H(\pi\widehat\otimes S,\eta).
\]
In particular, when \(S=\mathbb C\) this is the space of
\(\eta\)-equivariant functionals on \(\pi\).

If \(H\) acts linearly on a finite-dimensional \(k\)-space \(E\),
write \(\delta_E(h)=|\det(h|_E)|_k\).
Multiplication by a Haar density gives an \(H\)-equivariant
identification
\(\Dschwartz(E)\simeq\delta_E^{-1}\otimes\Cschwartz(E)\)
for the pushforward action on densities. When \(E\) is a matrix
space and inverse transpose preserves \(H\), its transpose space
\(E^t\) carries the action \(h\cdot v=(h^{-t}\cdot v^t)^t\).

For a locally convex coefficient space $V$ one may define a
$V$-valued tempered generalized function as a continuous linear map
$\Dschwartz(X)\to V$, with action
$(hT)(\mu)=h\bigl(T(h^{-1}\mu)\bigr)$.
The bundle conventions are given in
\hyperref[sec:schwartz-operations]{Section~1.4}.
In \hyperref[sec:vector-gk]{Chapter~3} we work directly with multilinear
functionals on tests and coefficient variables.

For irreducible admissible smooth \(\pi\), fixing the coefficient
variable in a bilinear period on \(\pi\times\omega\) gives a generalized
vector of \(\pi^\vee\) by contragredient biduality.
\hyperref[sec:gk-proof]{Section~3.2} defines the action of Schwartz
densities on generalized vectors and proves its smoothing and
cyclicity properties in Lemma~\ref{lem:cyclicity}.

\paragraph{Coinvariants and smoothing.}
The full theta lift in \hyperref[paper:theta]{Section~4.3.2}
uses the dual description of Hausdorff coinvariants. The last lemma
records a smoothing argument on compact homogeneous spaces.

\begin{chapterOneLemma}[Dual of Hausdorff coinvariants]
\label{lem:hausdorff-coinvariants}
Let \(J\) act by continuous linear automorphisms on a Hausdorff
locally convex space \(V\). Put
\[
 M=\overline{\operatorname{span}}\{jv-v:j\in J,\ v\in V\},
 \qquad V_J=V/M.
\]
The quotient map induces a linear isomorphism
\((V_J)'\simeq (V')^J=M^\perp\) on continuous duals. If
\(Q:V\to W\) is a continuous linear map to a Hausdorff locally
convex space with a continuous linear right inverse and
\(\operatorname{im}Q'=M^\perp\), then \(Q\) induces a topological
isomorphism \(V_J\simeq W\).
\end{chapterOneLemma}

\begin{proof}
The quotient topology identifies \((V_J)'\) with
\(M^\perp=(V')^J\). By Hahn--Banach, the continuous duals of
\(W\) and \(V_J\) separate points, so \(\operatorname{im}Q'=M^\perp\)
gives \(\ker Q=M\). The inverse of the induced bijection \(V_J\to W\)
is the given continuous right inverse followed by the quotient map.
\end{proof}

\newpage
\begin{chapterOneLemma}[Smoothing on compact homogeneous spaces]
\label{lem:compact-homogeneous-smoothing}
Let \(K\) be a compact Lie group or a profinite group, \(L\) a closed
subgroup, and \(X=K/L\). In the profinite case smooth means locally
constant. There is a nonnegative smooth approximate identity
\((\rho_i)\) on \(K\), with integral one for probability Haar measure
\(dk\), such that for every \(T\in\Cgen(X)\) the averages
\[
 S_{\rho_i}T=\int_K \rho_i(k)\,k\cdot T\,dk
\]
are smooth functions and converge to \(T\) on every smooth test
density. If \(Y\) is another such homogeneous space for \(K\) and
\(Q:\Cgen(X)\to\Cgen(Y)\) is linear, \(K\)-equivariant, and weakly continuous
for the test-density pairings, then \(Q S_{\rho_i}=S_{\rho_i}Q\).
In particular, \(Q\) is determined by its restriction to smooth
functions, and injectivity on smooth functions implies injectivity
on \(\Cgen(X)\).
\end{chapterOneLemma}

\begin{proof}
Use the invariant probability densities on \(K\) and \(K/L\).
Transposing fiber averaging along \(K\to K/L\) lifts \(T\) to a
right \(L\)-invariant generalized function \(\widetilde T\) on \(K\).
The lift is injective and commutes with left translation. The average
on \(K\) is the function
\[
 g\longmapsto \bigl\langle\widetilde T,\rho(g\,\cdot^{-1})\,dk\bigr\rangle .
\]
It is right \(L\)-invariant and smooth by differentiation in the test
topology, or locally constant because \(\rho\) factors through a
finite quotient in the profinite case. It therefore descends to \(X\).
Smooth probability bumps at the identity, or normalized indicators
of shrinking open subgroups, give weak convergence to \(T\), since
translates of each test converge in its test topology.
Equivariance and weak continuity give \(Q S_{\rho_i}=S_{\rho_i}Q\)
by pairing with test densities. Weak convergence gives both
conclusions about \(Q\).
\end{proof}

\chapterheading{2}{Gelfand pairs and multiplicity one}
\label{sec:multiplicities}

We distinguish two questions about a period space. Distinction
asks whether the space is nonzero. Multiplicity one asks whether
its dimension is at most one. We formulate the second question for
triples \((G,H,\omega)\) and explain how the scalar criterion in
\hyperref[sec:scalar-gk]{Section~2.3} compares two such spaces.

\chaptertitle{2.1 Distinction and branching}

For a representation \(\pi\) of \(G\), an \(H\)-invariant functional
is a linear map \(\ell:\pi\to\mathbb C\) such that
\(\ell(\pi(h)v)=\ell(v)\) for all \(h\in H\) and \(v\in\pi\).
We call \(\pi\) \emph{\(H\)-distinguished} if
\(\operatorname{Hom}_H(\pi,\mathbb C)\ne0\), where \(\mathbb C\)
has the trivial action. For a character \(\eta\), nonvanishing of
\(\operatorname{Hom}_H(\pi,\eta)\) gives \(\eta\)-distinction.
For a representation \(\sigma\) of \(H\), the branching space is
\(\operatorname{Hom}_H(\pi|_H,\sigma)\).

\begin{chapterTwoDefinition}[Gelfand pair]
\label{def:gelfand-pair}
Let \(\mathrm{G}\) be a reductive algebraic group over a local field \(k\)
and put \(G=\mathrm{G}(k)\). Let \(H\) be a closed subgroup of \(G\)
and \(\omega\) a continuous representation of \(H\).
The triple \((G,H,\omega)\) is a \emph{Gelfand pair} if
\[
 \dim\operatorname{Hom}_H\bigl(\pi\widehat\otimes\omega,\mathbb C\bigr)
 \leq 1
\]
for every irreducible admissible smooth representation \(\pi\) of \(G\).
The tensor product carries the diagonal \(H\)-action and uses the
conventions of \hyperref[sec:representation-tools]{Section~1.10}.
\end{chapterTwoDefinition}

Taking \(\omega=\mathbb C\) with trivial action recovers the classical
\(\mathrm{GP1}\) property of \((G,H)\) in
\cite[Definition~8.1.2]{AGDescent}.

For reductive \(H\), the \emph{strong Gelfand property} of \((G,H)\)
is the bound \(\dim\operatorname{Hom}_H(\pi|_H,\sigma)\leq1\) for every
irreducible admissible smooth \(\pi\) of \(G\) and \(\sigma\) of \(H\).
Taking \(\sigma=\eta\) shows that
\((G,H,\eta^{-1})\) is a Gelfand pair for every smooth
character \(\eta\) in this case. For example,
\((\mathrm{GL}_{n+1}(\mathbb R),\mathrm{GL}_n(\mathbb R))\),
with the embedding \(h\mapsto\operatorname{diag}(h,1)\), has the
strong Gelfand property by \cite[Theorem~B]{AGGLBranching}.
The invariant pairing of \(\sigma\) with \(\sigma^\vee\)
injects \(\operatorname{Hom}_H(\pi|_H,\sigma)\) into
\(\operatorname{Hom}_H(\pi\widehat\otimes\sigma^\vee,\mathbb C)\).
Thus the Gelfand-pair property of \((G,H,\sigma^\vee)\) implies the
branching bound for that \(\sigma\).

\chaptertitle{2.2 Periods with coefficient representations}
\label{sec:coefficient-periods}

The bilinear periods \(\mathrm B_H(\pi\times\omega,\mathbb C)\)
of \hyperref[sec:representation-tools]{Section~1.10} recover ordinary
branching spaces when \(\omega\) is finite dimensional. A period \(B\)
gives the map \(v\mapsto[w\mapsto B(v,w)]\) in
\(\operatorname{Hom}_H(\pi,\omega^\vee)\). Separate continuity gives
continuity of its coordinate functionals, and diagonal invariance gives
equivariance. Composing an intertwiner with evaluation gives the
inverse construction. For an infinite-dimensional coefficient space,
a continuous functional need not belong to the smooth contragredient.
This is why \hyperref[sec:vector-gk]{Chapter~3} works directly with
bilinear forms.

\chaptertitle{2.3 Scalar Gelfand--Kazhdan criterion}
\label{sec:scalar-gk}

We state the scalar criterion first to make the role of the two
characters explicit. It bounds the product of two multiplicities,
one for \(\pi\) and one for \(\pi^\vee\). We derive it from the
vector-valued criterion proved independently in
\hyperref[sec:vector-gk]{Chapter~3}.

Let \(G\) be a real reductive group or a second-countable totally
disconnected locally compact Hausdorff group. Write \(\Dschwartz(G)\)
for its Schwartz densities. In the totally
disconnected case these are the compactly supported locally constant
densities, with the finest locally convex topology. We use the convention
on admissible smooth representations and intertwining maps from
\hyperref[sec:preliminaries]{Chapter~1}. For subgroups of \(G\), write
\[
 a_{h_1,h_2}(g)=h_1gh_2^{-1}.
\]
The action on \(\Dschwartz(G)\) is pushforward.

\begin{chapterTwoTheorem}[Character-twisted scalar criterion]
\label{thm:scalar-gk-twisted}
Let \(H_1,H_2\) be closed subgroups of \(G\) with continuous characters
\(\chi_i:H_i\to\mathbb C^\times\). Suppose there is a topological
anti-automorphism \(\sigma\) of \(G\) such that every
\(T\in\Ctemp(G)^{\chi_1^{-1}\boxtimes\chi_2^{-1}}\) satisfies
\(T(\sigma_*\mu)=T(\mu)\) for all \(\mu\in \Dschwartz(G)\). The superscript
refers to the \(H_1\times H_2\)-action \(a_{h_1,h_2}\).
Then every irreducible admissible smooth representation \(\pi\) of \(G\)
satisfies
\[
 \dim\operatorname{Hom}_{H_1}(\pi,\chi_1)\,
 \dim\operatorname{Hom}_{H_2}(\pi^\vee,\chi_2)\leq 1 .
\]
\end{chapterTwoTheorem}

\begin{proof}
Take \(\omega_i=\chi_i^{-1}\) in
Theorem~\ref{thm:vector-gk}, with \(\sigma_1,\sigma_2\) the identity maps of the
underlying lines. Any trilinear form has the expression
\(L(\mu,x,y)=xyT(\mu)\) for \(T(\mu)=L(\mu,1,1)\).
Its invariance is equivalent to
\[
 \chi_1(h_1)^{-1}\chi_2(h_2)^{-1}T((a_{h_1,h_2})_*\mu)
 =T(\mu),
\]
which is the pullback transformation law for the stated eigenspace.
The character-twist identification of \hyperref[sec:representation-tools]{Section~1.10} gives the two
\(\operatorname{Hom}\)-spaces in the statement. The paired period
inequality now gives the claimed bound.
\end{proof}

Taking \(\chi_1=\chi_2=1\) gives the untwisted bound. When
\(H_1=H_2=H\), the resulting multiplicity bound is property
\(\mathrm{GP2}\) in \cite[Definition~8.1.2]{AGDescent}.
For the scalar Archimedean criterion formulated in terms of generalized
matrix coefficients, see \cite[Theorem~2.3(a)]{SunZhu}.

For $G=\mathrm{GL}_n(k)$ the automorphism $g\mapsto g^{-t}$
takes each irreducible admissible smooth representation to its
contragredient \cite[Theorem~8.2.1]{AGDescent}. If it
preserves $H$ and identifies the two coefficient data, this
gives the equal-dimension step required for an individual bound.
For a branching example, the action on $G$ by conjugation of a
reductive subgroup allows a criterion for invariant bilinear
forms on a pair of irreducible representations
\cite[Corollary~2.5]{SunZhu}. For the geometric symmetry input
in the real general linear branching problem, see
\cite[Theorem~A]{AGGLBranching}.

Theorems~\ref{thm:vector-gk} and~\ref{thm:vector-gk-single} give
the corresponding paired and individual bounds with coefficient
representations. \hyperref[sec:equivariance]{Section~1.5} describes how
to formulate the required symmetry as a vanishing problem.

\chapterheading{3}{The vector-valued Gelfand--Kazhdan criterion}
\label{sec:vector-gk}
% Distinguish these PDF destinations from the earlier manually tagged equations.
\renewcommand*{\theHequation}{vectorGK.\arabic{equation}}

The vector-valued criterion is based on joint work with Fulin Chen and
Binyong Sun \cite[Theorems~1.1 and~1.3]{CSW}. A symmetry of trilinear
forms bounds the product of two period dimensions. A compatible
Chevalley automorphism then identifies the two period spaces and
gives an individual bound. The final section applies the criterion
to the local Asai Rankin--Selberg period.

\chaptertitle{3.1 Statement of the criterion}

Let \(G\) and \(\Dschwartz(G)\) be as in
\hyperref[sec:scalar-gk]{Section~2.3}. Let \(H_1,H_2\) be topological
groups with continuous injective homomorphisms into \(G\), and let
\(\omega_i\) be a continuous \(H_i\)-representation on a quasi-complete
Hausdorff locally convex complex vector space. The action of
\(H_1\times H_2\) on \(\Dschwartz(G)\times\omega_1\times\omega_2\)
is given by pushforward under \(a_{h_1,h_2}\) on densities
and by the respective actions on \(\omega_1,\omega_2\). In the
totally disconnected case \(\pi\) and \(\pi^\vee\) carry the finest
locally convex topology.

\begin{chapterThreeTheorem}[Paired period inequality]\label{thm:vector-gk}
Suppose there are a topological anti-automorphism \(\sigma\) of \(G\)
and topological linear isomorphisms \(\sigma_1:\omega_1\to\omega_2\)
and \(\sigma_2:\omega_2\to\omega_1\) such that every separately continuous
\(H_1\times H_2\)-invariant trilinear form \(L\) on
\(\Dschwartz(G)\times\omega_1\times\omega_2\) satisfies
\begin{equation}\label{eq:gk-symmetry}
 L(a,x,y)=L(\sigma_*a,\sigma_2y,\sigma_1x).
\end{equation}
Then for every irreducible admissible smooth representation \(\pi\)
of \(G\),
\[
 \dim \mathrm B_{H_1}(\pi\times\omega_1,\mathbb C)\,
 \dim \mathrm B_{H_2}(\pi^\vee\times\omega_2,\mathbb C)\leq 1.
\]
\end{chapterThreeTheorem}

A topological automorphism \(\sigma'\) of \(G\) is called
\emph{Chevalley} if every irreducible admissible smooth
representation \(\pi\) admits a topological linear isomorphism
\(J_\pi:\pi\to\pi^\vee\) with
\(J_\pi(gu)=\sigma'(g)J_\pi(u)\).

\begin{chapterThreeLemma}[Equality of period dimensions]
\label{lem:chevalley-periods}
Suppose a Chevalley automorphism \(\sigma'\) induces an isomorphism
\(H_1\to H_2\), and there is a topological linear isomorphism
\(\phi:\omega_1\to\omega_2\) with
\(\phi(hx)=\sigma'(h)\phi(x)\) for \(h\in H_1\).
Then for every irreducible admissible smooth representation \(\pi\),
pullback by \(J_\pi\times\phi\) gives an isomorphism
\[
 \mathrm B_{H_2}(\pi^\vee\times\omega_2,\mathbb C)
 \simeq \mathrm B_{H_1}(\pi\times\omega_1,\mathbb C).
\]
\end{chapterThreeLemma}

\begin{proof}
The equivariance of \(J_\pi\) and \(\phi\) gives \(H_1\)-invariance
after pullback. The inverse is pullback by
\(J_\pi^{-1}\times\phi^{-1}\), and both maps preserve separate
continuity.
\end{proof}

\begin{chapterThreeTheorem}[Vector-valued Gelfand--Kazhdan criterion]
\label{thm:vector-gk-single}
Under the hypotheses of Theorem~\ref{thm:vector-gk} and
Lemma~\ref{lem:chevalley-periods}, each of the spaces
\(\mathrm B_{H_i}(\pi\times\omega_i,\mathbb C)\) has dimension at most
one for every irreducible admissible smooth representation \(\pi\) of
\(G\). In the local-field setting of Definition~\ref{def:gelfand-pair},
both triples \((G,H_i,\omega_i)\) are Gelfand pairs.
\end{chapterThreeTheorem}

\begin{proof}
The paired inequality bounds the common dimension in
Lemma~\ref{lem:chevalley-periods} by one. Contragredient biduality
gives the same bound with \(\pi\) in the second period space.
Restriction to decomposable tensors injects the continuous
tensor-product periods into the corresponding bilinear period spaces.
\end{proof}

\begin{chapterThreeProposition}[Disjointness]\label{prop:disjoint}
If every separately continuous \(H_1\times H_2\)-invariant
trilinear form on \(\Dschwartz(G)\times\omega_1\times\omega_2\)
vanishes, then for every irreducible admissible smooth
representation \(\pi\) of \(G\), at least one of
\(\mathrm B_{H_1}(\pi\times\omega_1,\mathbb C)\) and
\(\mathrm B_{H_2}(\pi^\vee\times\omega_2,\mathbb C)\) is zero.
\end{chapterThreeProposition}

\chaptertitle{3.2 Proof of the paired inequality and disjointness}
\label{sec:gk-proof}

We follow \cite[Section~2]{CSW}. Fixing a coefficient vector turns
a period into a linear functional. We use convolution to compare
these functionals one coefficient vector at a time. The next
lemma explains why the resulting proportionality factor can be
chosen independently of that vector.

\begin{chapterThreeLemma}[Proportionality of bilinear forms]
\label{lem:slice-proportional}
Let \(B,B'\) be complex-valued bilinear forms on the product
\(V\times W\) of two complex vector spaces. If
\(B(v,w)=0\) implies \(B'(v,w)=0\) for all \(v,w\), then
\(B'=cB\) for some \(c\in\mathbb C\).
\end{chapterThreeLemma}

\begin{proof}
For each \(w\in W\) the kernel inclusion on \(V\) makes
\(B'(\cdot,w)\) a scalar multiple of \(B(\cdot,w)\), including when
both vanish. Hence \(B(\cdot,w)\mapsto B'(\cdot,w)\) defines a
linear map on the image of \(w\mapsto B(\cdot,w)\) in the
algebraic dual of \(V\). It sends each vector to a multiple
of itself. Comparing the images of two linearly independent
vectors and their sum shows that the two scalar factors agree.
The map is therefore scalar, with the result immediate when
the image has dimension at most one.
\end{proof}

The product on \(\Dschwartz(G)\) is convolution, denoted by \(*\).
For an irreducible admissible smooth representation \(V\), write
\(V^{-\infty}=(V^\vee)'\). If \(a^\vee\) is the pushforward
of \(a\in\Dschwartz(G)\) by inversion, then
\[
 \langle a\lambda,u\rangle=\langle\lambda,a^\vee u\rangle
 \qquad (\lambda\in V^{-\infty},\ u\in V^\vee).
\]
Inversion reverses convolution, so this action is associative.
We use the contragredient pairing to regard \(V\) as a subspace of
\(V^{-\infty}\).

\begin{chapterThreeLemma}[Cyclicity under convolution]\label{lem:cyclicity}
For every \(\lambda\in V^{-\infty}\), the map
\(a\mapsto a\lambda\) takes values in \(V\) and is continuous
as a map \(\Dschwartz(G)\to V\). It is surjective if \(\lambda\ne 0\).
\end{chapterThreeLemma}

\begin{proof}
In the real reductive case, smoothing and continuity follow from
\cite[Lemma~3.5]{SunZhu}. If \(a\lambda=0\) for every \(a\),
then \(\lambda\) annihilates \(a^\vee u\) for all \(a\) and
\(u\in V^\vee\). Smooth compactly supported approximate identities
give \(\lambda(u)=0\) for every \(u\), by continuity. Thus if
\(\lambda\ne 0\), the image of \(a\mapsto a\lambda\) is a nonzero
convolution submodule of \(V\). Algebraic irreducibility of \(V\)
as a Schwartz convolution module gives surjectivity
\cite[Lemma~2.2 and the references there]{CSW}.

In the totally disconnected case, \(a\) is left invariant under
some compact open subgroup \(K\). If \(e_K\) is its probability
Haar measure, then \(e_K*a=a\). Thus \(a\lambda=e_K(a\lambda)\)
is determined by its restriction to \((V^\vee)^K\). The
contragredient pairing restricts to a perfect pairing between
\(V^K\) and \((V^\vee)^K\), by averaging and admissibility.
It follows that \(a\lambda\) lies in \(V^K\). If \(\lambda(u)\ne0\)
for \(u\in V^\vee\), choose \(K\) fixing \(u\). Then
\(\langle e_K\lambda,u\rangle=\lambda(u)\ne0\).
The image is \(G\)-stable since \(g(a\lambda)=((L_g)_*a)\lambda\),
where \(L_g\) is left translation by \(g\). Irreducibility gives
surjectivity, and the finest locally convex topology of
\(\Dschwartz(G)\) gives continuity.
\end{proof}

\begin{chapterThreeLemma}[Convolution annihilators]
\label{lem:convolution-annihilators}
Let \(\lambda,\lambda'\in V^{-\infty}\). If for every
\(a\in\Dschwartz(G)\) one has
\(a\lambda=0\Rightarrow a\lambda'=0\), then \(\lambda'=c\lambda\)
for some \(c\in\mathbb C\).
\end{chapterThreeLemma}

\begin{proof}
If \(\lambda=0\), Lemma~\ref{lem:cyclicity} forces
\(\lambda'=0\). Otherwise that lemma and the annihilator inclusion
give a well-defined endomorphism \(a\lambda\mapsto a\lambda'\)
of \(V\). It is \(G\)-equivariant by left translation of \(a\).
In the real reductive case the continuous surjection
\(a\mapsto a\lambda\) is open by the Fr\'echet open mapping
theorem, so continuity of \(a\mapsto a\lambda'\) gives continuity
of the endomorphism. In the totally disconnected case continuity
follows from the topology of \(V\). Schur's lemma gives a scalar
endomorphism \cite[Lemma~2.3 and the references there]{CSW}.
Then every density annihilates \(\lambda'-c\lambda\), and another
application of Lemma~\ref{lem:cyclicity} proves the result.
\end{proof}

\begin{proof}[Proof of Theorem~\ref{thm:vector-gk}]
Assume that both period spaces are nonzero. Choose nonzero periods
\(\ell\) on \(\pi\times\omega_1\) and \(m\) on
\(\pi^\vee\times\omega_2\). For \(x\in\omega_1\) and \(y\in\omega_2\)
write \(\ell_x=\ell(\cdot,x)\) and \(m_y=m(\cdot,y)\). Define the
trilinear generalized matrix coefficient by
\begin{equation}\label{eq:period-coefficient}
 c_{\ell,m}(a,x,y)
   =\langle\ell_x,a m_y\rangle
   =\langle m_y,a^\vee\ell_x\rangle .
\end{equation}
Lemma~\ref{lem:cyclicity} makes both convolutions smooth vectors
and gives continuity in \(a\). The two expressions in
\eqref{eq:period-coefficient} give continuity in \(x\) and \(y\)
separately. Period invariance gives \(\ell_{h_1x}=h_1\ell_x\) and
\(m_{h_2y}=h_2m_y\) in the dual actions. Since
\(((a_{h_1,h_2})_*a)(h_2m_y)=h_1(a m_y)\), invariance of the
contragredient pairing gives \(H_1\times H_2\)-invariance of
\(c_{\ell,m}\).

The key point is that the densities annihilating \(m_y\) can be
described in terms of \(\ell\) alone once \(y\) is fixed.
Indeed, for \(y\in\omega_2\) and \(a\in\Dschwartz(G)\), we have
\begin{equation}\label{eq:period-annihilator}
\begin{aligned}
 a m_y=0
 &\iff c_{\ell,m}(b*a,x,y)=0
           &&\text{for all \(b\in\Dschwartz(G),\,x\in\omega_1\)}\\
 &\iff c_{\ell,m}(\sigma_*a*\sigma_*b,\sigma_2y,\sigma_1x)=0
           &&\text{for all \(b\in\Dschwartz(G),\,x\in\omega_1\)}\\
 &\iff (\sigma_*a)^\vee\ell_{\sigma_2y}=0 .
\end{aligned}
\end{equation}
For the first equivalence, if \(a m_y\ne0\), then the vectors
\(b(a m_y)\) fill \(\pi\) by Lemma~\ref{lem:cyclicity} and some
\(\ell_x\) is nonzero. The middle equivalence uses
\eqref{eq:gk-symmetry} and reversal of convolution under \(\sigma\).
For the last one, the coefficient in the second line is
\[
 \big\langle(\sigma_*a)^\vee\ell_{\sigma_2y},
             (\sigma_*b)m_{\sigma_1x}\big\rangle .
\]
The second entry ranges over \(\pi\) by
Lemma~\ref{lem:cyclicity}, taking \(x\) with \(m_{\sigma_1x}\ne0\)
and varying \(b\).

With \(\ell\) fixed, replacing \(m\) by any other nonzero period
\(m'\) leaves the right-hand side of \eqref{eq:period-annihilator}
unchanged. Thus \(m_y\) and \(m'_y\) have the same convolution
annihilator for each \(y\). Lemma~\ref{lem:convolution-annihilators}
gives proportionality of the slices, hence \(m(u,y)=0\) implies
\(m'(u,y)=0\) for all \(u\in\pi^\vee\) and \(y\in\omega_2\).
Lemma~\ref{lem:slice-proportional} gives \(m'=c m\).

With \(m\) fixed, replacing \(\ell\) by another nonzero period
\(\ell'\) leaves the left-hand side of
\eqref{eq:period-annihilator} unchanged. Since \(\sigma_2\) and
\(a\mapsto(\sigma_*a)^\vee\) are bijective, the slices \(\ell_x\)
and \(\ell'_x\) have the same convolution annihilator for every
\(x\in\omega_1\). The same two lemmas give \(\ell'=c'\ell\).
Both period spaces are therefore one-dimensional.
\end{proof}

\begin{proof}[Proof of Proposition~\ref{prop:disjoint}]
If both period spaces are nonzero, take nonzero periods \(\ell,m\)
and choose \(x,y\) with \(\ell_x,m_y\ne0\). By
Lemma~\ref{lem:cyclicity}, there is \(a\in\Dschwartz(G)\) with
\(\langle\ell_x,a m_y\rangle\ne0\).
Thus \eqref{eq:period-coefficient} is a nonzero separately
continuous invariant trilinear form, contrary to the hypothesis.
\end{proof}

\chaptertitle{3.3 The local Asai Rankin--Selberg period}
\label{sec:asai-period}

The Asai period pairs a representation of \(\mathrm{GL}_n(k')\)
with a Schwartz function on a row space over \(k\). We first
reduce uniqueness to transpose symmetry on the group. In
Lemma~\ref{lem:asai-group-transpose} we prove this symmetry by
descent to the known enhanced matrix transpose theorem, recalled
as Theorem~\ref{thm:gl-linear-transpose}.

\begin{chapterThreeTheorem}[Asai multiplicity one]\label{thm:asai}
Let \(k'/k\) be a quadratic extension of local fields of characteristic
zero, and let \(n\geq1\).
Put \(G=\mathrm{GL}_n(k')\), \(H=\mathrm{GL}_n(k)\), and
\(E=k^{n\times1}\), so \(E^t=k^{1\times n}\).
With \((h\varphi)(v)=\varphi(vh)\) on \(\Cschwartz(E^t)\), one has
\[
 \dim\operatorname{Hom}_H\bigl(\pi\widehat\otimes\Cschwartz(E^t),
                              \mathbb C\bigr)\leq 1
\]
for every irreducible admissible smooth representation \(\pi\) of \(G\).
\end{chapterThreeTheorem}

\begin{proof}
Use \(H_1=H_2=H\), \(\omega_1=\Dschwartz(E)\), and
\(\omega_2=\Dschwartz(E^t)\) in Theorem~\ref{thm:vector-gk-single}.
The coefficient actions are pushforward under \(u\mapsto hu\)
and \(v\mapsto vh^{-1}\), respectively. For \(\mathbb H=H\times H\),
a separately continuous invariant trilinear form \(L\) on
\(\Dschwartz(G)\times\omega_1\times\omega_2\) has kernel in
\(\Ctemp(G\times E\times E^t)^{\mathbb H}\) by
\hyperref[sec:schwartz-operations]{Section~1.4}.

Let \(\sigma(g)=g^t\), let \(\sigma_1:\omega_1\to\omega_2\)
be pushforward under \(u\mapsto u^t\), and put
\(\sigma_2=\sigma_1^{-1}\) and \(\phi=\sigma_1\).
Lemma~\ref{lem:asai-group-transpose} gives
\[
 L(\mu,a,b)=L(\sigma_*\mu,\sigma_2 b,\sigma_1 a).
\]
The automorphism \(\sigma'(g)=g^{-t}\) preserves \(H\) and is
Chevalley by \cite[Theorem~8.2.1]{AGDescent}, since transpose
preserves conjugacy classes. The identity \((hu)^t=u^th^t\)
gives \(\phi\omega_1(h)=\omega_2(\sigma'(h))\phi\).
The criterion bounds the invariant bilinear forms on
\(\pi\times\omega_1\) by one. The Fourier transform for \(B(u,v)=vu\)
identifies \(\omega_1\) with \(\Cschwartz(E^t)\), since
\((\mathcal F_B(h_*\mu))(v)=(\mathcal F_B\mu)(vh)\).
By \hyperref[sec:representation-tools]{Section~1.10} the same bound
holds for the tensor-product periods.
\end{proof}

\begin{chapterThreeLemma}[Asai transpose symmetry]
\label{lem:asai-group-transpose}
Let $k'/k$ be a quadratic extension of local fields of
characteristic zero and let $n\geq 1$. Put $G=\mathrm{GL}_n(k')$,
$H=\mathrm{GL}_n(k)$, \(E=k^{n\times1}\), and \(E^t=k^{1\times n}\).
Put \(\mathbb{H}=H\times H\). On \(X=G\times E\times E^t\)
use the \(\mathbb{H}\)-action and involution
\[
 (h_1,h_2)\cdot(g,u,v)=(h_1gh_2^{-1},h_1u,vh_2^{-1}),
 \qquad
 \tau(g,u,v)=(g^t,v^t,u^t).
\]
Every element of \(\Ctemp(X)^{\mathbb{H}}\) is \(\tau\)-invariant.
\end{chapterThreeLemma}

\begin{proof}
Put \(\breve{\mathbb{H}}=\langle\tau\rangle\ltimes\mathbb{H}\),
with \(\tau(h_1,h_2)\tau^{-1}=(h_2^{-t},h_1^{-t})\).
Let \(\breve\chi\) be the character of \(\breve{\mathbb{H}}\)
with \(\breve\chi|_{\mathbb{H}}=1\) and \(\breve\chi(\tau)=-1\).
It suffices to prove \(\Ctemp(X)^{\breve\chi}=0\).
We apply Theorem~\ref{thm:generalized-hc-descent}\textup{(ii)} on
the smooth affine base \(\operatorname{Res}_{k'/k}\mathrm{GL}_n\),
retaining \(E\times E^t\) with its full stabilizer action.
We first find a symmetric representative of each closed double
orbit. At such a representative, transpose acts on the normal
space itself, so we can compute its action one field factor at a time.

Let \(\gamma\) be the nonidentity field automorphism of \(k'/k\).
For \(x\) on a closed double orbit, the symmetrization
\(s=x\gamma(x)^{-1}\) is semisimple by
\cite[Proposition~7.2.1]{AGDescent}. It satisfies
\(\gamma(s)=s^{-1}\). Choose \(\alpha\in k'^\times\) with
\(\gamma(\alpha)=-\alpha\) and a norm-one scalar \(a\) such that
\(as+1\) is invertible. Such a scalar exists because the elements
\((1+t\alpha)/(1-t\alpha)\) for \(t\in k\) give infinitely many
choices and the determinant excludes only finitely many.
The Cayley transform
\[
 S=\alpha^{-1}(as-1)(as+1)^{-1}
\]
is \(k\)-rational. It is semisimple and generates the same
\(k'\)-algebra as \(s\), by the inverse fractional-linear formula.
Thus \(D=k[S]\) is a product of finite field extensions of \(k\)
and \(s\in (D\otimes_k k')^\times\).
Hilbert's Theorem~90 in each quadratic field factor, and
the identity \((b,b^{-1})=(b,1)/(1,b)\) in a split factor,
give \(c\in(D\otimes_k k')^\times\) with \(s=c/\gamma(c)\).
Since \(c^{-1}x=\gamma(c)^{-1}\gamma(x)\), the element \(c\)
lies in the same right \(H\)-coset as \(x\).

Write \(D=\prod_i F_i\) and \(k^n=\bigoplus_i F_i^{r_i}\).
Choose the symmetric matrix \(Q\) of the nondegenerate
\(k\)-bilinear form
\[
  (v,w)\longmapsto
  \sum_i \operatorname{Tr}_{F_i/k}(v_i^t w_i).
\]
The adjoint \(Z^\dagger=Q^{-1}Z^tQ\) fixes \(D\) and \(c\).
Hence \(g=Qc\) is a symmetric representative of the double orbit.
The equations \(h_1g=gh_2\) give
\(\mathbb{H}_g=\{(QhQ^{-1},h):h\in L\}\), where
\(L=\prod_i\mathrm{GL}_{r_i}(F_i)\).
Indeed, the condition that \(chc^{-1}\) is \(k\)-rational is
equivalent to commuting with \(c^{-1}\gamma(c)=s^{-1}\).
This is equivalent to commuting with \(S\), and \(c\) is central
in the scalar extension of \(L\).

We now compute the normal representation. Writing a tangent
vector at \(g\) as \(gZ\), we obtain
\[
 \mathfrak{gl}_n(k')/
 \bigl(\mathfrak{gl}_n(k)+
                  \operatorname{Ad}_{c^{-1}}\mathfrak{gl}_n(k)\bigr).
\]
Write \(\mathfrak l=\operatorname{Lie}(L)\). Projecting to the
\(\gamma\)-odd part of \(\mathfrak{gl}_n(k')\) identifies the
second subspace in the denominator with the image of
\(Z\mapsto(\operatorname{Ad}_{c^{-1}}Z-
\operatorname{Ad}_{\gamma(c)^{-1}}Z)/2\) for \(Z\in\mathfrak{gl}_n(k)\).
This map has kernel \(\mathfrak l\).
Its image is orthogonal to \(\mathfrak l\) under the trace
pairing, since \(c\) and \(\gamma(c)\) commute with
\(\mathfrak l\). The restriction of the trace pairing to
\(\mathfrak l=\bigoplus_i F_i^{r_i\times r_i}\) is nondegenerate
by separability of the \(F_i/k\). The dimension of the image is
\(n^2-\dim_k\mathfrak l\), so the copy \(\alpha\mathfrak l\)
represents the normal space. The ordinary stabilizer acts by
conjugation there. The differential of transpose in the left
coordinates is \(Z\mapsto c^{-1}Z^\dagger c\), which restricts
to \(Z^\dagger\) on \(\alpha\mathfrak l\). In \(F_i\)-coordinates
this is ordinary transpose.

For the coefficients write \(u=Qv_1\), \(v=v_2^tQ\) in
\(k\)-coordinates. Their stabilizer actions are the usual
column and dual row actions for the trace pairing, and transpose
exchanges \(v_1,v_2\). The enhanced normal space is therefore
the product, over \(i\), of the spaces
\[
 F_i^{r_i\times r_i}\times F_i^{r_i\times1}
                               \times F_i^{1\times r_i}
\]
with factorwise transpose. The trace pairing identifies the \(k\)-dual of
\(F_i^{r_i}\) with its \(F_i\)-dual. Each \(F_i\) is a local field
of characteristic zero, so Theorem~\ref{thm:gl-linear-transpose}
in \hyperref[sec:gl-multiplicity]{Chapter~4} applies to each factor. Testing in all other factors first and
using density of product tests gives invariance under each
factor involution and hence under their product.

The full acting group is the group of \(k\)-points of a reductive
semidirect product by the algebraic order-two group. Each closed
extended orbit contains a closed \(\mathbb H\)-orbit by
\cite[Proposition~2.3.6]{AGDescent}. Its symmetric representative
makes that \(\mathbb H\)-orbit stable under transpose, so the
two orbits coincide.

The \hyperref[sec:double-orbit-jacobian]{double-orbit Jacobian calculation}
identifies the normal-product Jacobian with the restriction of the
ambient one. The vanishing of
the \(\breve\chi|_{\breve{\mathbb{H}}_g}\)-eigenspaces on
\(N_g\times E\times E^t\) gives \(\Ctemp(X)^{\breve\chi}=0\)
by Theorem~\ref{thm:generalized-hc-descent}\textup{(ii)}.
\end{proof}

\chapterheading{4}{Multiplicity One Theorems for General Linear Groups}
\label{sec:gl-multiplicity}
\noindent\textit{Joint work with Fulin Chen and Binyong Sun.}\par

\begingroup
\newcommand{\C}{\mathbb C}
\newcommand{\GL}{\mathrm{GL}}
\newcommand{\Hom}{\operatorname{Hom}}
\providecommand{\tr}{\operatorname{tr}}
\providecommand{\sgn}{\operatorname{sgn}}
\renewcommand{\theequation}{\chapterFourPaperNumber.\arabic{equation}}
\renewcommand{\theHequation}{glpaper.\theequation}
\allowdisplaybreaks[2]
\chapterFourStatementNumbering{4}
\chapterFourEquationNumbering{1}
\chapterFourHeading{subsection}{4.1}{Introduction}
\label{paper:introduction}
For a reductive algebraic \(k\)-group \(\mathrm G\) and an algebraic
\(k\)-subgroup \(\mathrm H\), the local period spaces in \cite{BZSV} have the form
\begin{equation}\label{glpaper:hom0}
 \Hom_{\mathrm H(k)}(\pi\widehat\otimes\omega,\eta),
\end{equation}
where \(\pi\) is an irreducible admissible smooth representation of
\(\mathrm G(k)\), \(\omega\) is a fixed smooth representation of
\(\mathrm H(k)\), and \(\eta\) is a smooth character of \(\mathrm H(k)\).
We use the field and matrix conventions of
\hyperref[sec:distribution-conventions]{Section~1.1} and the representation
and tensor product conventions of \hyperref[sec:representation-tools]{Section~1.10}.
For the Archimedean category, see also
\cite{BernsteinKroetz,CasselmanGlobalization} and \cite[Chapter~11]{WallachReductive}.

We prove that \eqref{glpaper:hom0} has dimension at most one for all
\(\pi\) and \(\eta\) in three general linear models, which include six
of the twelve infinite families in \cite[Tables~21 and~22]{MaoWanZhang}.
See \cite[Remark~1.2.2]{BZSV} for the role of multiplicity one in
the relative Langlands program.

Fix \(p,q\geq0\) and put \(H=\GL_p(k)\times\GL_q(k)\).
In families I, II and III, respectively, the ambient group is
\begin{equation}\label{glpaper:g}
 G=\GL_{p+q}({k}),\quad   \GL_{p+1}({k})\times \GL_q({k}), \quad\textrm{or}\quad  \GL_{p}({k})\times \GL_q({k}).
   \end{equation}
We embed \(H\) in \(G\) by block diagonal inclusion in family~I,
by \((a,b)\mapsto(\operatorname{diag}(a,1),b)\) in family~II,
and by the identity in family~III. The coefficient space \(E\)
and its \(H\)-action are given by
\[
\begin{array}{@{}lll@{}}
 & E & (a,b)\cdot x\\ \hline
 \mathrm{I} & k^{p\times1} & ax\\
 \mathrm{II} & k^{p\times q} & axb^{-1}\\
 \mathrm{III} & k^{p\times(q+1)} & ax\operatorname{diag}(b^{-1},1)
\end{array}
\]
The space $\mathrm C^{\varsigma}(E)$ of Schwartz functions on $E$
is a smooth representation of $H$ under the action
\[
(h\cdot \phi)(x):=\phi(h^{-1}\cdot x), \quad h\in H,\,  x\in E, \, \phi\in \mathrm C^{\varsigma}(E).
\]

\pagebreak[2]
The same multiplicity bound holds in all three families.\par\nopagebreak
\begin{chapterFourTheorem}
\label{glpaper:thm:reductive-multiplicity-one}\label{thm:gl-multiplicity}
With the notation as above, the inequality
\[
\dim \Hom_{H}
\bigl(\pi\widehat\otimes\mathrm C^{\varsigma}(E),\eta\bigr)
\leq 1
\]
holds for all irreducible admissible smooth representations
$\pi$ of $G$ and all characters $\eta$
of $H$.
\end{chapterFourTheorem}
The proof in \hyperref[paper:criterion]{Section~4.5.2}
uses the vector-valued criterion of Theorem~\ref{thm:vector-gk-single}.

\hypertarget{paper.source.remark.1.2}{}%
\begin{chapterFourRemark}\label{glpaper:linearp}
Evaluation at \(0\in k^{p\times1}\) makes the trivial representation of
\(\mathrm{GL}_p(k)\) a quotient of \(\Cschwartz(k^{p\times1})\).
Thus Theorem~\ref{thm:gl-multiplicity} for \(G=\mathrm{GL}_{p+q}(k)\)
implies uniqueness of twisted linear periods:
\hypertarget{paper.source.equation.1.3}{}%
\begin{equation}\label{glpaper:ulinear00}
 \dim\operatorname{Hom}_{\mathrm{GL}_p(k)\times\mathrm{GL}_q(k)}
   (\pi,\eta)\leq1
\end{equation}
for every irreducible admissible smooth representation \(\pi\) of
\(\mathrm{GL}_{p+q}(k)\) and every character \(\eta\) of
\(\mathrm{GL}_p(k)\times\mathrm{GL}_q(k)\).
For trivial \(\eta\) this was proved by Jacquet--Rallis in the
non-Archimedean case and by Aizenbud--Gourevitch in the Archimedean
case \cite{JacquetRallis,AGDescent}. For good characters, Chen--Sun
treated \(p=q\) and Lu treated \(|p-q|=1\)
\cite{ChenSunTwisted,LuLinearPeriods}. Li--Xiao established the
Archimedean case for all \(\eta\) \cite{LiXiaoTwisted}.

\end{chapterFourRemark}

\begin{chapterFourRemark}\label{glpaper:linearp2}
Similarly, Theorem~\ref{thm:gl-multiplicity} for
\(G=\mathrm{GL}_p(k)\times\mathrm{GL}_q(k)\) implies multiplicity one
for the local theta correspondence:
\hypertarget{paper.source.equation.1.4}{}%
\begin{equation}\label{glpaper:ulinear}
 \dim\operatorname{Hom}_{\mathrm{GL}_p(k)\times\mathrm{GL}_q(k)}
 \bigl(\Cschwartz(k^{p\times q}),\pi\widehat\otimes\sigma\bigr)\leq1
\end{equation}
for irreducible admissible smooth representations \(\pi\) of
\(\mathrm{GL}_p(k)\) and \(\sigma\) of \(\mathrm{GL}_q(k)\). This was
established in \cite[Theorem~1]{HoweTranscending} in the Archimedean case
and in \cite{MinguezHowe} in the non-Archimedean case.

\end{chapterFourRemark}

\hypertarget{paper.source.remark.1.4}{}%
\begin{chapterFourRemark}\label{glpaper:linearp3}
Let \(\pi\) and \(\sigma\) be irreducible admissible smooth representations
of \(\mathrm{GL}_{p+1}(k)\) and \(\mathrm{GL}_p(k)\), respectively.
There is a \(q\geq0\) and an irreducible admissible smooth
\(\mathrm{GL}_q(k)\)-representation \(\sigma_q\) with
\hypertarget{paper.source.equation.1.5}{}%
\begin{equation}\label{glpaper:ulinear25}
 \operatorname{Hom}_{\mathrm{GL}_p(k)\times\mathrm{GL}_q(k)}
   \bigl(\sigma_q\widehat\otimes\Cschwartz(k^{p\times q}),\sigma\bigr)
   \ne0.
\end{equation}
For example, Godement--Jacquet theory \cite{GodementJacquet}
gives \((q,\sigma_q)=(p,\sigma)\).
The resulting equivariant quotient
\(\pi\widehat\otimes\sigma_q\widehat\otimes\Cschwartz(k^{p\times q})
\twoheadrightarrow\pi\widehat\otimes\sigma\) and
Theorem~\ref{thm:gl-multiplicity} for
\(G=\mathrm{GL}_{p+1}(k)\times\mathrm{GL}_q(k)\) give the Bessel bound
\hypertarget{paper.source.equation.1.6}{}%
\begin{equation}\label{glpaper:ulinear3}
 \dim\operatorname{Hom}_{\mathrm{GL}_p(k)}
   (\pi\widehat\otimes\sigma,\mathbb C)\leq1.
\end{equation}
This was proved in \cite{AGRS} in the non-Archimedean case and
in \cite{AGGLBranching,SunZhuArch} in the Archimedean case.

\end{chapterFourRemark}

\begin{chapterFourRemark}\label{glpaper:linearp4}
The analogous argument with \(G=\mathrm{GL}_p(k)\times\mathrm{GL}_q(k)\)
gives the Fourier--Jacobi bound
\hypertarget{paper.source.equation.1.7}{}%
\begin{equation}\label{glpaper:ulinear4}
 \dim\operatorname{Hom}_{\mathrm{GL}_p(k)}
   \bigl(\pi\widehat\otimes\sigma\widehat\otimes
         \Cschwartz(k^{p\times1}),\mathbb C\bigr)\leq1
\end{equation}
for irreducible admissible smooth representations \(\pi,\sigma\) of
\(\mathrm{GL}_p(k)\), as in \cite{SunFJ,SunZhuArch}.
\end{chapterFourRemark}

\hypertarget{paper.source.section.3}{}%
\chapterFourEquationNumbering{3}
\chapterFourHeading{subsection}{4.2}{Main results on equivariant generalized functions}
\label{paper:equivariance}
\label{glpaper:sec:main-equivariant}

To apply Theorem~\ref{thm:vector-gk-single}, we need a symmetry
of kernels on \(G\times E\times E^t\). We first describe the
action on this space and then state the three linear results
used to prove the symmetry. We keep the notation of
\hyperref[paper:introduction]{Section~4.1}. Equation numbers follow the joint paper,
including (2.1)--(2.6) in \hyperref[sec:fourier-tools]{Section~1.9}.

Put \(\mathbb H=H\times H\). The group \(H\) acts on
\(E^t=\{x^t:x\in E\}\) by
\[
 h\cdot y=(h^{-t}\cdot y^t)^t
 = ya^{-1},\quad bya^{-1},\quad\text{or}\quad
      \operatorname{diag}(b,1)ya^{-1},
\]
in the three families, respectively. Here \(y\in E^t\), \(h=(a,b)\in H\),
and \(h^{-t}=(a^{-t},b^{-t})\). Let \(\mathbb{H}\) act on
\(G\times E\times E^t\) by
\hypertarget{paper.source.equation.3.1}{}%
\begin{equation}\label{glpaper:eq:gpact1}
 (h_1,h_2)\cdot(g,u,v)=(h_1gh_2^{-1},h_1\cdot u,h_2\cdot v).
\end{equation}
Define the involution
\hypertarget{paper.source.equation.3.2}{}%
\begin{equation}\label{glpaper:eq:gpact2}
 \tau:G\times E\times E^t\longrightarrow G\times E\times E^t,
 \qquad (g,u,v)\longmapsto(g^t,v^t,u^t),
\end{equation}
where transpose acts componentwise on \(G\). To recover the
period bound from the next theorem, we will take
\(\chi=\zeta^{-1}\boxtimes\zeta\) with \(\zeta=\eta\delta_E^{-1}\)
and apply the vector-valued criterion \cite{CSW}
in \hyperref[paper:criterion]{Section~4.5.2}.

\hypertarget{paper.source.theorem.3.1}{}%
\begin{chapterFourTheorem}\label{glpaper:thm:group-transpose}
Let \(\chi\) be a character of \(\mathbb{H}\) that is trivial on the
diagonal subgroup. Every tempered generalized function in
\(\Ctemp(G\times E\times E^t)^\chi\) is \(\tau\)-invariant.
\end{chapterFourTheorem}

In \hyperref[paper:descent]{Section~4.5.1}, descent at closed
double orbits reduces Theorem~\ref{glpaper:thm:group-transpose}
to Theorems~\ref{glpaper:thm:linear-transpose1}--\ref{thm:gl-linear-transpose}.
The first two involve pairs of matrices. The third concerns a
single matrix and also enters the proof of Asai multiplicity one.
For the descent principle, see \cite[Theorem~3.1.6]{AGDescent}
and \cite[Theorem~2.2.15]{AGGLBranching}.

\noindent\textit{The first action.}
The first factor acts on both the column and the row, and
\(\tau\) interchanges the two matrices as it transposes them.
Let \(\langle\tau\rangle=\{1,\tau\}\) act on \(H\) by
\((g,h)\mapsto(g^{-t},h^{-t})\), and set
\(\breve H=\langle\tau\rangle\ltimes H\) and
\(\mathfrak s_{p,q}=k^{p\times q}\times k^{q\times p}\).
On \(\mathfrak s_{p,q}\times k^{p\times1}\times k^{1\times p}\) the
action of \(\breve H\) is given by
\hypertarget{paper.source.equation.3.3}{}%
\begin{equation}\label{glpaper:acttildeh}
 \begin{aligned}
  (a,b)\cdot(x,y,u,v)&=(axb^{-1},bya^{-1},au,va^{-1}),\\
  \tau\cdot(x,y,u,v)&=(y^t,x^t,v^t,u^t).
 \end{aligned}
\end{equation}
Both \(\mathfrak s_{p,q}\) and \(k^{p\times1}\times k^{1\times p}\)
are \(\breve H\)-submodules.

\begin{chapterFourTheorem}\label{glpaper:thm:linear-transpose1}
Every $H$-invariant tempered generalized function
on $\mathfrak s_{p,q}\times {k}^{p\times1}\times {k}^{1\times p}$ is invariant under $\breve H$.
\end{chapterFourTheorem}

\noindent\textit{The second action.}
Here the column and the row transform under different factors,
and \(\tau\) transposes each matrix separately.
The involutive automorphism
\[
\GL_p({k})\times \GL_p({k})\rightarrow \GL_p({k})\times \GL_p({k}), \quad (a,b)\mapsto (b^{-t}, a^{-t})
\]
defines a semidirect product $\langle \tau\rangle\ltimes (\GL_p({k})\times \GL_p({k}))$. The space
\[
\mathfrak s_{p,p}
\times {k}^{p\times1}\times {k}^{1\times p}
\]
is a module of this semidirect product by setting
\begin{equation}\label{glpaper:eq:actiononC_p}
   (b,a)\cdot(x,y,u,v)
:=(bxa^{-1},ayb^{-1},au,vb^{-1})\quad \textrm{and}\quad \tau\cdot (x,y,u,v):=(x^t,y^t,v^t,u^t),
\end{equation}
where $(b,a)\in\GL_p({k})\times\GL_p({k})$, $(x,y)\in \mathfrak s_{p,p}$, and   $(u,v)\in{k}^{p\times 1}\times {k}^{1\times p}$. Both $\mathfrak s_{p,p}$ and $  {k}^{p\times1}\times {k}^{1\times p}$ are submodules.

\begin{chapterFourTheorem}
\label{glpaper:thm:linear-transpose2}
Let $\widetilde \chi:\langle \tau\rangle\ltimes (\GL_p({k})\times \GL_p({k}))\rightarrow \mathbb C^\times $ be a character such that $\widetilde \chi(\tau)=1$ and  $\chi:=\widetilde \chi|_{\GL_p({k})\times \GL_p({k})}$  is trivial
on the diagonally embedded subgroup $\GL_p({k})$.
Then
\[
\mathrm{C}^{-\xi}(\mathfrak s_{p,p}
\times {k}^{p\times1}\times {k}^{1\times p})^{\chi}=\mathrm{C}^{-\xi}(\mathfrak s_{p,p}
\times {k}^{p\times1}\times {k}^{1\times p})^{\widetilde \chi}.
\]
\end{chapterFourTheorem}

\noindent\textit{The third action.}
A single group acts by conjugation on a single matrix.
The involutive automorphism
\[
\GL_p({k})\rightarrow \GL_p({k}), \quad a\mapsto  a^{-t}
\]
defines a semidirect product $\langle \tau\rangle\ltimes \GL_p({k})$. The space
\[
{k}^{p\times p}
\times {k}^{p\times1}\times {k}^{1\times p}
\]
is a module of this semidirect product by setting
\begin{equation}\label{glpaper:eq:actiononC_p3}
   a\cdot(x,u,v)
:=(axa^{-1},au,va^{-1})\quad \textrm{and}\quad \tau\cdot (x,u,v):=(x^t,v^t,u^t),
\end{equation}
where $a\in\GL_p({k})$, $x\in{k}^{p\times p}$, and   $(u,v)\in{k}^{p\times 1}\times {k}^{1\times p}$. Both ${k}^{p\times p}$ and $  {k}^{p\times1}\times {k}^{1\times p}$ are submodules.

We recall the enhanced matrix transpose theorem
\cite{AGGLBranching,AGRS,SunZhuArch}.

\begin{chapterFourTheorem}
\label{glpaper:thm:linear-transpose3}\label{thm:gl-linear-transpose}
Every $\GL_p({k})$-invariant tempered generalized function
on ${k}^{p\times p}
\times {k}^{p\times1}\times {k}^{1\times p}$ is invariant under $\langle \tau\rangle\ltimes \GL_p({k})$.
\end{chapterFourTheorem}

\chapterFourEquationNumbering{4}
\chapterFourHeading{subsection}{4.3}{Proof of Theorem~\ref*{glpaper:thm:linear-transpose1}}
\label{paper:proof-first}
\label{glpaper:sec:linear-common}

If \(p=0\), the enhanced space in Theorem~\ref{glpaper:thm:linear-transpose1}
is a point for every \(q\). The action of \(\breve H\) is trivial, so
the theorem holds in this case. Assume \(p>0\) for the rest of this
section. In the parabolic notation we omit blocks of size zero.

We first use a partial Fourier transform to put both matrices
in \(k^{p\times q}\). Stacking them gives a single matrix with
\(2p\) rows. Taking \(\GL_q(k)\)-coinvariants then leads to a
representation on a Grassmannian. After reducing to \(q\ge p\),
we describe a \(p\)-plane by a frame and use the two square
blocks of that frame to form a matrix pencil.

\chapterFourHeading{subsubsection}{4.3.1}{A partial Fourier transform}
\label{paper:partial-fourier}
The pairing
\[
  B_q: {k}^{q\times p}\times {k}^{p\times q}\rightarrow {k}, \quad (x,y)\mapsto \tr(xy)
\]
yields the Fourier transform
\begin{equation}\label{glpaper:topiso}
 \mathcal F_{B_q}: \mathrm D_{1/2}^{\varsigma}({k}^{q\times p}) \rightarrow
 \mathrm D_{1/2}^{\varsigma}({k}^{p\times q}).
 \end{equation}
By tensoring with the identity map on $\mathrm D_{1/2}^{\varsigma}({k}^{p\times q})$, we obtain the  partial Fourier transform
\begin{equation}\label{glpaper:topiso4}
 \mathcal F_{B_q}:\mathrm D_{1/2}^{\varsigma}(\mathfrak s_{p,q})=\mathrm D_{1/2}^{\varsigma}({k}^{p\times q})\widehat \otimes \mathrm D_{1/2}^{\varsigma}({k}^{q\times p})
\rightarrow
 \mathrm D_{1/2}^{\varsigma}({k}^{2p\times q})=\mathrm D_{1/2}^{\varsigma}({k}^{p\times q})\widehat \otimes \mathrm D_{1/2}^{\varsigma}({k}^{p\times q}).
\end{equation}

Denote by $\omega_q$ the symplectic form on ${k}^{2p\times q}$ given by
\[
\omega_q(x,y)=\tr \left(x^t \begin{bmatrix}
    0 & 1_p\\
    -1_p & 0
\end{bmatrix}y\right).
\]
This yields the Fourier transform
\[
\mathcal F_{\omega_q}:
 \mathrm D_{1/2}^{\varsigma}({k}^{2p\times q})\rightarrow
 \mathrm D_{1/2}^{\varsigma}({k}^{2p\times q})
\]
which is involutive.
The involutive automorphism
\[
\GL_{2p}({k})\times \GL_q({k}) \rightarrow \GL_{2p}({k})\times \GL_q({k}), \quad (g,h)\mapsto \left(\begin{bmatrix}
    0&1_p\\
    -1_p & 0
\end{bmatrix} g^{-t}  \begin{bmatrix}
    0& -1_p\\
    1_p & 0
\end{bmatrix}, h^{-t}\right)
\]
 defines a semidirect product $\langle  \tau\rangle \ltimes (\GL_{2p}({k})\times \GL_q({k}))$.
 The natural representation  \[
 \GL_{2p}({k})\times \GL_q({k}) \curvearrowright \mathrm D_{1/2}^{\varsigma}({k}^{2p\times q})
 \]
 extends to a representation
  \[
 \langle  \tau\rangle \ltimes (\GL_{2p}({k})\times \GL_q({k})) \curvearrowright \mathrm D_{1/2}^{\varsigma}({k}^{2p\times q})
 \]
 by letting $\tau$ act through  the Fourier transform  $\mathcal F_{\omega_q}$.

 Recall the action of $\breve H$ on $\mathfrak s_{p,q}$ in \eqref{glpaper:acttildeh}, which induces a representation
 \[
 \breve H\curvearrowright \mathrm D_{1/2}^{\varsigma}(\mathfrak s_{p,q}).
 \]
 By the diagonal embedding of
 \[
 \GL_p({k})\rightarrow \GL_{2p}({k}), \quad g\mapsto  \begin{bmatrix}
     g&0\\
     0&g
 \end{bmatrix},
 \]
 we view $\breve H$ as a subgroup of $\langle  \tau\rangle \ltimes (\GL_{2p}({k})\times \GL_q({k}))$.

 \begin{chapterFourLemma}\label{glpaper:partf1}
   The partial Fourier transform  \eqref{glpaper:topiso4}  is an $\breve H$-equivariant topological linear isomorphism.
 \end{chapterFourLemma}

\chapterFourHeading{subsubsection}{4.3.2}{The full theta lift}
\label{paper:theta}

We now take coinvariants for the group acting on the columns.
For \(0\le i\le 2p\), let \(\mathrm{Gr}_i\) be the Grassmannian
of \(i\)-planes in \(k^{2p\times1}\). Write
\[
\mathcal S_i=\bigsqcup_{L\in \mathrm{Gr}_i} L
\]
for its tautological bundle. The tangent space at \(L\) is
\(\Hom(L,k^{2p\times1}/L)\), so the density bundle is
\begin{equation}\label{glpaper:eq:grassmannian-density-bundle0}
\Dens_{\mathrm{Gr}_i}=\Dens^i({k}^{2p\times 1})\otimes\Dens^{-2p}(\mathcal S_i).
\end{equation}

Set\[s=\min(p,q),\quad m=\max(p,q),  \quad \textrm{and}\quad l=\max(p-q,0). \]
For each $i\in \mathbb Z_{\geq 0}$, let $\det_i$ denote the determinant character of $\GL_i({k})$. Write $|\,\cdot\,|_{k}: {k}\rightarrow \mathbb R_{\geq 0}$ for the normalized absolute value.
Define a continuous linear map
\begin{equation}\label{glpaper:kpq0}
\begin{array}{rcl}
 \mathrm C^{\varsigma}({k}^{2p\times q})\otimes \mathrm{Dens}({k}^{s\times q})\otimes |\det_q|_{k}^{l}&\rightarrow &\mathrm C^{\varsigma}(\mathrm{Gr}_s, \Dens^{-m}(\mathcal S_s)), \\
\phi\otimes \mathrm d y\otimes 1 &\mapsto &\left(L\mapsto \left(\int_{{k}^{s\times q}}
       w(y)\phi(xy)\,\mathrm d y\right)\mu_x^{-m}\right),
       \end{array}
\end{equation}
where \(x:k^{s\times1}\to L\) is a frame for \(L\), viewed as a
\(2p\times s\) matrix. We write \(\mu_x\) for the pushforward
under \(x\) of the self-dual Haar measure on \(k^{s\times1}\).
The weight is
\[
 w(y)=\begin{cases}|\det y|_{k}^{p-q},&q<p,\\1,&q\ge p.\end{cases}
\]
The integral converges absolutely by Schwartz decay or
compact support. Under \(x\mapsto xa\), \(a\in\GL_s(k)\), the change
of variables \(y\mapsto ay\) multiplies the integral by
\(|\det a|_k^{-m}\), using \(q+\max(p-q,0)=m\).
The factor \(\mu_{xa}^{-m}=|\det a|_k^m\mu_x^{-m}\) cancels it.

The map \eqref{glpaper:kpq0} induces a continuous linear map
\begin{equation}\label{glpaper:kpq11}
\mathrm D_{1/2}^{\varsigma}({k}^{2p\times q})\rightarrow V_q:=\mathrm D_{1/2}^{\varsigma}(\mathrm{Gr}_s, \Dens^{p-m}(\mathcal S_s))\otimes D_{q},
\end{equation}
where
\[
D_q:=\mathrm{Dens}^{-1}({k}^{s\times q})\otimes  |{\det}_q|_{k}^{-l}  \otimes \mathrm{Dens}^{1/2}({k}^{2p\times q})\otimes \mathrm{Dens}^{-s/2}({k}^{2p\times 1}).
\]
The group \(\GL_{2p}(k)\) acts on the line \(D_q\) by
\(|\det_{2p}|_k^{(s-q)/2}\). Since \(s+l=p\), the factors in
the \(\GL_q(k)\)-action on \(D_q\) cancel. Thus \(\GL_q(k)\)
acts trivially on \(V_q\). Changing variables in
\eqref{glpaper:kpq0} shows that \eqref{glpaper:kpq11} intertwines
both group actions. The density formula
\eqref{glpaper:eq:grassmannian-density-bundle0} gives
\begin{equation}\label{glpaper:vqiso}
    V_q\cong \mathrm{Ind}_{P_{s, 2p-s}}^{\GL_{2p}({k})}\left(|{\det}_s|_{k}^{\frac{m-p}{2}} \otimes |{\det}_{2p-s}|_{k}^{\frac{s-q}{2}}\right)\qquad (\textrm{normalized smooth  induction})
\end{equation}
as a \(\GL_{2p}(k)\)-representation. Here \(P_{s,2p-s}\) denotes
the standard upper block triangular parabolic of type \((s,2p-s)\).
We use the same convention for other block sizes.

\paragraph{Grassmannian densities and normalized induction.}
\phantomsection\label{sec:grassmannian-half-densities}
At the standard \(s\)-plane \(L_0\), the Levi blocks \((A,B)\) of
\(P=P_{s,2p-s}\) act on \(T_{L_0}\mathrm{Gr}_s
=\operatorname{Hom}(L_0,k^{2p\times1}/L_0)\) by \(X\mapsto BXA^{-1}\).
The tangent determinant has absolute value \(\delta_P(A,B)^{-1}\),
where \(\delta_P(A,B)=|\det A|_k^{2p-s}|\det B|_k^{-s}\).
Thus the pushforward character of the half-density fiber is
\(\delta_P(A,B)^{1/2}\).
For a coefficient line of fiber character \(\sigma\), sections
correspond to functions with
\(f(gh)=\delta_P(h)^{-1/2}\sigma(h)^{-1}f(g)\) for \(h\in P\),
which is the normalized induction convention. The Grassmannian is
compact, so all smooth sections are Schwartz.
For the coefficient line \(\Dens^{p-m}(\mathcal S_s)\otimes D_q\) in
\eqref{glpaper:kpq11}, the identity \(s+m=p+q\) gives
\[
 \sigma(A,B)=|\det A|_k^{m-p}|\det A\det B|_k^{(s-q)/2}
 =|\det A|_k^{(m-p)/2}|\det B|_k^{(s-q)/2}.
\]
This recovers the inducing character in
\eqref{glpaper:vqiso}.

The map in \eqref{glpaper:kpq11} realizes the full theta lift of
the trivial representation.

\begin{chapterFourTheorem}\label{glpaper:ftheta}
The map \eqref{glpaper:kpq11} descends to an isomorphism of
representations of \(\GL_{2p}(k)\):
\begin{equation}\label{glpaper:fiso}
 (\mathrm D_{1/2}^{\varsigma}(k^{2p\times q}))_{\GL_q(k)}
 \xrightarrow{\sim} V_q.
\end{equation}
\end{chapterFourTheorem}

\begin{proof}
For \(q=0\) both spaces are lines and the map is evaluation at the
unique point. Assume \(q>0\).
In the Archimedean case the isomorphism induced by this integral
map is the full-lift result of \cite{ChenVanHaastrechtSun}.
The coinvariant space is already Hausdorff by
\cite[Theorem~1.1]{GengXue}.

In the non-Archimedean case the test space has the finest locally
convex topology by \hyperref[sec:locally-analytic-manifolds]{Section~1.3}.
Every linear functional is continuous, so every subspace is
closed by algebraic separation. In particular, the quotient
defining the coinvariants is Hausdorff.

Apply Fourier transform for the trace pairing between
\(k^{2p\times q}\) and \(k^{q\times 2p}\). It exchanges the left
and right half-density actions and realizes the coinvariants
as the full lift \(\Theta_{q,2p}(\mathbf 1_q)\) in the convention
of \cite[(1.0.1)]{ChenLiLongTangZou}.
If \(q\leq p\), the standard \(L\)-factor of \(\mathbf 1_q\) is
holomorphic at \((1+2p-q)/2\), since its rightmost real pole is
\((q-1)/2\). By \cite[Theorem~1.4]{ChenLiLongTangZou} the lift is
the normalized induction \(\mathbf 1_q\times\mathbf 1_{2p-q}\).
For \(p<q\leq 2p\), apply Theorem~1.7 of the same reference with
integer parameter \(p\). For \(q>2p\), apply Theorem~1.8 there
with the same parameter. Both give the normalized induction
from the \((p,p)\)-parabolic with exponents \((q-p)/2\) and
\((p-q)/2\). These are the representations in \eqref{glpaper:vqiso}.

To see that the integral map is surjective, work over a compact
open Grassmannian chart with a frame \(x_L\). Express a local
target section in that frame by a compactly supported locally
constant coefficient \(f(L)\). On the rank-\(s\) locus prescribe
the test function at \(x_Ly\) to be \(f(L)\rho(y)\), where \(\rho\)
is supported in a compact open subset of the full-rank matrices
and \(\int w(y)\rho(y)\,\mathrm dy=1\). Extend it by zero on the rest
of the rank-\(s\) locus. Since this locus is closed in the open set
of matrices of rank at least \(s\), the function extends there with
compact support and then by zero to the ambient matrix space.
Its integral gives the prescribed section. Finitely many such
charts suffice by compactness, so \eqref{glpaper:fiso} is a
surjection between isomorphic finite-length representations,
hence an isomorphism.
\end{proof}

In both cases Lemma~\ref{lem:hausdorff-coinvariants} identifies
\(V_q'\) with the continuous \(\GL_q(k)\)-invariant functionals on
\(\Dschwartz[1/2](k^{2p\times q})\).
By Howe duality and Theorem~\ref{glpaper:ftheta}, \(V_q\) has
a unique irreducible quotient as a \(\GL_{2p}(k)\)-representation.

Set
\[
 K_{\mathrm c}=\begin{cases}
 \mathrm O(2p),&{k}=\mathbb R,\\
 \mathrm U(2p),&{k}=\mathbb C,\\
 \GL_{2p}(\mathcal O_{k}),&{k} \text{\ is  non-Archimedean},
 \end{cases}
\]
viewed as a maximal compact subgroup of $\GL_{2p}({k})$.
Here $\mathcal O_{k}$ is the ring of integers of ${k}$.
In the compact picture of \eqref{glpaper:vqiso}, the fixed
vectors are the constant functions. Thus \(V_q^{K_{\mathrm c}}\)
is a line. We will use this line to compare two actions of \(\tau\).
\begin{chapterFourLemma}\label{glpaper:genk}
    The representation $\GL_{2p}({k}) \curvearrowright V_q$ is generated by the one-dimensional space $(V_q)^{K_\mathrm c}$.
\end{chapterFourLemma}
\begin{proof}
The unique irreducible quotient of \(V_q\) is spherical by
\cite[Theorem~1.3]{KudlaSweet} in the non-Archimedean case and by
\cite[Proposition~3.4]{HoweTranscending} and
\cite[Proposition~7.5]{AdamsTheta} in the Archimedean case.
The induced representation \eqref{glpaper:vqiso} has finite length
by \cite[Corollary following Corollary~6.3.8]{CasselmanPadic} in the
non-Archimedean case and \cite[Lemma~3.2]{VoganLanglandsUnitary}
in the Archimedean case.
Let \(W\) be the span of the translates of \(V_q^{K_{\mathrm c}}\),
taking its closure in the Archimedean case.
Compact averaging gives \((V_q/W)^{K_{\mathrm c}}=0\). If the quotient
were nonzero, it would have an irreducible quotient with no
\(K_{\mathrm c}\)-fixed vectors, contrary to sphericity.
\end{proof}

\chapterFourHeading{subsubsection}{4.3.3}{Reduction to the case \texorpdfstring{\(p\leq q\)}{p at most q}}
\label{paper:theta-fourier}

For \(q<p\) we will obtain \(V_q\) as a quotient of \(V_{2p-q}\).
The quotient map must also intertwine the involutions, so we first
describe the action of \(\tau\) on \(V_q\) for arbitrary \(q\).

Since \(\tau\) normalizes \(\GL_q(k)\), its Fourier action descends
to the \(\GL_q(k)\)-coinvariants. Transporting this action through
\eqref{glpaper:fiso} gives the unique extended action
\begin{equation}\label{glpaper:reptau}
 \langle  \tau\rangle \ltimes\GL_{2p}({k})
 \curvearrowright V_q
 \end{equation}
 such that the map \eqref{glpaper:fiso} is $\langle  \tau\rangle \ltimes\GL_{2p}({k})$-equivariant.

Since \(\tau\) also normalizes \(K_{\mathrm c}\), it preserves
the fixed line. The next lemma determines the sign of its action.

\begin{chapterFourLemma}\label{glpaper:tauk}
    Every vector in $(V_q)^{K_{\mathrm c}}$ is $\langle\tau\rangle$-invariant.
\end{chapterFourLemma}
\begin{proof}
By the definition of the action of $\tau$, we have a commutative diagram
\[
\begin{CD}
    \mathrm D_{1/2}^{\varsigma}({k}^{2p\times q})@>\eqref{glpaper:kpq11} >> V_q\\
    @V\mathcal F_{\omega_q}VV   @V\tau VV \\
    \mathrm D_{1/2}^{\varsigma}({k}^{2p\times q})@> \eqref{glpaper:kpq11} >> V_q\\
\end{CD}
\]
Choose a nonzero, nonnegative \(K_{\mathrm c}\)-invariant
Schwartz function \(\varphi\) such that
\[
    \mathcal F_{\omega_q} (\varphi \mu^{1/2})=\varphi' \mu^{1/2}\quad \textrm{for some  nonnegative function $\varphi'\in \mathrm C^{\varsigma}({k}^{2p\times q})^{K_{\mathrm c}}$},
\]
where \(\mu\) is a Haar measure on \(k^{2p\times q}\).
We may take the standard Gaussian at an Archimedean place and
the characteristic function of the standard lattice otherwise.
Since \(\mathcal F_{\omega_q}\) is an involution, it fixes
\((\varphi+\varphi')\mu^{1/2}\). The sum is positive near the
origin, so its image under \eqref{glpaper:kpq11} is nonzero.
This image spans the fixed line and is fixed by \(\tau\).

\end{proof}

When \(q\leq p\), \eqref{glpaper:vqiso} identifies \(V_q\) with
\(\mathrm{Ind}_{P_{q,2p-q}}^{\GL_{2p}(k)}\mathbb C\).
This is the space of smooth half-densities on \(\mathrm{Gr}_q\).
The inner product of two half-densities is the integral of their
product with complex conjugation, so its Hilbert completion is
unitary. In the compact picture \(K_{\mathrm c}\) acts transitively
on \(\mathrm{Gr}_q\), and the \(K_{\mathrm c}\)-fixed line in the
completion is already in \(V_q\). It is cyclic by
Lemma~\ref{glpaper:genk} and density of the smooth half-densities.
The orthogonal projection onto a closed invariant subspace of the
completion commutes with the group action. It acts on the fixed line
by \(0\) or \(1\) and hence, by cyclicity, is zero or the identity.

It follows that \(V_q\) is irreducible in the smooth category.
Indeed, every nonzero invariant subspace is dense in the Hilbert
completion. At an Archimedean place take the subspace to be closed
in the smooth topology. Its projections to \(K_{\mathrm c}\)-types
lie in it by compact averaging, and they fill the finite-dimensional
isotypic spaces by density. The \(K_{\mathrm c}\)-finite vectors
are dense in the smooth topology. At a non-Archimedean place average
over compact open subgroups contained in \(K_{\mathrm c}\).
On smooth vectors these averages are finite linear combinations
of translates, so they preserve any subrepresentation.
Density then gives all the finite-dimensional fixed spaces. Every smooth vector
is in one of these spaces.

\begin{chapterFourTheorem}\label{glpaper:qleqp}
Suppose $q\leq p$ and set $q':=2p-q$. Then the irreducible representation $ \langle  \tau\rangle \ltimes\GL_{2p}({k})
 \curvearrowright V_q$ is isomorphic to a quotient of $ \langle  \tau\rangle \ltimes\GL_{2p}({k})
 \curvearrowright V_{q'}$.

\end{chapterFourTheorem}
\begin{proof}
Put \(G_{2p}=\GL_{2p}(k)\). For a character \(\sigma\) of a
parabolic \(P\) inflated from its Levi, the product of sections
in \(\mathrm{Ind}_P^{G_{2p}}\sigma\) and
\(\mathrm{Ind}_P^{G_{2p}}\sigma^{-1}\) is a density on \(G_{2p}/P\).
Indeed the two normalized covariance relations multiply to
right covariance by \(\delta_P^{-1}\), in the convention of the
\hyperref[sec:grassmannian-half-densities]{Grassmannian model}.
Integration gives an invariant bilinear pairing. In the compact
picture it is the usual integral pairing, perfect on the finite
\(K_{\mathrm c}\)-types paired with their duals in the Archimedean
case and on compact-open fixed spaces in the non-Archimedean case.
This identifies the smooth contragredient of normalized induction
with \(\mathrm{Ind}_P^{G_{2p}}\sigma^{-1}\).

In particular \(V_q^\vee\simeq V_q\). Since \(q'\ge p\),
\eqref{glpaper:vqiso} gives
\[
 \begin{aligned}
 V_{q'} &\simeq \mathrm{Ind}_{P_{p,p}}^{G_{2p}}
       \bigl(|\det_p|_k^{(p-q)/2}\boxtimes|\det_p|_k^{(q-p)/2}\bigr),\\
 V_{q'}^\vee &\simeq \mathrm{Ind}_{P_{p,p}}^{G_{2p}}
       \bigl(|\det_p|_k^{(q-p)/2}\boxtimes|\det_p|_k^{(p-q)/2}\bigr).
 \end{aligned}
\]
A map \(V_{q'}\to V_q\) transposes under the invariant pairings to
a map \(V_q^\vee\to V_{q'}^\vee\). Smooth contragredient biduality
gives the inverse to this correspondence. We construct a nonzero
map \(V_q\to V_{q'}^\vee\).

Write \({}^{\mathrm{un}}\mathrm{Ind}\) for unnormalized smooth
induction. The embedding from the two-block parabolic to the refined
flag model is
\[
 \begin{aligned}
 V_q
 &\simeq {}^{\mathrm{un}}\mathrm{Ind}_{P_{q,q'}}^{G_{2p}}
      \bigl(|\det_q|_k^{q'/2}\boxtimes|\det_{q'}|_k^{-q/2}\bigr)\\
 &\hookrightarrow
 {}^{\mathrm{un}}\mathrm{Ind}_{P_{q,p-q,p}}^{G_{2p}}
      \bigl(|\det_q|_k^{q'/2}\boxtimes|\det_{p-q}|_k^{-q/2}
                    \boxtimes|\det_p|_k^{-q/2}\bigr).
 \end{aligned}
\]
The first line includes the factor \(\delta_{P_{q,q'}}^{1/2}\)
in the unnormalized inducing character, and the inclusion restricts
that character to \(P_{q,p-q,p}\subseteq P_{q,q'}\).
For induction in stages through \(P_{p,p}\), the first two blocks
have character
\[
 |\det_q|_k^{q'/2}\boxtimes|\det_{p-q}|_k^{-q/2}
 =\delta_{P_{q,p-q}}\,|\det_p|_k^{q/2}\big|_{P_{q,p-q}},
\]
where \(P_{q,p-q}\) is a parabolic of \(\GL_p(k)\).
The compact flag \(\GL_p(k)/P_{q,p-q}\) has density character
\(\delta_{P_{q,p-q}}\). Integrating its densities in the first
\(\GL_p(k)\)-factor thus gives a map to
\[
 {}^{\mathrm{un}}\mathrm{Ind}_{P_{p,p}}^{G_{2p}}
       \bigl(|\det_p|_k^{q/2}\boxtimes|\det_p|_k^{-q/2}\bigr).
\]
Dividing this unnormalized inducing character by
\(\delta_{P_{p,p}}^{1/2}
 =|\det_p|_k^{p/2}\boxtimes|\det_p|_k^{-p/2}\)
identifies the target with \(V_{q'}^\vee\).
A section of \(V_q\) positive in the compact picture pulls back
to a positive section on the refined flag and has nonzero fiber
integral. This also applies to a fiber that is a point when a
block is omitted.

Dualizing gives a nonzero \(G_{2p}\)-map \(A:V_{q'}\to V_q\).
Write \(\tau_i\) for the operator of \(\tau\) on \(V_i\).
Since \(\tau\) normalizes \(G_{2p}\), the map
\(\tau_q A\tau_{q'}^{-1}\) is also \(G_{2p}\)-equivariant.
The map \(A\) sends \(K_{\mathrm c}\)-fixed vectors to fixed
vectors, and both \(\tau_{q'}\) and \(\tau_q\) fix the respective
lines pointwise by Lemma~\ref{glpaper:tauk}.
Thus the two maps agree on the \(K_{\mathrm c}\)-fixed line of
\(V_{q'}\) and hence on \(V_{q'}\) by Lemma~\ref{glpaper:genk}
and continuity. Therefore \(A\) intertwines \(\tau\).
Its image is all of \(V_q\) by irreducibility, using closedness of
the image in the Casselman--Wallach category of
\hyperref[sec:representation-tools]{Section~1.10} at Archimedean places.
\end{proof}

We now treat \(q\ge p\). Conjugation by \(\tau\) preserves
\(P_{p,p}\) and the character
\(|\det_p|_k^r\otimes|\det_p|_k^{-r}\) for each \(r\in\mathbb C\).
We denote its extension to \(\langle\tau\rangle\ltimes P_{p,p}\)
that takes the value \(1\) at \(\tau\) by
\(1\otimes|\det_p|_k^r\otimes|\det_p|_k^{-r}\).

\begin{chapterFourTheorem}\label{glpaper:qqeqp}
    Suppose $q\geq p$ so that $s=p$. Then
    \[
V_q\cong \mathrm{Ind}_{\langle \tau\rangle \ltimes P_{p, p}}^{\langle  \tau\rangle \ltimes\GL_{2p}({k})}\left(1\otimes |{\det}_p|_{k}^{\frac{q-p}{2}} \otimes |{\det}_{p}|_{k}^{\frac{p-q}{2}}\right)
\]
as a representation of $\langle  \tau\rangle \ltimes\GL_{2p}({k})$.
\end{chapterFourTheorem}
\begin{proof}
By \eqref{glpaper:vqiso}, the two representations agree on
\(\GL_{2p}(k)\). In the induced model, \(\tau\) fixes the
normalized spherical vector since it normalizes \(K_{\mathrm c}\)
and fixes the base point with trivial action on its fiber.
Lemma~\ref{glpaper:tauk} gives the same action on the fixed line
in \(V_q\). Since that line generates \(V_q\) by
Lemma~\ref{glpaper:genk}, the two actions of \(\tau\) agree.
\end{proof}

The involutive automorphisms
\[
\GL_{p}({k})\rightarrow \GL_{p}({k}), \quad g\mapsto
   g^{-t}
\]
and
\[
\GL_{2p}({k}) \rightarrow \GL_{2p}({k}), \quad g\mapsto \begin{bmatrix}
    0&1_p\\
    -1_p & 0
\end{bmatrix} g^{-t}  \begin{bmatrix}
    0& -1_p\\
    1_p & 0
\end{bmatrix}
\]
define the two semidirect products below. The diagonal embedding
of \(\GL_p(k)\) induces the inclusion
 \[
  \langle  \tau\rangle \ltimes \GL_{p}({k})= \breve H/\GL_q({k})\subset (\langle  \tau\rangle \ltimes (\GL_{2p}({k})\times \GL_q({k})))/\GL_q({k})=\langle  \tau\rangle \ltimes \GL_{2p}({k}).
 \]

For \(r\in\mathbb C\), write
 \[
   \mathrm I_r:=\mathrm{Ind}_{\langle \tau\rangle \ltimes P_{p, p}}^{\langle  \tau\rangle \ltimes\GL_{2p}({k})}\left(1\otimes |{\det}_p|_{k}^{\frac{r}{2}} \otimes |{\det}_{p}|_{k}^{\frac{-r}{2}}\right).
 \]
Put \(W=k^{p\times1}\times k^{1\times p}\), with the action of
\(\langle\tau\rangle\ltimes\GL_p(k)\) in \eqref{glpaper:acttildeh}.
By Lemma~\ref{glpaper:partf1} and Theorem~\ref{glpaper:ftheta},
we can test the desired symmetry on
\(V_q\widehat\otimes\Dschwartz[1/2](W)\). Indeed, \(\GL_q(k)\)
acts trivially on the second factor, so an invariant continuous
bilinear form descends through the open quotient map in the
first variable. For \(q<p\), precomposition with the surjection
in Theorem~\ref{glpaper:qleqp} reduces the assertion to the case
\(2p-q>p\). For \(q\ge p\), Theorem~\ref{glpaper:qqeqp} identifies
\(V_q\) with \(\mathrm I_{q-p}\). Since every \(d\ge0\) occurs
for \(q=p+d\), Theorem~\ref{glpaper:thm:linear-transpose1} for
fixed \(p\) and all \(q\) is equivalent to the family of equalities
\[
 \Hom_{\GL_p(k)}(\mathrm I_d\widehat\otimes\Dschwartz[1/2](W),\mathbb C)
 =
 \Hom_{\langle\tau\rangle\ltimes\GL_p(k)}
    (\mathrm I_d\widehat\otimes\Dschwartz[1/2](W),\mathbb C)
 \qquad (d\in\mathbb Z_{\geq 0}).
\]
Write \(\sgn_p\) for the character of
\(\langle\tau\rangle\ltimes\GL_p(k)\) trivial on \(\GL_p(k)\) and
taking \(\tau\) to \(-1\). By the two eigenspace projections for
\(\tau\), the equality is equivalent to
\begin{equation}\label{glpaper:v0}
 \bigl((\mathrm I_d\widehat\otimes\Dschwartz[1/2](W))'\bigr)^{\sgn_p}=0.
\end{equation}

\chapterFourHeading{subsubsection}{4.3.4}{A linearization of (\ref*{glpaper:v0})}
\label{paper:linearization}
We pass from a \(p\)-plane to a choice of frame. This replaces
the Grassmannian by an open set of matrix pairs and introduces
a second copy of \(\GL_p(k)\) acting by changes of frame.
Fix \(d\in\mathbb Z_{\ge0}\). In this subsection we set \(q=p\)
in the definitions of $H$ and $\breve H$, so that
$H=\GL_p({k})\times\GL_p({k})$.
Form the fiber product
\[
 \Gamma:=(\langle\tau\rangle\ltimes P_{p,p})
 \times_{\langle\tau\rangle}\breve H
 =\{(\tau^i,m,h): i\in\{0,1\},\ m\in P_{p,p},\ h\in H\},
\]
and write $\xi_d$ for the character of $\Gamma$ given by
\[
\xi_d(\tau)=-1,\quad \xi_d|_H=1,\quad \xi_d(m)=|\det a/\det b|_{k}^{(d-p)/2},
 \quad m=\begin{pmatrix}a&*\\0&b\end{pmatrix}\in P_{p,p}.
\]
Let $\Gamma$ act on $\GL_{2p}({k})\times{k}^{p\times1}\times{k}^{1\times p}$
by
\begin{align}
m\cdot(g,u,v)&=(gm^{-1},u,v),\quad m\in P_{p,p},\\
 (a,b)\cdot(g,u,v)
 &=\bigl(\operatorname{diag}(a,a)g,au,va^{-1}\bigr),\quad (a,b)\in H,\\
\label{glpaper:eq:actiontau} \tau\cdot(g,u,v)
 &=\bigl(\tau g\tau^{-1},v^t,u^t\bigr).
\end{align}

\begin{chapterFourLemma}\label{glpaper:lem:linear-one-induced}
The equality~\eqref{glpaper:v0} is equivalent to
\begin{equation}\label{glpaper:eq:linear-one-induced-vanishing}
 \mathrm C^{-\xi}\bigl(
 \GL_{2p}({k})\times{k}^{p\times1}\times{k}^{1\times p}
 \bigr)^{\xi_d}
=0.
\end{equation}
\end{chapterFourLemma}
\begin{proof}
Put \(G'=\GL_{2p}(k)\), \(P=P_{p,p}\), \(X=G'/P\), and
\(r=(p+d)/(2p)\). The action on the fiber of \(\Dens_X^r\) at \(eP\)
is \(\delta_P^r\), where \(\delta_P(m)=|\det a/\det b|_k^p\)
for the Levi blocks \(a,b\) of \(m\).
By the induction convention of
\hyperref[sec:grassmannian-half-densities]{Section~4.3.2},
\(\mathrm I_d\simeq\Dschwartz[r](X)\).
The involution fixes \(eP\) and its tangent determinant there has
absolute value one, so the identification respects the extension
to \(\langle\tau\rangle\ltimes G'\).

The actions \((u,v)\mapsto(au,va^{-1})\) and
\((u,v)\mapsto(v^t,u^t)\) on \(W\) have absolute determinant one.
An additive Haar half-density on \(W\) is therefore invariant and
identifies \(\Dschwartz[1/2](W)\) with \(\Dschwartz(W)\).
By the product identification in
\hyperref[sec:schwartz-operations]{Section~1.4}, the continuous dual
in \eqref{glpaper:v0} is the space of tempered generalized sections
of the pullback of \(\Dens_X^{1-r}\) to \(X\times W\).

Pull back such a section to \(G'\times W\) and trivialize its
line using \(g_*\lambda_0\) at \((g,w)\), for a fixed nonzero
\(\lambda_0\in(\Dens_X^{1-r})_{eP}\). The resulting scalar
generalized function \(F\) satisfies, in the pullback sense,
\[
 F(gm,w)=\delta_P(m)^{-(1-r)}F(g,w)=\xi_d(m)F(g,w)
 \qquad (m\in P).
\]
This is the \(\xi_d|_P\)-eigencondition for the action
\(m\cdot(g,w)=(gm^{-1},w)\).
Conversely, on a product chart from a local section of \(G'\to X\),
this condition forces the dependence on the \(P\)-variable to be
the factor \(\xi_d\). Removing this factor gives the unique
descended section by
\hyperref[sec:frobenius-descent]{Section~1.7}.
The identification preserves temperedness. In the Nash case one
uses a finite cover by Nash trivializations, on which the transition
factors are powers of positive Nash functions. The coefficient on
each chart is recovered by pairing in the \(P\)-variable with a
compactly supported test density whose integral against \(\xi_d\)
is one. In the non-Archimedean case the same construction uses
compact open charts.

The trivialization respects left translation by \(G'\) and the
involution, since \(\tau\) fixes \(\lambda_0\). The remaining
action on \(W\) is the one in \eqref{glpaper:acttildeh}.
Thus the \(\sgn_p\)-eigenspace on the left identifies with the
\(\xi_d\)-eigenspace in
\eqref{glpaper:eq:linear-one-induced-vanishing}.
\end{proof}

Put
\[
 \Omega:=
 \{(C,B)\in({k}^{p\times p})^2:\ker C\cap\ker B=0\},
\]
and consider the canonical embedding
\begin{equation}\label{glpaper:eq:ebomega}
 \Omega\rightarrow{k}^{2p\times p},
 \qquad (C,B)\mapsto\binom{C}{B}.
\end{equation}
The image of \eqref{glpaper:eq:ebomega} consists of the matrices of rank $p$, and hence
 is the orbit of $\binom{I_p}{0}$ under the left multiplication action of $\GL_{2p}({k})$.
Write
\[
 N_p:=\left\{
 \begin{pmatrix}I_p&X\\0&b\end{pmatrix}:
 X\in{k}^{p\times p},\ b\in\GL_p({k})
 \right\}\subseteq \GL_{2p}({k})
\]
for the stabilizer of $\binom{I_p}{0}$, and write
$\pi:\GL_{2p}({k})\rightarrow\Omega$ for the quotient map.
Extend it to a surjective submersion
\[
 \pi:\GL_{2p}({k})\times{k}^{p\times1}\times{k}^{1\times p}
 \rightarrow\Omega\times{k}^{p\times1}\times{k}^{1\times p},
 \qquad (g,u,v)\mapsto(\pi(g),u,v).
\]
Then the pullback $\pi^*$ induces a canonical linear isomorphism
\begin{equation}\label{glpaper:eq:GL2ptoOmega}
 \pi^*:\mathrm C^{-\xi}\bigl(
 \Omega\times{k}^{p\times1}\times{k}^{1\times p}
 \bigr)
 \overset{\sim}{\rightarrow}
 \mathrm C^{-\xi}\bigl(
 \GL_{2p}({k})\times{k}^{p\times1}\times{k}^{1\times p}
 \bigr)^{N_p}.
\end{equation}
Since $\xi_d(n)=|\det n|_{k}^{(p-d)/2}$ for every $n\in N_p$,
we obtain a linear isomorphism
\begin{equation}\label{glpaper:eq:linear-one-descent}
 \mathrm C^{-\xi}\bigl(
 \GL_{2p}({k})\times{k}^{p\times1}\times{k}^{1\times p}
 \bigr)^{\xi_d|_{N_p}}
 \overset{\sim}{\rightarrow}
 \mathrm C^{-\xi}\bigl(
 \Omega\times{k}^{p\times1}\times{k}^{1\times p}
 \bigr),\quad T\mapsto (\pi^*)^{-1}(\theta_d T),
\end{equation}
where $\theta_d$ denotes the smooth function given by
\begin{equation}\label{glpaper:eq:muloperator}
 \GL_{2p}({k})\times{k}^{p\times1}\times{k}^{1\times p}
 \rightarrow\C,\qquad
 (g,u,v)\mapsto|\det g|_{k}^{(d-p)/2}.
\end{equation}

Let $H$ act on $\Omega\times{k}^{p\times1}\times{k}^{1\times p}$ by
\[
 (a,b)\cdot(C,B,u,v):=(aCb^{-1},aBb^{-1},au,va^{-1}),
\]
and let $\chi_d$ be the character of $H$ given by
\[
 \chi_d(a,b)=|\det a/\det b|_{k}^{p-d}
 \qquad((a,b)\in H).
\]

\begin{chapterFourLemma}\label{glpaper:lem:linear-one-descent}
The image of  $\mathrm C^{-\xi}\bigl(
 \GL_{2p}({k})\times{k}^{p\times1}\times{k}^{1\times p}
 \bigr)^{\xi_d|_{P_{p,p}\times H}}$ under the isomorphism \eqref{glpaper:eq:linear-one-descent} is
$\mathrm C^{-\xi}\bigl(
 \Omega\times{k}^{p\times1}\times{k}^{1\times p}
 \bigr)^{\chi_d}$.
\end{chapterFourLemma}

\begin{proof}The action of
$P_{p,p}\times H$   on
$\GL_{2p}({k})\times{k}^{p\times1}\times{k}^{1\times p}$ factors through the projection
\[
 P_{p,p}\times H\rightarrow P_{p,p}\times\GL_p({k}),
 \qquad (m,(a,b))\mapsto(m,a),
\]
where $\GL_p({k})$ acts through the embedding
$\GL_p({k})\rightarrow H$, $a\mapsto(a,I_p)$.
Under the identification $\Omega\cong\GL_{2p}({k})/N_p$, the induced
action on $\Omega\times{k}^{p\times1}\times{k}^{1\times p}$ agrees
with the given $H$-action via the isomorphism
\[
 (P_{p,p}\times\GL_p({k}))/(N_p\times\{1\})
 \simeq H,\qquad [(m,a)]\mapsto(a,c),
 \qquad m=\begin{pmatrix}c&X\\0&e\end{pmatrix}.
\]
The lemma then follows since multiplication by the function $\theta_d$
changes the character $\xi_d|_{P_{p,p}\times H}$ to $\chi_d$ via the above isomorphism.
\end{proof}

Under the identification in Lemma~\ref{glpaper:lem:linear-one-descent},
the pullback $\tau^*$ for the action in \eqref{glpaper:eq:actiontau}
induces an involution $\tau_d$ on
$\mathrm C^{-\xi}(\Omega\times{k}^{p\times1}\times{k}^{1\times p})^{\chi_d}$.
Write
\[
 \mathrm C^{-\xi}\bigl(
 \Omega\times{k}^{p\times1}\times{k}^{1\times p}
 \bigr)^{\chi_d,-1}
 :=
 \bigl\{T\in\mathrm C^{-\xi}\bigl(
 \Omega\times{k}^{p\times1}\times{k}^{1\times p}
 \bigr)^{\chi_d}:\tau_d T=-T\bigr\},
\]
which is the image of $ \mathrm C^{-\xi}\bigl(
 \GL_{2p}({k})\times{k}^{p\times1}\times{k}^{1\times p}
 \bigr)^{\xi_d}$ under \eqref{glpaper:eq:linear-one-descent}.
Then Lemma~\ref{glpaper:lem:linear-one-induced}
implies  that \eqref{glpaper:v0} is equivalent to
\begin{equation}\label{glpaper:eq:taud=-1}
 \mathrm C^{-\xi}\bigl(
 \Omega\times{k}^{p\times1}\times{k}^{1\times p}
 \bigr)^{\chi_d,-1}=0.
\end{equation}

\chapterFourHeading{subsubsection}{4.3.5}{Proof of (\ref*{glpaper:eq:taud=-1})}
\label{paper:first-vanishing}

We first rule out regular pencils by reducing to the single-matrix
theorem. Among all pencils in the supports of possible counterexamples,
we then choose one of maximal rank. The shear \(C\mapsto C+u(vB)\)
takes counterexamples to counterexamples under pullback. Hence the
perturbed pencil cannot exceed this maximal rank. This gives the
support condition needed in \hyperref[app:equivariant-vanishing]{Appendix~D}.

For every $t\in{k}^\times$, define two automorphisms of
$\GL_{2p}({k})\times{k}^{p\times1}\times{k}^{1\times p}$ by letting
\[
 (g,u,v)\mapsto \left(\begin{pmatrix}I_p&tI_p\\0&I_p\end{pmatrix}g,u,v\right)\quad\text{and}\quad
 (g,u,v)\mapsto
 \left(\begin{pmatrix}I_p&tuv\\0&I_p\end{pmatrix}g,u,v\right).
\]
Both automorphisms are $\Gamma$-equivariant and preserve the
function $\theta_d$.
Then the following lemma is immediate from \eqref{glpaper:eq:linear-one-descent}.

\begin{chapterFourLemma}\label{glpaper:lem:linear-one-shears}
For every $t\in{k}^\times$, the pullbacks under the automorphisms of
$\Omega\times{k}^{p\times1}\times{k}^{1\times p}$  given by
\begin{equation}
     (C,B,u,v)\mapsto(C+tB,B,u,v)\quad\text{and}\quad
 (C,B,u,v)\mapsto(C+tu(vB),B,u,v)
\end{equation}
preserve the space
$\mathrm C^{-\xi}\bigl(
 \Omega\times{k}^{p\times1}\times{k}^{1\times p}
 \bigr)^{\chi_d,-1}$.
\end{chapterFourLemma}

Let $U$ be a $\Gamma$-invariant open subvariety of
$\GL_{2p}({k})$.
Note that the isomorphism \eqref{glpaper:eq:linear-one-descent} is compatible
with restriction. Thus,  we have the commutative diagram
\begin{equation}\label{glpaper:eq:linear-one-descent-restriction}
\begin{array}{ccc}
 \mathrm C^{-\xi}\bigl(
 \GL_{2p}({k})\times{k}^{p\times1}\times{k}^{1\times p}
 \bigr)^{\xi_d}
 &\overset{\sim}{\rightarrow}&
 \mathrm C^{-\xi}\bigl(
 \Omega\times{k}^{p\times1}\times{k}^{1\times p}
 \bigr)^{\chi_d,-1}
 \\[4pt]
 \big\downarrow && \big\downarrow
 \\[4pt]
 \mathrm C^{-\xi}\bigl(
 U\times{k}^{p\times1}\times{k}^{1\times p}
 \bigr)^{\xi_d}
 &\overset{\sim}{\rightarrow}&
 \mathrm C^{-\xi}\bigl(
 \pi(U)\times{k}^{p\times1}\times{k}^{1\times p}
 \bigr)^{\chi_d,-1},
\end{array}
\end{equation}
where the vertical arrows are the restriction maps and
$\mathrm C^{-\xi}\bigl(
 \pi(U)\times{k}^{p\times1}\times{k}^{1\times p}
 \bigr)^{\chi_d,-1}$ is defined in the same way as for $\Omega$.

Consider the symmetric bilinear form
\begin{equation} \label{glpaper:eq:defEv}
    \begin{split}
        \operatorname{Ev}:\quad
 ({k}^{p\times1}\times{k}^{1\times p})
 \times({k}^{p\times1}\times{k}^{1\times p})
 &\rightarrow{k},\\
 ((u,v),(u',v'))&\mapsto v'u+vu'.
    \end{split}
\end{equation}
For $M=\GL_{2p}({k}),\Omega,U$ or $\pi(U)$, write
$\mathcal F_{\operatorname{Ev}}$ for the corresponding partial
Fourier transform on
$\mathrm C^{-\xi}(M\times{k}^{p\times1}\times{k}^{1\times p})$.
The pairing \(\operatorname{Ev}\) is \(\Gamma\)-invariant,
and \(\theta_d\) is independent of the Fourier variables. Hence
\begin{equation}\label{glpaper:eq:compatibleFEv}
    \text{every arrow in \eqref{glpaper:eq:linear-one-descent-restriction} commutes
with $\mathcal F_{\operatorname{Ev}}$.}
\end{equation}

For $\mathbf m=(C,B)\in ({k}^{p\times p})^2$, define its rank by
\[
 \operatorname{rank}\mathbf m
 :=\max_{[s:t]\in\mathbb P^1({k})}
       \operatorname{rank}(sC+tB).
\]
For $0\le i\le p$, set
\[
 \Omega_i:=\{\mathbf m\in\Omega:\operatorname{rank}\mathbf m\ge i\}.
\]

\begin{chapterFourLemma}\label{glpaper:lem:linear-one-singular-support}
Every element of
$\mathrm C^{-\xi}\bigl(
 \Omega\times{k}^{p\times1}\times{k}^{1\times p}
 \bigr)^{\chi_d,-1}$
is supported in
\[(\Omega\setminus\Omega_p)\times{k}^{p\times1}\times{k}^{1\times p}.\]
\end{chapterFourLemma}

\begin{proof}
Let $\langle\tau\rangle\ltimes\GL_p({k})$ act on
${k}^{p\times p}\times{k}^{p\times1}\times{k}^{1\times p}$
as in \eqref{glpaper:eq:actiononC_p3}. We view
$\langle\tau\rangle\ltimes\GL_p({k})$ as a subgroup of $\Gamma$ by the embedding
\[
 a\mapsto\bigl(\operatorname{diag}(a,a),(a,a)\bigr)
 \in P_{p,p}\times H,\qquad \tau\mapsto\tau.
\]
For $t\in{k}$, put $U_t:=\{(C,B)\in\Omega:\det(C+tB)\ne0\}$.
Note that
\[
 \pi^{-1}(U_0)=
 \left\{
 \begin{pmatrix}C&X\\B&D\end{pmatrix}\in\GL_{2p}({k}):
 \det C\ne0
 \right\},
\]
and every element of $\pi^{-1}(U_0)$ has the unique factorization
\begin{equation}\label{glpaper:eq:decmatrix}
 \begin{pmatrix}C&X\\B&D\end{pmatrix}
 =
 \begin{pmatrix}I_p&0\\BC^{-1}&I_p\end{pmatrix}
 \begin{pmatrix}C&X\\0&D-BC^{-1}X\end{pmatrix}.
\end{equation}

Consider the map
\[
\begin{aligned}
 \varphi:\quad
 \Gamma\times{k}^{p\times p}\times{k}^{p\times1}\times{k}^{1\times p}
 &\rightarrow
 \pi^{-1}(U_0)\times{k}^{p\times1}\times{k}^{1\times p},\\
 (\gamma,Y,u,v)&\mapsto\gamma\cdot(g_Y,u,v),
\end{aligned}
\]
where $g_Y:=\begin{pmatrix}I_p&0\\Y&I_p\end{pmatrix}$.
By \eqref{glpaper:eq:decmatrix}, the restriction of $\varphi$ to
$P_{p,p}\times{k}^{p\times p}\times{k}^{p\times1}\times{k}^{1\times p}$
is an isomorphism onto
$\pi^{-1}(U_0)\times{k}^{p\times1}\times{k}^{1\times p}$.
In particular, $\varphi$ is a surjective submersion.
Since $\xi_d|_{\langle\tau\rangle\ltimes\GL_p({k})}=\sgn_p$,
the \hyperlink{paper.source.lemma.2.1}{slice pullback lemma in Section~1.7} yields an injection
\[
 \operatorname{res}_{\varphi}^{\xi_d}:\quad
 \mathrm C^{-\xi}\bigl(
 \pi^{-1}(U_0)\times{k}^{p\times1}\times{k}^{1\times p}
 \bigr)^{\xi_d}
 \hookrightarrow
 \mathrm C^{-\xi}\bigl(
 {k}^{p\times p}\times{k}^{p\times1}\times{k}^{1\times p}
 \bigr)^{\sgn_p}.
\]
This, together with Theorem~\ref{glpaper:thm:linear-transpose3}, gives
\begin{equation}\label{glpaper:eq:U0vani}
 \mathrm C^{-\xi}\bigl(
 \pi^{-1}(U_0)\times{k}^{p\times1}\times{k}^{1\times p}
 \bigr)^{\xi_d}=0.
\end{equation}

Let $T\in\mathrm C^{-\xi}\bigl(
\Omega\times{k}^{p\times1}\times{k}^{1\times p}
\bigr)^{\chi_d,-1}$. Using \eqref{glpaper:eq:linear-one-descent-restriction} (with $U=\pi^{-1}(U_0)$) and \eqref{glpaper:eq:U0vani}, we get
\[
 T|_{U_0\times{k}^{p\times1}\times{k}^{1\times p}}=0.
\]
For $t\in{k}$, consider the pullback of $T$ under the automorphism (see Lemma~\ref{glpaper:lem:linear-one-shears})
\[
 \Omega\times{k}^{p\times1}\times{k}^{1\times p}
 \rightarrow\Omega\times{k}^{p\times1}\times{k}^{1\times p},
 \quad (C,B,u,v)\mapsto(C+tB,B,u,v),
\]
which gives
\[
 T|_{U_{-t}\times{k}^{p\times1}\times{k}^{1\times p}}=0.
\]
This proves the lemma.
\end{proof}

For a matrix $A\in {k}^{p\times p}$, set
\[\operatorname{col} A:= A{k}^{p\times 1}\subseteq {k}^{p\times 1}\quad\text{and}\quad \operatorname{row} A:= {k}^{1\times p} A\subseteq {k}^{1\times p}.\]
Furthermore, for $\mathbf m=(C,B)\in({k}^{p\times p})^2$, set
\begin{equation}\label{glpaper:eq:defcolrow}
    \operatorname{col}\mathbf m
 :=\bigcap_{[s:t]\in\mathbb P(\mathbf m)}
      \operatorname{col} (sC+tB)\
 \quad\text{and}\quad
 \operatorname{row}\mathbf m
 :=\bigcap_{[s:t]\in\mathbb P(\mathbf m)}
       \operatorname{row} (sC+tB),
\end{equation}
where $ \mathbb P(\mathbf m)
 :=\{[s:t]\in\mathbb P^1({k}):
       \operatorname{rank}(sC+tB)=\operatorname{rank}\mathbf m\}.$
For $0\le i\le p$, define
\[
 \mathcal A_{i,2}:=
 \left\{(\mathbf m,u,v)\in
 \Omega_i\times{k}^{p\times1}\times{k}^{1\times p}:
 \begin{array}{l}
  \operatorname{rank}\mathbf m=i\ \text{and}\\
  \bigl(u\in\operatorname{col}\mathbf m
  \ \text{or}\ vC,vB\in\operatorname{row}\mathbf m\bigr)
 \end{array}
 \right\},
\]
where $\mathbf m=(C,B)$, and
\[
\mathcal{T}_i:=\left\{
 T'\in\mathrm C^{-\xi}\bigl(
 \Omega\times{k}^{p\times1}\times{k}^{1\times p}
 \bigr)^{\chi_d,-1}:
T'|_{\Omega_i\times{k}^{p\times1}\times{k}^{1\times p}}\ne0
 \right\}.
\]

Suppose, to the contrary, that the space
$\mathrm C^{-\xi}\bigl(
 \Omega\times{k}^{p\times1}\times{k}^{1\times p}
 \bigr)^{\chi_d,-1}$ is nonzero.
Put
\[
 i_0:=\max\{i\in\{0,\ldots,p\}:\mathcal T_i\ne\varnothing\}.
\]
Then $i_0<p$ by Lemma~\ref{glpaper:lem:linear-one-singular-support}.

\begin{chapterFourLemma}\label{glpaper:lem:linear-one-rankone-support}
For every $T\in\mathcal T_{i_0}$, one has
\[
 \operatorname{supp}T\cap
 \bigl(\Omega_{i_0}\times{k}^{p\times1}\times{k}^{1\times p}\bigr)
 \subseteq\mathcal A_{i_0,2}.
\]
\end{chapterFourLemma}

\begin{proof} Let $T\in\mathcal T_{i_0}$ and take
$(\mathbf m,u,v)\in\operatorname{supp}T$ with
$\mathbf m=(C,B)\in\Omega_{i_0}$. By the maximality of $i_0$,
we have $\operatorname{rank}\mathbf m=i_0$.
By Lemma~\ref{glpaper:lem:linear-one-shears}, the pullback of $T$
under the automorphism
\[
\begin{aligned}
 \Omega\times{k}^{p\times1}\times{k}^{1\times p}
 &\rightarrow\Omega\times{k}^{p\times1}\times{k}^{1\times p},\\
 (C,B,u,v)&\mapsto(C-u(vB),B,u,v)
\end{aligned}
\]
belongs to
$\mathrm C^{-\xi}\bigl(
 \Omega\times{k}^{p\times1}\times{k}^{1\times p}
 \bigr)^{\chi_d,-1}$.
Its support contains $(C+u(vB),B,u,v)$, so the maximality of $i_0$
gives
\[
 \operatorname{rank}(C+u(vB),B)\le i_0.
\]

Pick $[s_0:t_0]\in\mathbb P(\mathbf m)$ and set $A=s_0C+t_0B$. Then
\begin{equation}\label{glpaper:eq:rankcond}
 \operatorname{rank}A=i_0
 \quad\text{and}\quad
 \operatorname{rank}\bigl(A+s_0u(vB)\bigr)
 \le\operatorname{rank}\bigl(C+u(vB),B\bigr)\le i_0.
\end{equation}
We claim that if $s_0\ne0$, then either $u\in\operatorname{col}A$
or $vC,vB\in\operatorname{row}A$.
Indeed, assume that $u\notin\operatorname{col}A$.
Choose $\lambda\in{k}^{1\times p}$ such that $\lambda A=0$
and $\lambda u=1$. Then
$\lambda(A+s_0u(vB))=s_0vB$, and hence
\[
 \operatorname{row}\bigl(A+s_0u(vB)\bigr)
 =\operatorname{row}A+{k}(vB).
\]
Together with \eqref{glpaper:eq:rankcond}, this shows that
$vB\in\operatorname{row}A$, and also
\[
 vC=s_0^{-1}(vA-t_0vB)\in\operatorname{row}A.
\]

Note that the subsets
\[
 \bigl\{[s:t]\in\mathbb P(\mathbf m):
   u\in\operatorname{col}(sC+tB)\bigr\}
 \quad\text{and}\quad
 \bigl\{[s:t]\in\mathbb P(\mathbf m):
   vC,vB\in\operatorname{row}(sC+tB)\bigr\}
\]
are Zariski closed in $\mathbb P(\mathbf m)$.
By the above claim, their union contains the dense open subset
$\{[s:t]\in\mathbb P(\mathbf m):s\ne0\}$. By irreducibility,
one of these two subsets equals $\mathbb P(\mathbf m)$.
The lemma follows from \eqref{glpaper:eq:defcolrow}.
\end{proof}

Fix a nonzero $T_0\in \mathcal{T}_{i_0}$ and
put
\[
0\ne f_0:=T_0|_{\Omega_{i_0}\times {k}^{p\times 1}\times {k}^{1\times p}}.
\]
By \eqref{glpaper:eq:compatibleFEv} and Fourier inversion,
\[
\mathcal{F}_{\operatorname{Ev}}(f_0)=\mathcal{F}_{\operatorname{Ev}}(T_0)|_{\Omega_{i_0}\times {k}^{p\times 1}\times {k}^{1\times p}}
\]
is nonzero as well. Applying Lemma \ref{glpaper:lem:linear-one-rankone-support} to $T_0$ and $\mathcal{F}_{\operatorname{Ev}}(T_0)$, we obtain
\[
f_0\in \mathrm C^{-\xi}_{\mathcal{F}_{\mathrm{Ev}}}\bigl(
\Omega_{i_0}\times{k}^{p\times1}\times{k}^{1\times p}; \mathcal{A}_{i_0,2},\mathcal{A}_{i_0,2}
 \bigr)^{\chi_d}.
\]
Here \(\chi_d\) corresponds to \(\eta=|\cdot|_k^{p-d}\).
Since \(p-d<p+1\), Theorem~\ref{glpaper:app:normal:singular-vanishing}
with \(j=2\) forces \(f_0=0\), contradicting our choice of \(T_0\).
This proves \eqref{glpaper:eq:taud=-1}, and hence
\eqref{glpaper:v0} and Theorem~\ref{glpaper:thm:linear-transpose1}.

\chapterFourEquationNumbering{5}
\chapterFourHeading{subsection}{4.4}{Proof of Theorem~\ref*{glpaper:thm:linear-transpose2}}
\label{paper:proof-second}
\label{glpaper:crossed:sec:crossed-fourier}

Three Fourier transforms play different roles in this proof.
The first turns the two matrices into a pencil. The second
reduces the range of the character exponent. The third acts
only on the column and row and lets us use induction on \(p\)
to control the support of the transform.

\chapterFourHeading{subsubsection}{4.4.1}{Three Fourier transforms}
\label{paper:three-transforms}
In this section, set $H=\GL_p({k})\times\GL_p({k})$ and
$\widetilde H=\langle\tau\rangle\ltimes H$ as in
Theorem~\ref{glpaper:thm:linear-transpose2}.
Denote by $C_p$ the $\widetilde H$-module
$\mathfrak s_{p,p}\times{k}^{p\times1}\times{k}^{1\times p}$
with the action \eqref{glpaper:eq:actiononC_p}. Explicitly,
\[
\begin{aligned}
 (b,a)\cdot(C,B,u,v)&=(bCa^{-1},aBb^{-1},au,vb^{-1})
 \qquad((b,a)\in H),\\
 \tau\cdot(C,B,u,v)&=(C^t,B^t,v^t,u^t).
\end{aligned}
\]
Then Theorem~\ref{glpaper:thm:linear-transpose2} is equivalent to
\begin{equation}\label{glpaper:eq:C_p=0}
 \mathrm C^{-\xi}(C_p)^{\widetilde\eta}=0
 \quad\text{for every character $\eta$ of ${k}^\times$}.
\end{equation}
Here and below, $\widetilde\eta$ denotes the character of
$\widetilde H$ given by
\[
 \widetilde\eta(\tau)=-1\quad\text{and}\quad
 \widetilde\eta(b,a)=\eta(\det b/\det a)
 \qquad((b,a)\in H).
\]

Equip $\mathfrak s_{p,p}\times{k}^{p\times1}\times{k}^{1\times p}$
with a second $\widetilde H$-action, given by
\[
\begin{aligned}
 (b,a)\cdot(C,B,u,v)&=(bCa^{-1},bBa^{-1},bu,va^{-1})
 \qquad((b,a)\in H),\\
 \tau\cdot(C,B,u,v)&=(C^t,B^t,v^t,u^t).
\end{aligned}
\]
Denote the resulting $\widetilde H$-module by $C'_p$.
The partial Fourier transform in the first matrix variable,
with respect to the pairing
\[
 \tr:{k}^{p\times p}\times{k}^{p\times p}\rightarrow{k},
 \qquad (C,C')\mapsto\tr(CC'),
\]
yields a linear isomorphism
\[
 \mathcal F_{\tr}:\quad
 \mathrm C^{-\xi}(C_p)^{\widetilde\zeta}
 \overset{\sim}{\rightarrow}
 \mathrm C^{-\xi}(C'_p)^{\widetilde{\zeta^{-1}|\cdot|_{k}^p}}
\]
for every character \(\zeta\) of \(k^\times\).
Here we have interchanged the names of the two group factors.
This accounts for the inverse character, while the determinant
of the action on the first matrix contributes the power \(p\).
Thus \eqref{glpaper:eq:C_p=0} is equivalent to
\begin{equation}\label{glpaper:eq:C_p'=0}
 \mathrm C^{-\xi}(C'_p)^{\widetilde\eta}=0
 \quad\text{for every character $\eta$ of ${k}^\times$}.
\end{equation}

In what follows, we fix a character $\eta$ of ${k}^\times$.
Write $s_\eta$ for the real number such that
$|\eta(t)|=|t|_{k}^{s_\eta}$ for $t\in{k}^\times$.
We equip $C'_p$ with the nondegenerate symmetric bilinear form
$\langle\cdot,\cdot\rangle_{C'_p}:C'_p\times C'_p\rightarrow{k}$
defined by
\[
 \langle(C,B,u,v),(C',B',u',v')\rangle_{C'_p}
 =\tr(C^tC')+\tr(B^tB')+u^tu'+v(v')^t.
\]
The corresponding Fourier transform gives a linear isomorphism
\begin{equation}
 \mathcal F_{\langle\cdot,\cdot\rangle_{C'_p}}:\quad
 \mathrm C^{-\xi}(C'_p)^{\widetilde\eta}
 \overset{\sim}{\rightarrow}
 \mathrm C^{-\xi}(C'_p)^{\widetilde\gamma}
 \qquad(\gamma:=\eta^{-1}|\cdot|_{k}^{2p+1}).
\end{equation}
Since $s_\gamma=2p+1-s_\eta$, this isomorphism implies that
\begin{equation}\label{glpaper:eq:redtop1/2}
\text{to prove \eqref{glpaper:eq:C_p'=0}
it suffices to show that}\ \mathrm C^{-\xi}(C'_p)^{\widetilde\eta}=0
 \quad\text{whenever }s_\eta\le p+\tfrac12.
\end{equation}

Finally, we equip
$\mathfrak s_{p,p}\times{k}^{p\times1}\times{k}^{1\times p}$
with a third $\widetilde H$-action, given by
\[
\begin{aligned}
 (b,a)\cdot(C,B,u',v')&=(bCa^{-1},bBa^{-1},au',v'b^{-1}),\\
 \tau\cdot(C,B,u',v')&=(C^t,B^t,(v')^t,(u')^t).
\end{aligned}
\]
Denote this $\widetilde H$-module by $C''_p$.
The partial Fourier transform with respect to the pairing
$\operatorname{Ev}$ in \eqref{glpaper:eq:defEv} gives a linear isomorphism
\begin{equation}\label{glpaper:eq:thirdFiso}
 \mathcal F_{\operatorname{Ev}}:\quad
 \mathrm C^{-\xi}(C'_p)^{\widetilde\eta}
 \overset{\sim}{\rightarrow}
 \mathrm C^{-\xi}(C''_p)^{\widetilde{\eta|\cdot|_{k}^{-1}}}.
\end{equation}

\begin{chapterFourLemma}\label{glpaper:crossed:lem:incidence}
Assume that $p\ge1$ and
$\mathrm C^{-\xi}(C'_{p-1})^{\widetilde\lambda}=0$
for every character $\lambda$ of ${k}^\times$.
Then for every $T\in\mathrm C^{-\xi}(C'_p)^{\widetilde\eta}$,
the support of $\mathcal F_{\operatorname{Ev}}T$ is contained in
\begin{equation}\label{glpaper:crossed:eq:incidence}
 \{(C,B,u',v')\in C''_p:v'Cu'=v'Bu'=0\}.
\end{equation}
\end{chapterFourLemma}

\begin{proof}
Put $\lambda:=\eta|\cdot|_{k}^{-1}$. In view of
\eqref{glpaper:eq:thirdFiso}, it suffices to prove that every
$S\in\mathrm C^{-\xi}(C''_p)^{\widetilde\lambda}$ is supported
in the set \eqref{glpaper:crossed:eq:incidence}.
Consider the $\widetilde H$-invariant open subset
\[
U:=\{(C,B,u',v')\in C''_p:v'Cu'\ne0\}.
\]
Define an embedding
\[
 j:{k}^\times\times{k}\times C'_{p-1}\rightarrow U,
 \qquad
 (c,d,x)\mapsto
 \left(
 \begin{pmatrix}c&0\\0&C_0\end{pmatrix},
 \begin{pmatrix}d&v_0\\u_0&B_0\end{pmatrix},e_1,e_1^t
 \right),
\]
where $x=(C_0,B_0,u_0,v_0)\in C'_{p-1}$ and $e_1$ is the
first standard column vector of ${k}^{p\times1}$.
The map $j$ is equivariant for the subgroup of $\widetilde H$
generated by $\tau$ and the elements
\[
 \bigl(\operatorname{diag}(1,b_0),\operatorname{diag}(1,a_0)\bigr)
 \qquad(b_0,a_0\in\GL_{p-1}({k})),
\]
acting trivially on ${k}^\times\times{k}$ and by the given action
on $C'_{p-1}$.

The action map
\[
 \pi:\widetilde H\times({k}^\times\times{k}\times C'_{p-1})
 \rightarrow U,\qquad
 (h,c,d,x)\mapsto h\cdot j(c,d,x),
\]
is a surjective submersion. Thus,
the \hyperlink{paper.source.lemma.2.1}{slice pullback lemma in Section~1.7} affords an embedding
\[
 \mathrm C^{-\xi}(U)^{\widetilde\lambda}
 \hookrightarrow
 \mathrm C^{-\xi}({k}^\times\times{k}\times C'_{p-1})
 ^{\widetilde\lambda}.
\]
The latter space is zero by assumption, so $S$ vanishes on $U$.
Consider the automorphism
\[
 \sigma:C''_p\rightarrow C''_p,\qquad
 (C,B,u',v')\mapsto(B,C,u',v'),
\]
which is $\widetilde H$-equivariant. Applying the same conclusion to
$\sigma^*S$ shows that $S$ also vanishes on
\[
\{(C,B,u',v')\in C''_p:v'Bu'\ne0\}.
\]
This proves \eqref{glpaper:crossed:eq:incidence}.
\end{proof}

\chapterFourHeading{subsubsection}{4.4.2}{Proof of (\ref*{glpaper:eq:C_p'=0})}
\label{paper:second-vanishing}

For $0\le i\le p$, set
\[
 (\mathfrak s_{p,p})_i:=
 \{\mathbf m\in\mathfrak s_{p,p}:\operatorname{rank}\mathbf m\ge i\}.
\]

\begin{chapterFourLemma}\label{glpaper:crossed:prop:singular-support}
Every element of $\mathrm C^{-\xi}(C'_p)^{\widetilde\eta}$ is supported in
$ \bigl(\mathfrak s_{p,p}\setminus(\mathfrak s_{p,p})_p\bigr)
 \times{k}^{p\times1}\times{k}^{1\times p}$.
\end{chapterFourLemma}

\begin{proof}
As in the proof of Lemma~\ref{glpaper:lem:linear-one-singular-support},
put $U:=\{(C,B,u,v)\in C'_p:\det C\ne0\}$ and consider the
surjective submersion
\[
\begin{aligned}
 \varphi:\quad
 \widetilde H\times{k}^{p\times p}\times{k}^{p\times1}
 \times{k}^{1\times p}
 &\rightarrow U,\\
 (h,X,u,v)&\mapsto h\cdot(I_p,X,u,v).
\end{aligned}
\]
View $\langle\tau\rangle\ltimes\GL_p({k})$ as a subgroup of
$\widetilde H$ via $a\mapsto(a,a)$ and $\tau\mapsto\tau$,
which acts on ${k}^{p\times p}\times{k}^{p\times1}
 \times{k}^{1\times p}$  by \eqref{glpaper:eq:actiononC_p3}.
Since $\widetilde\eta|_{\langle\tau\rangle\ltimes\GL_p({k})}
=\mathrm{sgn}_p$, the \hyperlink{paper.source.lemma.2.1}{slice pullback lemma in Section~1.7}
and Theorem~\ref{glpaper:thm:linear-transpose3} give
$\mathrm C^{-\xi}(U)^{\widetilde\eta}=0$.

For every $t\in{k}$, the automorphism
\[
 C'_p\rightarrow C'_p,\qquad
 (C,B,u,v)\mapsto(C+tB,B,u,v)
\]
is $\widetilde H$-equivariant. Thus every element of
$\mathrm C^{-\xi}(C'_p)^{\widetilde\eta}$ vanishes on
\[\bigcup_{t\in {k}}\{(C,B,u,v)\in C'_p:\det(C+tB)\ne0\},\]
as required.
\end{proof}

We now prove \eqref{glpaper:eq:C_p'=0} by induction on $p$.
When \(p=0\), the space is a point and \(\tau\) acts trivially,
so the odd eigenspace vanishes.
For $p>0$, assume that \eqref{glpaper:eq:C_p'=0} holds in rank $p-1$
for every character of ${k}^\times$. By \eqref{glpaper:eq:redtop1/2},
we may assume that $s_\eta\le p+\frac12$.

Suppose that $\mathrm C^{-\xi}(C'_p)^{\widetilde\eta}\ne0$.
Take $i\in\{0,\ldots,p\}$ maximal such that some
$T\in\mathrm C^{-\xi}(C'_p)^{\widetilde\eta}$ has nonzero
restriction to
$(\mathfrak s_{p,p})_i\times{k}^{p\times1}\times{k}^{1\times p}$.
By Lemma~\ref{glpaper:crossed:prop:singular-support}, we have $i<p$.
Fix such a $T$ and write
\[
 f:=T|_{(\mathfrak s_{p,p})_i\times{k}^{p\times1}\times{k}^{1\times p}}
 \ne0.
\]

\begin{chapterFourLemma}\label{glpaper:crossed:lem:rankone}
The support of $f$ is contained in
\[
 \begin{aligned}
 \mathcal A_{i,1}:=\bigl\{(\mathbf m,u,v)\in
 \mathfrak s_{p,p}\times{k}^{p\times1}\times{k}^{1\times p}:\
 &\operatorname{rank}\mathbf m=i,\\
 &(u,v)\in(\operatorname{col}\mathbf m\times{k}^{1\times p})
 \cup({k}^{p\times1}\times\operatorname{row}\mathbf m)\bigr\}.
 \end{aligned}
\]
\end{chapterFourLemma}

\begin{proof}
Fix a point $(\mathbf m,u,v)\in\operatorname{supp}f$ with
$\mathbf m=(C,B)$. The maximality of $i$ forces that $\operatorname{rank}  \mathbf m=i$.
For each $t\in{k}$, the  automorphism
\[
 \sigma_t:C'_p\rightarrow C'_p,\qquad
 (C',B',u',v')\mapsto(C'+tu'v',B',u',v')
\]
is $\widetilde H$-equivariant, and so
 $\sigma_t^*T\in\mathrm C^{-\xi}(C'_p)^{\widetilde\eta}$. This gives
\[
 \operatorname{rank}(C-tuv,B)\le i\qquad(t\in{k}).
\]
For $[s_0:t_0]\in\mathbb P(\mathbf m)$ with $s_0\ne0$, put
$A=s_0C+t_0B$. Then
\[
 \operatorname{rank}(A+s_0uv)
 \le\operatorname{rank}(C+uv,B)\le i=\operatorname{rank}A.
\]
As in the proof of Lemma~\ref{glpaper:lem:linear-one-rankone-support},
it follows that $u\in\operatorname{col}A$ or $v\in\operatorname{row}A$.
Thus the closed sets
\[ \{[s:t]\in\mathbb P(\mathbf m):
       u\in\operatorname{col}(sC+tB)\}\quad\text{and}\quad
 \{[s:t]\in\mathbb P(\mathbf m):
       v\in\operatorname{row}(sC+tB)\}
\]
cover the dense open subset $\{[s:t]\in\mathbb P(\mathbf m):s\ne0\}$ of $\mathbb P(\mathbf m)$.
Since $\mathbb P(\mathbf m)$ is irreducible, one of the above two subsets
 equals $\mathbb P(\mathbf m)$.
This proves the lemma.
\end{proof}

Note that the partial Fourier transform
\[
 \mathcal F_{\operatorname{Ev}}f
 =
 \left.(\mathcal F_{\operatorname{Ev}}T)\right|_{
 (\mathfrak s_{p,p})_i\times{k}^{p\times1}\times{k}^{1\times p}}
\]
is nonzero. The induction hypothesis allows us to apply
Lemma~\ref{glpaper:crossed:lem:incidence} to \(T\).
After restriction, we find that \(\mathcal F_{\operatorname{Ev}}f\)
is supported in
\[
 \mathcal A'_{i,1}:=
 \{((C,B),u',v')\in
 (\mathfrak s_{p,p})_i\times{k}^{p\times1}\times{k}^{1\times p}:
 \operatorname{rank}(C,B)=i,\ v'Cu'=v'Bu'=0\}.
\]
This, together with Lemma~\ref{glpaper:crossed:lem:rankone}, shows
\[
 f\in\mathrm C^{-\xi}_{\mathcal F_{\operatorname{Ev}}}\bigl(
 (\mathfrak s_{p,p})_i\times{k}^{p\times1}\times{k}^{1\times p};
 \mathcal A_{i,1},\mathcal A'_{i,1}\bigr)^{\widetilde\eta|_H}.
\]
Since $s_\eta\le p+\frac12<p+1$,
the latter space is zero by
Theorem~\ref{glpaper:app:normal:singular-vanishing} with
$\Omega=\mathfrak s_{p,p}$ and $j=1$. Hence $f=0$, a contradiction.
This proves \eqref{glpaper:eq:C_p'=0} and hence Theorem~\ref{glpaper:thm:linear-transpose2}.

\chapterFourEquationNumbering{6}
\chapterFourHeading{subsection}{4.5}{Proofs of Theorems~\ref*{glpaper:thm:group-transpose} and~\ref*{thm:gl-multiplicity}}
\label{paper:proof-main}
\label{glpaper:sec:group-and-reductive-proofs}

\chapterFourHeading{subsubsection}{4.5.1}{Proof of Theorem~\ref*{glpaper:thm:group-transpose}}
\label{paper:descent}
We return to the three families of \hyperref[paper:introduction]{Section~4.1}.
As in \hyperref[paper:equivariance]{Section~4.2}, let
\(\mathbb H=H\times H\). Adjoining transpose gives the semidirect
product \(\breve{\mathbb H}=\langle\tau\rangle\ltimes\mathbb H\), where
\[
 \tau(h_1,h_2)\tau^{-1}=(h_2^{-t},h_1^{-t}),\quad (h_1,h_2\in H).
\]
Let $\chi$ be a character of $\mathbb H$ such that $\chi(h,h)=1$ for $h\in H$. Then
$\chi$ extends uniquely to a character $\breve\chi$ of $\breve{\mathbb H}$
such that $\breve\chi(\tau)=-1$. Let $\breve{\mathbb H}$ act on $G\times E\times E^t$ by
\eqref{glpaper:eq:gpact1} and \eqref{glpaper:eq:gpact2}. By the
odd-eigenspace description in \hyperref[sec:equivariance]{Section~1.5},
Theorem~\ref{glpaper:thm:group-transpose} is equivalent to
\[
 \mathrm C^{-\xi}(G\times E\times E^t)^{\breve\chi}=0.
\]
At the symmetric representatives chosen below, the
\hyperref[sec:double-orbit-jacobian]{double-orbit Jacobian calculation}
gives matching ambient and normal Jacobian characters.
Theorem~\ref{thm:generalized-hc-descent}\textup{(ii)} therefore reduces
the vanishing to
\begin{equation}\label{glpaper:eq:group-normal-vanishing}
 \mathrm C^{-\xi}(N_g\times E\times E^t)
 ^{\breve\chi|_{\breve{\mathbb H}_g}}=0
 \quad\text{for every closed $\breve{\mathbb H}$-orbit
 $\mathcal O$ in $G$ and every $g\in\mathcal O$}.
\end{equation}
Here $N_g:=T_gG/T_g\mathcal O$ is the normal space at $g$, and
$\breve{\mathbb H}_g$ is the stabilizer of $g$. It acts on $N_g$
by the differential at $g$ and on $E\times E^t$ by the restriction
of the action defined in \eqref{glpaper:eq:gpact1} and \eqref{glpaper:eq:gpact2}.

Family~I uses all three linear theorems. In families~II and~III
we choose representatives whose \(\mathbb H\)-stabilizers lie in
the diagonal copy of \(H\). Theorem~\ref{glpaper:thm:linear-transpose1}
then suffices.

\noindent\textit{Family I.}
Here \(G=\GL_{p+q}(k)\) and \(E=k^{p\times1}\).
Use the blocks in the descendant calculation of
\cite[proof of Theorem~7.7.3]{AGDescent} to choose a symmetric
representative \(g\) for which
\begin{equation}\label{glpaper:eq:first-family-stabilizer}
\begin{aligned}
 \breve{\mathbb H}_g\simeq{}&
 \bigl(\langle\tau\rangle\ltimes
       (\GL_{p_0}({k})\times\GL_{q_0}({k}))\bigr)
 \times_{\langle\tau\rangle}
 \bigl(\langle\tau\rangle\ltimes
       (\GL_j({k})\times\GL_j({k}))\bigr)\\
 &{}\times_{\langle\tau\rangle}
 \left(\langle\tau\rangle\ltimes
       \prod_{\ell=1}^m\GL_{r_\ell}({k}_\ell)\right)
 \qquad\text{(the fiber product)}
\end{aligned}
\end{equation}
and, equivariantly with respect to this isomorphism,
\[
\begin{aligned}
 N_g\times{k}^{p\times1}\times{k}^{1\times p}\simeq{}&
 \bigl(\mathfrak s_{p_0,q_0}\times
       {k}^{p_0\times1}\times{k}^{1\times p_0}\bigr)
 \times
 \bigl(\mathfrak s_{j,j}\times
       {k}^{j\times1}\times{k}^{1\times j}\bigr)\\
 &{}\times\prod_{\ell=1}^m
 \bigl({k}_\ell^{r_\ell\times r_\ell}\times
       {k}_\ell^{r_\ell\times1}\times{k}_\ell^{1\times r_\ell}\bigr).
\end{aligned}
\]
Here $p_0,q_0,j,m$ are nonnegative integers, each ${k}_\ell$ is a
finite extension of ${k}$, and the $r_\ell$ are positive integers with
\[
 p-p_0=q-q_0=j+\sum_{\ell=1}^m[{k}_\ell:{k}]r_\ell.
\]
To verify the actions, start with a closed \(\mathbb H\)-orbit
inside the closed extended orbit. Put \(\epsilon=\operatorname{diag}(I_p,-I_q)\)
and \(s=g\epsilon g^{-1}\epsilon\), which is semisimple by
\cite[Proposition~7.2.1]{AGDescent}. The \(1\) and \(-1\) eigenspaces of \(s\)
and the sum of the remaining primary spaces are stable under both
\(\epsilon\) and \(g\epsilon g^{-1}\), which conjugate \(s\) to \(s^{-1}\).
Use this decomposition on the left and its inverse image under \(g\)
on the right. In right trivialization the orbit tangent space is
\(\mathfrak h+\operatorname{Ad}_g\mathfrak h\).
Its trace annihilator anticommutes with both involutions on the left
and hence commutes with \(s\). It follows that the mixed blocks
between the three summands contribute no normal directions.

On the \(1\)-eigenspace the two involutions agree. Take \(g=I_{p_0+q_0}\)
there. The normal blocks are off diagonal, and the two coefficient
variables are the column and dual row for the \(p_0\)-dimensional
summand. Transpose exchanges the off-diagonal blocks and the
coefficient variables as in \eqref{glpaper:acttildeh}.
On the \(-1\)-eigenspace take \(g\) to be the swap matrix on
\(k^j\oplus k^j\). A stabilizer element has left component
\(\operatorname{diag}(a,b)\) and right component
\(\operatorname{diag}(b,a)\). The column belongs to the left positive
summand and the row is dual to the right positive summand, giving
\(au\) and \(vb^{-1}\). The two diagonal normal blocks, ordered as
\((y,x)\), give \eqref{glpaper:eq:actiononC_p}.

On the remaining summand the eigenspaces of \(g\epsilon g^{-1}\)
project injectively onto both eigenspaces of \(\epsilon\), since
a common eigenvector would belong to the \(1\) or \(-1\) eigenspace
of \(s\). The four dimensions agree and all four blocks of \(g\)
are invertible. Block-diagonal multiplication gives the representative
\(\begin{pmatrix}I&A\\ I&I\end{pmatrix}\), where \(A\) and \(I-A\)
are invertible. Its symmetrization satisfies
\[
 s+s^{-1}=2\operatorname{diag}\bigl((I+A)(I-A)^{-1},
                                  (I+A)(I-A)^{-1}\bigr).
\]
Thus \(A\) is semisimple and \(k[A]=\prod_\ell k_\ell\).
Let \(Q\) be the symmetric matrix given by the sum of the trace
pairings \(\operatorname{Tr}_{k_\ell/k}(w^tz)\) on the factors
\(k_\ell^{r_\ell}\) of the right positive space \(W\).
The matrix \(QA\) is symmetric, so left multiplication by
\(\operatorname{diag}(Q,QA)\) gives a symmetric representative.

For invertible blocks \(\begin{pmatrix}P&R\\ S&T\end{pmatrix}\),
the operator \(C=P^{-1}RT^{-1}S\) transforms by conjugation on \(W\).
The other three blocks can be fixed by block-diagonal multiplication,
so the normal quotient is
\(\operatorname{End}_k(W)/[A,\operatorname{End}_k(W)]\),
identified with \(\operatorname{End}_{k[A]}(W)\) by semisimplicity.
Transpose takes \(C\) to \(P^{-t}C^tP^t\). On the slice with \(P=Q\)
this gives the adjoint for \(Q\) on the normal quotient.
The stabilizer has right blocks \(a,a\) with \(a\in\GL_{k[A]}(W)\)
and left positive block \(QaQ^{-1}\). In coordinates \(u=Qw\),
\(v=z^tQ\), this gives the column and dual row actions on each field
factor via the trace pairing. Transpose exchanges these coefficient
variables and acts by ordinary transpose in the \(k_\ell\)-matrix
coordinates of \(\operatorname{End}_{k[A]}(W)\), as in
\eqref{glpaper:eq:actiononC_p3}.

Since $\chi$ is trivial on the diagonal subgroup of $\mathbb H$,
there are characters $\zeta_1,\zeta_2$ of ${k}^\times$, unique
when $p,q>0$, such that
\[
 \chi\bigl((a_1,b_1),(a_2,b_2)\bigr)
 =\zeta_1(\det a_1/\det a_2)\,\zeta_2(\det b_1/\det b_2).
\]
Under the isomorphism \eqref{glpaper:eq:first-family-stabilizer},
$\chi|_{\mathbb H_g}$ is trivial on
$\GL_{p_0}({k})\times\GL_{q_0}({k})$ and on each
$\GL_{r_\ell}({k}_\ell)$. Meanwhile, its restriction to
$\GL_j({k})\times\GL_j({k})$ is given by
\[
 (b,a)\mapsto(\zeta_2\zeta_1^{-1})(\det b/\det a).
\]
Testing against product densities in the other factors reduces
the transpose symmetry in each factor to the corresponding one of
Theorems~\ref{glpaper:thm:linear-transpose1}--\ref{glpaper:thm:linear-transpose3}.
By \hyperref[sec:schwartz-operations]{Section~1.4}, this gives invariance
under each factor involution and hence under their product \(\tau\).
Since \(\breve\chi(\tau)=-1\), this proves
\eqref{glpaper:eq:group-normal-vanishing} for the first family.

\noindent\textit{Family II.}
Here \(G=\GL_{p+1}(k)\times\GL_q(k)\) and
$E={k}^{p\times q}$. Choose a closed ordinary double
orbit in a closed extended orbit as in the first family. Left and
right multiplication in the second group factor reduce that component
to \(I_q\). Write the first component as
\[
 g_1=\begin{pmatrix}A&b\\c&\beta\end{pmatrix},
 \qquad A\in k^{p\times p},\quad b\in k^{p\times1},
 \quad c\in k^{1\times p},\quad \beta\in k .
\]
The ordinary action sends \((A,b,c)\) to
\((a_1Aa_2^{-1},a_1b,ca_2^{-1})\) and fixes \(\beta\).
For \(p=0\), the first component is already a nonzero scalar.
For \(p>0\), invertibility of \(g_1\) forces \(\operatorname{rank}A\geq p-1\).

If \(A\) is invertible, reduce it to \(I_p\). The residual diagonal
group acts on \(b,c\) as on a column and its dual row. If \(cb=0\),
the closure of this orbit contains \(b=c=0\). Indeed, a nonzero
column alone or row alone can be scaled to zero. If both are
nonzero, choose coordinates with \(b=e_1\), \(c=e_2^t\) and apply
\(\operatorname{diag}(t,t^{-1},1,\ldots,1)\) as \(t\to0\).
The limit remains invertible because \(\det g_1=\beta\) in this
normalization. Closedness then gives the representative with
\(A=I_p\) and \(b=c=0\).
If \(cb=\kappa\ne0\), choose coordinates with
\(b=e_p\) and \(c=\kappa e_p^t\). Right multiplication by
\(\operatorname{diag}(I_{p-1},\kappa^{-1},1)\) gives the second
representative below with \(\alpha=\kappa^{-1}\).

If \(\operatorname{rank}A=p-1\), reduce \(A\) to
\(\operatorname{diag}(I_{p-1},0)\).
Invertibility forces the last entry of each of \(b,c\) to be
nonzero. Upper block-triangular left operations and lower
block-triangular right operations fixing \(A\) eliminate the
other entries and normalize these last entries to one.
This gives the second representative with \(\alpha=0\).
Both representatives are symmetric, so the ordinary orbit
containing either one is stable under transpose and equals the
extended orbit:
\begin{subequations}
\begin{align}
 g&=\bigl(\operatorname{diag}(I_p,\lambda),I_q\bigr),
 &&\lambda\in{k}^\times,
 \label{glpaper:eq:second-family-g1}\\
 g&=\left(\operatorname{diag}\!\left(I_{p-1},
       \begin{pmatrix}\alpha&1\\1&\beta\end{pmatrix}\right),I_q\right),
 &&p\ge1,\quad \alpha,\beta\in{k},\quad \alpha\beta\ne1.
 \label{glpaper:eq:second-family-g2}
\end{align}
\end{subequations}
Put $(r,s,d)=(p,q,1)$ in case~\eqref{glpaper:eq:second-family-g1} and
$(r,s,d)=(q,p-1,2)$ in case~\eqref{glpaper:eq:second-family-g2}. Then
\begin{equation}\label{glpaper:eq:second-family-stabilizer}
 \breve{\mathbb H}_g\simeq
 \bigl(\langle\tau\rangle\ltimes\GL_r({k})\bigr)
 \times_{\langle\tau\rangle}
 \bigl(\langle\tau\rangle\ltimes\GL_s({k})\bigr)
 \qquad\text{(the fiber product)}
\end{equation}
and, equivariantly with respect to this isomorphism,
\begin{equation}\label{glpaper:eq:second-family-normal}
 N_g\times E\times E^t\simeq
 \bigl(\mathfrak s_{r,s}\times{k}^{r\times1}\times{k}^{1\times r}\bigr)
 \times{k}^d.
\end{equation}
The action on the first factor is given by \eqref{glpaper:acttildeh}
for \((r,s)\), and the action on \(k^d\) is trivial.

In \eqref{glpaper:eq:second-family-g1}, the ordinary stabilizer is
the diagonal \(\GL_p(k)\times\GL_q(k)\). The orbit tangent fills
the upper-left block of the first group factor and the entire
second group factor. The normal space therefore consists of a
column, its dual row, and the bottom-right scalar. Transpose
exchanges the column and row and fixes the scalar. Together with
\(E\times E^t=\mathfrak s_{p,q}\), this gives
\eqref{glpaper:eq:second-family-normal} with \(d=1\).

In \eqref{glpaper:eq:second-family-g2}, the equations
\(a_1b=b\), \(ca_2=c\), and \(a_1A=Aa_2\) force
\(a_1=a_2=\operatorname{diag}(a_0,1)\),
\(a_0\in\GL_{p-1}(k)\), including when \(\alpha=0\).
The second group factor again has diagonal stabilizer.
The first group orbit has codimension
\((p+1)^2-2p^2+(p-1)^2=2\). The two functions
\(\beta\) and \(\gamma=(g_1^{-1})_{p+1,p+1}\) are invariant under the
ordinary action and transpose. On the displayed two-parameter
slice, \(\gamma=\alpha/(\alpha\beta-1)\), with
\(\partial_\alpha\gamma=-(\alpha\beta-1)^{-2}\). Thus the two
differentials identify \(N_g\) with a trivial \(k^2\).
Split \(E\) into its first \(p-1\) rows and its last row, and \(E^t\)
into the corresponding columns. Ordering the first blocks as
\(E^t\) followed by \(E\) gives \(\mathfrak s_{q,p-1}\); the last
column of \(E^t\) and the last row of \(E\) give the auxiliary
column and row for \(\GL_q(k)\). Transpose exchanges the paired
blocks and the auxiliary variables. This proves
\eqref{glpaper:eq:second-family-stabilizer}
and \eqref{glpaper:eq:second-family-normal} in the second case.

\noindent\textit{Family III.}
Here \(G=H\) and \(E=k^{p\times(q+1)}\).
The unique double orbit has representative $g=(I_p,I_q)$, with
$\mathbb H_g=\operatorname{diag}H$ and $N_g=0$, where
$\operatorname{diag}H:=\{(h,h):h\in H\}$ is the diagonal subgroup
of $\mathbb H=H\times H$.
Put $(r,s,d)=(p,q,0)$. Then
$\breve{\mathbb H}_g=\langle\tau\rangle\ltimes\operatorname{diag}H$
has the description in \eqref{glpaper:eq:second-family-stabilizer}.
For $u\in E={k}^{p\times(q+1)}$, write $u=(u'\ u_0)$ with
$u'\in{k}^{p\times q}$ and $u_0\in{k}^{p\times1}$.
Similarly, for $v\in E^t={k}^{(q+1)\times p}$, write $v=\binom{v'}{v_0}$
with $v'\in{k}^{q\times p}$ and $v_0\in{k}^{1\times p}$.
The map $(u,v)\mapsto(u',v',u_0,v_0)$ gives the equivariant
identification in \eqref{glpaper:eq:second-family-normal}.

For the chosen representatives in the second and third families,
$\mathbb H_g\subseteq\operatorname{diag}H$, so $\chi|_{\mathbb H_g}=1$.
Since $\breve\chi(\tau)=-1$, Theorem~\ref{glpaper:thm:linear-transpose1}
implies \eqref{glpaper:eq:group-normal-vanishing}. This completes the proof
of Theorem~\ref{glpaper:thm:group-transpose}.

\chapterFourHeading{subsubsection}{4.5.2}{Proof of Theorem~\ref*{thm:gl-multiplicity}}
\label{paper:criterion}
\label{glpaper:proofmo}
Let $G$, its subgroup $H=\GL_p({k})\times\GL_q({k})$, and the
$H$-module $E$ be as in Theorem~\ref{glpaper:thm:reductive-multiplicity-one}.
Fix an irreducible admissible smooth representation $\pi$ of $G$
and a character $\eta$ of $H$. Apply Theorem~\ref{thm:vector-gk-single}
with the following data.
\begin{itemize}
 \item Take $H_1=H_2=H$ and set
 \[
  \omega_1=(\eta^{-1}\delta_E)\otimes\mathrm D^{\varsigma}(E),
  \qquad
  \omega_2=(\eta\delta_E^{-1})\otimes\mathrm D^{\varsigma}(E^t),
 \]
 with the pushforward action on densities and \(\delta_E\) as in
 \hyperref[sec:representation-tools]{Section~1.10}.

 \item The anti-automorphism $\sigma$ of $G$ is $g\mapsto g^t$,
 and the Chevalley automorphism $\sigma'$ of $G$ is
 $g\mapsto g^{-t}$ (see \cite{GelfandKazhdan,AGDescent}).

 \item Let $\sigma_1:\omega_1\rightarrow\omega_2$ be the pushforward of
Schwartz densities under the transpose map
$E\rightarrow E^t$, $u\mapsto u^t$. Put $\sigma_2=\sigma_1^{-1}$ and
 $\varphi=\sigma_1$. Then
 \[
  \varphi\,\omega_1(h)=\omega_2(h^{-t})\,\varphi
  \qquad(h\in H).
 \]
\end{itemize}

A separately continuous \(\mathbb H\)-invariant trilinear form \(L\)
on \(\Dschwartz(G)\times\omega_1\times\omega_2\) has a kernel in
\(\Ctemp(G\times E\times E^t)^\chi\) by
\hyperref[sec:schwartz-operations]{Section~1.4}.
Writing \(\zeta=\eta\delta_E^{-1}\), we see that the two twists
give \(\chi=\zeta^{-1}\boxtimes\zeta\). This character is trivial
on the diagonal, so Theorem~\ref{glpaper:thm:group-transpose} gives
\[
 L(\mu,a,b)=L(\sigma_*\mu,\sigma_2 b,\sigma_1 a)
 \qquad
 (\mu\in\mathrm D^{\varsigma}(G),\ a\in\omega_1,\ b\in\omega_2).
\]

The density and character-twist identifications of
\hyperref[sec:representation-tools]{Section~1.10} give
\(\omega_1\simeq\eta^{-1}\otimes\mathrm C^{\varsigma}(E)\).
The criterion gives
\[
 \dim\Hom_H\bigl(\pi\widehat\otimes\mathrm C^{\varsigma}(E),\eta\bigr)
 =\dim\Hom_H(\pi\widehat\otimes\omega_1,\mathbb C)\le1.
\]
This proves Theorem~\ref{glpaper:thm:reductive-multiplicity-one}.

\addtocontents{toc}{\protect\newpage}
\chapterFourAppendix{A}{Representations of the Kronecker quiver}
\label{app:kronecker}
\label{glpaper:app:kron:main}

We view matrix pencils as representations of the Kronecker quiver
\(\mathsf K:1\rightrightarrows 2\). We use their decomposition to
describe the strata in Appendix~B and the normal spaces in Appendix~C.

\chapterFourHeading{subsection}{A.1}{The Kronecker decomposition}
\label{paper:kronecker-decomp}

A representation of $\mathsf K$ is a quadruple
\[
 \mathcal M=(M_1,M_2;C_{\mathcal M},B_{\mathcal M}),
\]
where $M_1,M_2$ are finite-dimensional ${k}$-vector spaces at
vertices $1,2$, and
$C_{\mathcal M},B_{\mathcal M}:M_1\rightarrow M_2$
are linear maps on the upper and lower arrows, respectively.
The dimension of $\mathcal M$ is
\[
 \dim\mathcal M:=(\dim M_1,\dim M_2),
\]
and its dual representation is
\[
 \mathcal M^\vee:=
 (M_2^\vee,M_1^\vee;C_{\mathcal M}^t,B_{\mathcal M}^t).
\]
Here $U^\vee$ denotes the ${k}$-linear dual of $U$, and
$A^t:V^\vee\rightarrow U^\vee$ denotes the transpose of a
linear map $A:U\rightarrow V$.

For every $j\in\mathbb Z_{\ge0}$, the representations
\begin{equation}\label{glpaper:app:kron:blocks}
 \mathcal I_j:=
 ({k}^{(j+1)\times1},{k}^{j\times1};[I_j\ 0],[0\ I_j])
 \quad\text{and}\quad
 \mathcal P_j:=\mathcal I_j^\vee
\end{equation}
of $\mathsf K$ are indecomposable. Their polynomial models are
\begin{equation}\label{glpaper:eq:polymodel}
 \mathcal I_j
 \simeq
 ({k}[x,y]_j^\vee,{k}[x,y]_{j-1}^\vee;m_x^t,m_y^t)
 \quad\text{and}\quad
 \mathcal P_j
 \simeq
 ({k}[x,y]_{j-1},{k}[x,y]_j;m_x,m_y).
\end{equation}
Here ${k}[x,y]_j$ denotes the space of homogeneous polynomials
in $x,y$ of degree $j$, with ${k}[x,y]_{-1}=0$, and
$m_x,m_y$ denote multiplication by $x,y$, respectively.

A representation of $\mathsf K$ is called
\emph{preinjective} (resp.\ \emph{preprojective})
if every indecomposable direct summand is isomorphic to
$\mathcal I_j$ (resp.\ $\mathcal P_j$) for some $j\ge0$.
It is called \emph{regular} if every indecomposable direct summand
has dimension $(e,e)$ for some $e\ge1$.

To give another characterization of these three types, we introduce
the following notation. For a representation $\mathcal M$ of
$\mathsf K$, define
\[
\begin{aligned}
 \operatorname{rank}\mathcal M
 &:=
 \max_{[s:t]\in\mathbb P^1({k})}
 \operatorname{rank}(sC_{\mathcal M}+tB_{\mathcal M}),\\
 \operatorname{col}\mathcal M
 &:=
 \bigcap_{[s:t]\in\mathbb P(\mathcal M)}
 \operatorname{im}(sC_{\mathcal M}+tB_{\mathcal M})
 \subseteq M_2,\\
 \operatorname{row}\mathcal M
 &:=
 \bigcap_{[s:t]\in\mathbb P(\mathcal M)}
 \operatorname{im}(sC_{\mathcal M}^t+tB_{\mathcal M}^t)
 \subseteq M_1^\vee,
\end{aligned}
\]
where
\[
 \mathbb P(\mathcal M)
 :=
 \left\{
 [s:t]\in\mathbb P^1({k}):
 \operatorname{rank}(sC_{\mathcal M}+tB_{\mathcal M})
 =\operatorname{rank}\mathcal M
 \right\}.
\]
For $\mathbf m=(C,B)\in({k}^{p\times q})^2$, we identify $\mathbf m$
with the representation $({k}^{q\times1},{k}^{p\times1};C,B)$ of
$\mathsf K$, and write $\operatorname{rank}\mathbf m$,
$\operatorname{col}\mathbf m$, and $\operatorname{row}\mathbf m$
accordingly. Under the natural identification
$({k}^{n\times1})^\vee={k}^{1\times n}$, the transpose of a linear
map given by a matrix $A$ sends a row vector $v$ to $vA$.
Thus, when $p=q$, $\operatorname{col}\mathbf m$ and
$\operatorname{row}\mathbf m$ agree with the spaces defined in
\eqref{glpaper:eq:defcolrow}.

The following characterizations follow from the Kronecker canonical
form (see \cite[Chapter~XII, Sections~4--5]{Gantmacher}).

\begin{chapterFourLemma}\label{glpaper:app:kron:type-characterizations}
Let $\mathcal M$ be a representation of $\mathsf K$. Then

\noindent\textrm{(1)} $\mathcal M$ is preinjective if and only if
$\operatorname{rank}\mathcal M=\dim M_2$ and
$\operatorname{row}\mathcal M=0$.

\noindent\textrm{(2)} $\mathcal M$ is regular if and only if
$\operatorname{rank}\mathcal M=\dim M_1=\dim M_2$.

\noindent\textrm{(3)} $\mathcal M$ is preprojective if and only if
$\operatorname{rank}\mathcal M=\dim M_1$ and
$\operatorname{col}\mathcal M=0$.
\end{chapterFourLemma}

Every representation $\mathcal M$ of $\mathsf K$ admits a unique
filtration
\begin{equation}\label{glpaper:eq:FilM}
 \mathrm{Fil}(\mathcal M):
 \quad
 \mathcal I\subseteq\mathcal J\subseteq\mathcal M
\end{equation}
of subrepresentations such that $\mathcal I$ is preinjective,
$\mathcal J/\mathcal I$ is regular, and $\mathcal M/\mathcal J$
is preprojective. Furthermore, this filtration splits. That is, there are
subrepresentations $\mathcal R\subseteq\mathcal J$ and
$\mathcal P\subseteq\mathcal M$ such that
\[
 \mathcal J=\mathcal I\oplus\mathcal R,
 \qquad
 \mathcal M=\mathcal J\oplus\mathcal P.
\]
The resulting decomposition
\begin{equation}\label{glpaper:app:kron:decomposition}
 \mathcal M=\mathcal I\oplus\mathcal R\oplus\mathcal P
\end{equation}
is called a \emph{Kronecker decomposition} of $\mathcal M$.
The summands $\mathcal R$ and $\mathcal P$ need not be unique,
but their isomorphism classes are unique.
See \cite[Chapter~VIII, Sections~1 and~4]{AuslanderReitenSmalo}.

\begin{chapterFourLemma}\label{glpaper:app:kron:decomposition-invariants}
For the decomposition \eqref{glpaper:app:kron:decomposition}, we have
\begin{equation}\label{glpaper:app:kron:rank-row-column}
 \operatorname{rank}\mathcal M
 =\dim I_2+\dim R_2+\dim P_1,\
 \operatorname{col}\mathcal M=I_2\oplus R_2,\ \text{and}\
 \operatorname{row}\mathcal M=R_1^\vee\oplus P_1^\vee.
\end{equation}
Here $R_1^\vee$ and $P_1^\vee$ are viewed as subspaces of
$M_1^\vee$ by extension by zero.
\end{chapterFourLemma}

\begin{proof}
The identities follow from the Kronecker decomposition and
Lemma~\ref{glpaper:app:kron:type-characterizations}.
\end{proof}

For a filtration
$\mathfrak F:\mathcal F\subseteq\mathcal F'\subseteq\mathcal M$
of subrepresentations, define
\[
 \dim\mathfrak F:=(\dim\mathcal F,\dim\mathcal F').
\]

\begin{chapterFourLemma}\label{glpaper:app:fildim}
If $\dim\mathfrak F=\dim\mathrm{Fil}(\mathcal M)$, then
$\mathfrak F=\mathrm{Fil}(\mathcal M)$.
\end{chapterFourLemma}

\begin{proof}
This follows from \cite[Corollary~2.4]{HennecartLusztig}.
\end{proof}

\begin{chapterFourLemma}\label{glpaper:app:kron:open-types}
For nonnegative integers $p,q$, the set
\[
 \left\{
 (C,B)\in({k}^{p\times q})^2:
 ({k}^{q\times1},{k}^{p\times1};C,B)
 \text{ is preinjective}
 \right\}
\]
is Zariski open in $({k}^{p\times q})^2$.
The same holds with ``preinjective'' replaced by
``regular'' or ``preprojective''.
\end{chapterFourLemma}

\begin{proof}
For \(p=q\), regularity means that \(\det(sC+tB)\) is not
identically zero, an open condition on its coefficients. For
\(p\ne q\) the regular locus is empty. For the preinjective case, the argument
in \cite[proof of Lemma~5.1]{CrawleyBoeveyParabolic} applies over ${k}$.
The preprojective case follows by duality.
\end{proof}

\chapterFourHeading{subsection}{A.2}{Hom and Ext}
\label{paper:hom-ext}

For two representations \(\mathcal M,\mathcal M'\) of \(\mathsf K\), consider the map
\[
\begin{aligned}
 \delta_{\mathcal M,\mathcal M'}:\quad
 \Hom_{k}(M_1,M'_1)\oplus\Hom_{k}(M_2,M'_2)
 &\rightarrow\Hom_{k}(M_1,M'_2)^2,\\
 (a,b)&\mapsto
 (bC_{\mathcal M}-C_{\mathcal M'}a,\,
  bB_{\mathcal M}-B_{\mathcal M'}a).
\end{aligned}
\]
Its kernel and cokernel describe morphisms and extensions \cite[Proposition~2.4.2]{DerksenWeymanIntroduction}. More precisely,
\begin{equation}\label{glpaper:app:kron:complex}
 \Hom(\mathcal M,\mathcal M')
 =\ker\delta_{\mathcal M,\mathcal M'},
 \qquad
 \operatorname{Ext}(\mathcal M,\mathcal M')
 \simeq\operatorname{coker}\delta_{\mathcal M,\mathcal M'}.
\end{equation}

Let $i,j\in\mathbb Z_{\ge0}$, and let $\mathcal R$ be a regular
representation with $\dim\mathcal R=(e,e)$.
The following dimension formulas can be found in
\cite[Lemma~3.2]{SzantoKronecker}.

\begin{chapterFourLemma}\label{glpaper:app:kron:homext}
One has
\[
\begin{array}{c|cc}
 (\mathcal M,\mathcal M')
 &\dim\Hom(\mathcal M,\mathcal M')
 &\dim\operatorname{Ext}(\mathcal M,\mathcal M')\\ \hline
 (\mathcal I_j,\mathcal I_i),\ (\mathcal P_i,\mathcal P_j)
 &\max\{j-i+1,0\}&\max\{i-j-1,0\}\\
 (\mathcal I_j,\mathcal R),\ (\mathcal R,\mathcal P_j)
 &0&e\\
 (\mathcal R,\mathcal I_j),\ (\mathcal P_j,\mathcal R)
 &e&0\\
 (\mathcal I_j,\mathcal P_i)&0&i+j+2\\
 (\mathcal P_i,\mathcal I_j)&i+j&0
\end{array}
\]
\end{chapterFourLemma}

For the last case in Lemma~\ref{glpaper:app:kron:homext}, the polynomial
models \eqref{glpaper:eq:polymodel} give a linear isomorphism
\begin{equation}\label{glpaper:app:kron:polynomial-hom}
 {k}[x,y]_{i+j-1}^\vee
 \overset{\sim}{\rightarrow}\Hom(\mathcal P_i,\mathcal I_j),
 \qquad
 \lambda\mapsto(a_\lambda,b_\lambda),
\end{equation}
where
\[
\begin{aligned}
 a_\lambda:{k}[x,y]_{i-1}
 &\rightarrow{k}[x,y]_j^\vee,
 &f&\mapsto\bigl(g\mapsto\lambda(fg)\bigr),\\
 b_\lambda:{k}[x,y]_i
 &\rightarrow{k}[x,y]_{j-1}^\vee,
 &h&\mapsto\bigl(g'\mapsto\lambda(hg')\bigr).
\end{aligned}
\]

Let $\mathcal I$ and $\mathcal P$ be preinjective and preprojective
representations of $\mathsf K$, respectively.
For $u\in P_2$ and $v\in I_1^\vee$, define
\[
\begin{aligned}
 \operatorname{ev}_u:\Hom(\mathcal P,\mathcal I)
 &\rightarrow I_2,
 &(a,b)&\mapsto b(u),\\
 \operatorname{ev}_v:\Hom(\mathcal P,\mathcal I)
 &\rightarrow P_1^\vee,
 &(a,b)&\mapsto a^t(v).
\end{aligned}
\]

\begin{chapterFourLemma}\label{glpaper:app:kron:evaluation}
The maps $\operatorname{ev}_u$ and $\operatorname{ev}_v$ are
surjective for $u\ne0$ and $v\ne0$, respectively.
\end{chapterFourLemma}

\begin{proof}
By additivity, we may take \(\mathcal P=\mathcal P_i\) and
\(\mathcal I=\mathcal I_j\). In the polynomial models,
\(u\in k[x,y]_i\) and \(v\in k[x,y]_j\).
By \eqref{glpaper:app:kron:polynomial-hom}, the transposes are
\begin{equation}\label{glpaper:app:eq:dualmap}
\begin{aligned}
 \operatorname{ev}_u^t:{k}[x,y]_{j-1}
 &\rightarrow{k}[x,y]_{i+j-1},
 &g&\mapsto ug,\\
 \operatorname{ev}_v^t:{k}[x,y]_{i-1}
 &\rightarrow{k}[x,y]_{i+j-1},
 &f&\mapsto vf.
\end{aligned}
\end{equation}
Each map is injective when its multiplier is nonzero, as required.
\end{proof}

\chapterFourAppendix{B}{Geometry of matrix pencils}
\label{app:pencil-strata}

Let $p,q$ be nonnegative integers, and let
$H=\GL_p({k})\times\GL_q({k})$ act on $({k}^{p\times q})^2$ by
\begin{equation}
 (g_2,g_1)\cdot(C,B)
 =(g_2Cg_1^{-1},g_2Bg_1^{-1}),
 \qquad (g_2,g_1)\in H,\quad (C,B)\in({k}^{p\times q})^2.
\end{equation}
We need a finite decomposition into smooth \(H\)-invariant
strata on which the dimensions of the normal spaces are constant.
We group pencils by the dimensions of their Kronecker filtrations
and then order these strata so that each is closed in the
complement of its predecessors.

\chapterFourHeading{subsection}{B.1}{Stratification}
\label{paper:stratification}
\label{glpaper:app:kron:stratification}

As before, we identify $\mathbf m=(C,B)\in({k}^{p\times q})^2$
with the representation $({k}^{q\times1},{k}^{p\times1};C,B)$
of $\mathsf K$. Define an equivalence relation on $({k}^{p\times q})^2$ by
\[
 \mathbf m\sim\mathbf n
 \quad\Longleftrightarrow\quad
 \dim\mathrm{Fil}(\mathbf m)=\dim\mathrm{Fil}(\mathbf n).
\]
We prove that each class is smooth by recovering its filtration
from a point of an incidence variety.

Fix $\mathfrak r=((r_1,r_2),(s_1,s_2))\in\mathbb Z^2\times\mathbb Z^2$
such that $0\le r_1\le s_1\le q$ and $0\le r_2\le s_2\le p$.
For integers $m,n$, write $m\succ n$ if either $m=n=0$ or $m>n$.
The following lemma follows from the Kronecker decomposition.

\begin{chapterFourLemma}\label{glpaper:app:kron:fil-dimensions}
There exists $\mathbf m\in({k}^{p\times q})^2$ such that
$\dim\mathrm{Fil}(\mathbf m)=\mathfrak r$ if and only if
\begin{equation}\label{glpaper:aap:eq:conequiclass}
 s_1-r_1=s_2-r_2,\qquad r_1\succ r_2,\qquad p-s_2\succ q-s_1.
\end{equation}
\end{chapterFourLemma}

Denote by $Y_{\mathfrak r}$ the product of the two flag varieties
whose points are pairs of flags $((F_1,G_1),(F_2,G_2))$ satisfying
\[
 F_1\subseteq G_1\subseteq{k}^{q\times1},\qquad
 F_2\subseteq G_2\subseteq{k}^{p\times1},\qquad
 \dim F_\nu=r_\nu,\quad \dim G_\nu=s_\nu\quad(\nu=1,2).
\]
Consider the vector subbundle
\[
 \mathcal E_{\mathfrak r}:=
 \left\{
 \bigl(((F_1,G_1),(F_2,G_2)),(C,B)\bigr)
 \in Y_{\mathfrak r}\times({k}^{p\times q})^2:
 \begin{array}{l}
  CF_1+BF_1\subseteq F_2,\\
  CG_1+BG_1\subseteq G_2
 \end{array}
 \right\}
\]
of the trivial bundle $Y_{\mathfrak r}\times({k}^{p\times q})^2$
over $Y_{\mathfrak r}$. Denote by $\widetilde S_{\mathfrak r}$ the
subset of $\mathcal E_{\mathfrak r}$ consisting of those points
$\bigl(((F_1,G_1),(F_2,G_2)),\mathbf m\bigr)$ for which the filtration
\[
 (F_1,F_2;C|_{F_1},B|_{F_1})
 \subseteq
 (G_1,G_2;C|_{G_1},B|_{G_1})
 \subseteq\mathbf m
\]
is $\mathrm{Fil}(\mathbf m)$, where $\mathbf m=(C,B)$.

\begin{chapterFourLemma}
The subset $\widetilde S_{\mathfrak r}$ is open in
$\mathcal E_{\mathfrak r}$. It is nonempty if and only if
$\mathfrak r$ satisfies \eqref{glpaper:aap:eq:conequiclass}.
\end{chapterFourLemma}

\begin{proof}
The assertions follow from the definition of $\mathrm{Fil}(\mathbf m)$
and Lemmas~\ref{glpaper:app:kron:open-types} and~\ref{glpaper:app:kron:fil-dimensions}.
\end{proof}

Assume now that $\mathfrak r$ satisfies \eqref{glpaper:aap:eq:conequiclass},
and put
\[
 S_{\mathfrak r}:=
 \{\mathbf m\in({k}^{p\times q})^2:
       \dim\mathrm{Fil}(\mathbf m)=\mathfrak r\}.
\]
Write $\pi:\mathcal E_{\mathfrak r}\rightarrow({k}^{p\times q})^2$
for the projection. Since $\mathcal E_{\mathfrak r}$ is closed in
$Y_{\mathfrak r}\times({k}^{p\times q})^2$ and $Y_{\mathfrak r}$
is projective, $\pi$ is proper.

\begin{chapterFourLemma}
The subset $S_{\mathfrak r}$ is locally closed in $({k}^{p\times q})^2$.
\end{chapterFourLemma}

\begin{proof}
By Lemma~\ref{glpaper:app:fildim}, the only flag of dimension $\mathfrak r$
over a geometric point of $S_{\mathfrak r}$ is its Kronecker
filtration. Hence
\[
 S_{\mathfrak r}=\pi(\mathcal E_{\mathfrak r})\setminus
 \pi(\mathcal E_{\mathfrak r}\setminus\widetilde S_{\mathfrak r}).
\]
Both images are closed since $\pi$ is proper.
\end{proof}

We endow $S_{\mathfrak r}$ with its reduced induced subvariety
structure. The restriction
\begin{equation}\label{glpaper:app:eq:piSr}
 \pi|_{\widetilde S_{\mathfrak r}}:
 \widetilde S_{\mathfrak r}\rightarrow S_{\mathfrak r}
\end{equation}
is a proper bijective morphism. For $y\in Y_{\mathfrak r}$, write
$(\mathcal E_{\mathfrak r})_y\subseteq({k}^{p\times q})^2$
for the fiber of $\mathcal E_{\mathfrak r}$ at $y$.

\begin{chapterFourLemma}\label{glpaper:app:kron:differential}
For $\widetilde{\mathbf m}=(y,\mathbf m)\in\widetilde S_{\mathfrak r}$,
the differential of \eqref{glpaper:app:eq:piSr} at $\widetilde{\mathbf m}$
is injective and has image
\begin{equation}\label{glpaper:app:kron:tangent-image}
 (\mathcal E_{\mathfrak r})_y+\operatorname{im}\delta_{\mathbf m,\mathbf m}.
\end{equation}
\end{chapterFourLemma}

\begin{proof}
Choose a Kronecker decomposition
$\mathbf m=\mathcal I\oplus\mathcal R\oplus\mathcal P$, so that
$y=((I_1,I_1\oplus R_1),(I_2,I_2\oplus R_2))$. For $\nu=1,2$, put
\[
 T_\nu:=\Hom_{k}(I_\nu,R_\nu)\oplus\Hom_{k}(I_\nu,P_\nu)
        \oplus\Hom_{k}(R_\nu,P_\nu).
\]
View $T_\nu$ as the space of strictly lower block triangular
endomorphisms at vertex $\nu$. Write $y=(y_1,y_2)$, where $y_\nu=(I_\nu,I_\nu\oplus R_\nu)$
for $\nu=1,2$. Every flag in a neighborhood of $y$ is uniquely
of the form $((1+a)y_1,(1+b)y_2)$ with $a\in T_1$ and $b\in T_2$.
Thus the map
\[
\begin{aligned}
 (\mathcal E_{\mathfrak r})_y\times T_1\times T_2
 &\rightarrow\mathcal E_{\mathfrak r},\\
 (\mathbf n,a,b)&\mapsto
 \bigl(((1+a)y_1,(1+b)y_2),\,
       (1+b)(\mathbf m+\mathbf n)(1+a)^{-1}\bigr)
\end{aligned}
\]
is an isomorphism onto an open neighborhood of
$\widetilde{\mathbf m}=(y,\mathbf m)$, where the matrix products
are taken componentwise. It sends $(0,0,0)$ to
$\widetilde{\mathbf m}$ and gives the identification
\begin{equation}\label{glpaper:app:eq:identan}
 T_{\widetilde{\mathbf m}}\widetilde S_{\mathfrak r}
 =T_{\widetilde{\mathbf m}}\mathcal E_{\mathfrak r}
 \simeq(\mathcal E_{\mathfrak r})_y\oplus T_1\oplus T_2.
\end{equation}
Since $\pi$ is projection onto the matrix pair, we have
\[
 (d\pi)_{\widetilde{\mathbf m}}(\mathbf n,a,b)
 =\left.\frac{d}{dt}\right|_{t=0}
   (1+tb)(\mathbf m+t\mathbf n)(1+ta)^{-1}
 =\mathbf n+\delta_{\mathbf m,\mathbf m}(a,b).
\]
The two terms are upper and strictly lower block triangular,
respectively. Thus the kernel is
\[
 \Hom(\mathcal I,\mathcal R)\oplus\Hom(\mathcal I,\mathcal P)
 \oplus\Hom(\mathcal R,\mathcal P)=0
\]
by Lemma~\ref{glpaper:app:kron:homext}. The image is
\eqref{glpaper:app:kron:tangent-image}, since $\delta_{\mathbf m,\mathbf m}$
sends pairs of upper block triangular endomorphisms into
$(\mathcal E_{\mathfrak r})_y$.
\end{proof}

\begin{chapterFourProposition}\label{glpaper:app:kron:locallyclosed}
Every equivalence class for $\sim$ is a smooth, irreducible,
$H$-invariant, locally closed subvariety of $({k}^{p\times q})^2$.
\end{chapterFourProposition}

\begin{proof}
By uniqueness of the Kronecker filtration and
Lemma~\ref{glpaper:app:kron:differential}, applied at geometric points,
\eqref{glpaper:app:eq:piSr} is universally injective and unramified.
Since it is proper, it is a closed immersion by \cite[Tag~04XV]{Stacks04XV},
and hence an isomorphism since it is surjective and $S_{\mathfrak r}$
is reduced. Thus $S_{\mathfrak r}$ is smooth and irreducible, as
$\widetilde S_{\mathfrak r}$ is open in a vector bundle over
$Y_{\mathfrak r}$. Its $H$-invariance follows from the definition.
\end{proof}

\chapterFourHeading{subsection}{B.2}{A closed filtration}
\label{paper:filtration}

In this subsection, we construct a finite filtration of
$({k}^{p\times q})^2$ by closed subvarieties whose successive
differences are the equivalence classes for $\sim$.
We first characterize these classes in terms of
$\operatorname{rank}\mathbf m$, $\operatorname{col}\mathbf m$, and
$\operatorname{row}\mathbf m$.

For nonnegative integers $i,r,s$ satisfying
\begin{equation}\label{glpaper:app:eq:conontriple}
 0\le i\le\min\{p,q\},\quad
 0\le r,s\le i,\quad i\le r+s,\quad
 i=q\Rightarrow s=i,\quad i=p\Rightarrow r=i,
\end{equation}
put
\[
 S_{i,r,s}:=
 \left\{\mathbf m\in({k}^{p\times q})^2:
 \operatorname{rank}\mathbf m=i,\quad
 \dim\operatorname{col}\mathbf m=r,\quad
 \dim\operatorname{row}\mathbf m=s\right\}.
\]

\begin{chapterFourLemma}\label{glpaper:app:kron:pencil-dimensions}
Each $S_{i,r,s}$ is a nonempty equivalence class for $\sim$, and
\begin{equation}\label{glpaper:app:kron:dimensions}
 S_{i,r,s}=S_{((q-s,i-s),(q-i+r,r))}.
\end{equation}
Conversely, every equivalence class is of this form.
\end{chapterFourLemma}

\begin{proof}
Choose a Kronecker decomposition
$\mathbf m=\mathcal I\oplus\mathcal R\oplus\mathcal P$.
By Lemma~\ref{glpaper:app:kron:decomposition-invariants},
\[
 \operatorname{rank}\mathbf m=q-\dim I_1+\dim I_2,\qquad
 \dim\operatorname{col}\mathbf m=\dim I_2+\dim R_2,\qquad
 \dim\operatorname{row}\mathbf m=q-\dim I_1.
\]
Since $\dim R_1=\dim R_2$, this gives \eqref{glpaper:app:kron:dimensions}.
For these dimension vectors, the conditions of
Lemma~\ref{glpaper:app:kron:fil-dimensions} are precisely
\eqref{glpaper:app:eq:conontriple}.
\end{proof}

Enumerate the equivalence classes $S_{i,r,s}$ as
\begin{equation}\label{glpaper:app:eq:Sk}
 S^{(1)},S^{(2)},\ldots,S^{(N)}.
\end{equation}
Order the classes by increasing \(i\), then by decreasing \(r+s\),
breaking ties arbitrarily. Set
\[
 F_0:=\varnothing,\qquad
 F_k:=\bigcup_{l=1}^{k}S^{(l)}\qquad(1\le k\le N).
\]

\newpage
\begin{chapterFourProposition}\label{glpaper:app:kron:threepiece}
The sequence
\[
 \varnothing=F_0\subset F_1\subset\cdots\subset F_N=({k}^{p\times q})^2
\]
is a filtration by $H$-invariant closed subvarieties.
\end{chapterFourProposition}

\begin{proof}
Put $\ell=\max\{p,q\}$. For $\mathbf m\in S_{i,r,s}$,
Lemma~\ref{glpaper:app:kron:homext} and \eqref{glpaper:app:kron:dimensions} give
\begin{equation}\label{glpaper:app:kron:homcount}
\begin{aligned}
 \dim\Hom(\mathcal I_\ell,\mathbf m)&=(q-i)(\ell+1)-i+s,\\
 \dim\Hom(\mathbf m,\mathcal P_\ell)&=(p-i)(\ell+1)-i+r.
\end{aligned}
\end{equation}
Suppose that $\overline{S_{i,r,s}}\cap S_{i',r',s'}\ne\varnothing$.
Then $i'\le i$ by lower semicontinuity of the rank. If $i'=i$,
then \eqref{glpaper:app:kron:homcount} gives $r'\ge r$ and $s'\ge s$, since
both Hom dimensions are upper semicontinuous by \eqref{glpaper:app:kron:complex}.
By the chosen order, $\overline{S^{(l)}}\subseteq F_l$ for every $l$.
Hence $F_k=\bigcup_{l=1}^k\overline{S^{(l)}}$ is closed and
$H$-invariant.
\end{proof}

\chapterFourAppendix{C}{Normal spaces and local submersions}
\label{app:pencil-normal}\label{glpaper:app:sec:normal}

To study generalized functions supported on a stratum, we need
both the normal space and the action of the stabilizer on it.
We compute them in Section~C.1 and construct the local maps
needed to extract normal coefficients in Section~C.2.

Fix \(\mathbf m\in(k^{p\times q})^2\) and a
Kronecker decomposition $\mathbf m=\mathcal I\oplus\mathcal R\oplus\mathcal P$.
This gives the decompositions
\begin{equation}\label{glpaper:app:eq:decpq}
 {k}^{q\times1}=I_1\oplus R_1\oplus P_1,\qquad
 {k}^{p\times1}=I_2\oplus R_2\oplus P_2.
\end{equation}
Write $S=S_{i,r,s}$ for the equivalence class containing
$\mathbf m$.

\chapterFourHeading{subsection}{C.1}{Normal spaces and stabilizer actions}
\label{paper:normal-spaces}
\label{glpaper:app:kron:group-actions}

Let
\[
 D_{\mathbf m}:=
 \Hom_{k}(I_1,I_2)^2
 \oplus\Hom_{k}(R_1,R_2)^2
 \oplus\Hom_{k}(P_1,P_2)^2
 \subseteq({k}^{p\times q})^2
\]
be the subspace of block diagonal pairs with respect to
\eqref{glpaper:app:eq:decpq}, and put
\[
 S_{\mathbf m}:=S\cap D_{\mathbf m}
 =\left\{(C',B')\in S:
 C'X_1+B'X_1\subseteq X_2\quad(X=I,R,P)\right\}.
\]
For $\mathbf n=(C,B)\in D_{\mathbf m}$ and $X\in\{I,R,P\}$, write $\mathcal X_{\mathbf n}:=
 (X_1,X_2;C|_{X_1},B|_{X_1})$.
According to Lemma~\ref{glpaper:app:fildim}, $\mathbf n\in S_{\mathbf m}$ if and only if
\begin{equation}\label{glpaper:app:eq:ndec}
 \mathbf n=\mathcal I_{\mathbf n}\oplus
 \mathcal R_{\mathbf n}\oplus\mathcal P_{\mathbf n}
\end{equation} is a Kronecker decomposition.
Thus $S_{\mathbf m}$ is open in $D_{\mathbf m}$ by
Lemma~\ref{glpaper:app:kron:open-types}, and hence is a smooth, locally closed
subvariety of $({k}^{p\times q})^2$.

\begin{chapterFourLemma}\label{glpaper:app:kron:matrix-data}
The action map
\[
 \Phi:H\times S_{\mathbf m}\rightarrow S,
 \qquad (h,\mathbf n)\mapsto h\cdot\mathbf n
\]
is a surjective submersion.
\end{chapterFourLemma}

\begin{proof}
The surjectivity of $\Phi$ follows from the Kronecker decomposition. For
$\mathbf n\in S_{\mathbf m}$, write $\mathfrak r=\dim\mathrm{Fil}(\mathbf m)$
and $y=((I_1,I_1\oplus R_1),(I_2,I_2\oplus R_2))$. By
Proposition~\ref{glpaper:app:kron:locallyclosed} and Lemma~\ref{glpaper:app:kron:differential},
\begin{equation}\label{glpaper:app:kron:tangent-stratum}
 T_{\mathbf n}S=(\mathcal E_{\mathfrak r})_y
                  +\operatorname{im}\delta_{\mathbf n,\mathbf n}.
\end{equation}
With respect to \eqref{glpaper:app:eq:decpq}, we write each matrix in
${k}^{p\times q}$ in block form, with row blocks corresponding to
$I_2,R_2,P_2$ and column blocks corresponding to $I_1,R_1,P_1$. The fiber $(\mathcal E_{\mathfrak r})_y$
then consists of pairs of block upper triangular matrices.
Lemma~\ref{glpaper:app:kron:homext} gives
\begin{equation}\label{glpaper:app:eq:extvanishing}
 \operatorname{Ext}(\mathcal R_{\mathbf n},\mathcal I_{\mathbf n})
 =\operatorname{Ext}(\mathcal P_{\mathbf n},\mathcal I_{\mathbf n})
 =\operatorname{Ext}(\mathcal P_{\mathbf n},\mathcal R_{\mathbf n})=0.
\end{equation}
This, together with \eqref{glpaper:app:kron:complex}, shows that every strictly upper block triangular pair lies in
$\operatorname{im}\delta_{\mathbf n,\mathbf n}$.
Since $T_{\mathbf n}S_{\mathbf m}=D_{\mathbf m}$, it follows that
\begin{equation}\label{glpaper:app:eq:destns}
 T_{\mathbf n}S=T_{\mathbf n}S_{\mathbf m}
 +\operatorname{im}\delta_{\mathbf n,\mathbf n}
 =\operatorname{im}(d\Phi)_{(1,\mathbf n)}.
\end{equation}
The assertion now follows by $H$-equivariance.
\end{proof}

For $\mathbf n\in S_{\mathbf m}$, let
\[
 N_{S,\mathbf n}:=
 T_{\mathbf n}({k}^{p\times q})^2/T_{\mathbf n}S
\]
be the normal space of $S$ at $\mathbf n$.

\begin{chapterFourLemma}\label{glpaper:app:kron:normalspace}
The Kronecker decomposition \eqref{glpaper:app:eq:ndec} induces
a linear isomorphism
\begin{equation}\label{glpaper:app:kron:normal}
 N_{S,\mathbf n}\simeq{}
 \operatorname{Ext}(\mathcal I_{\mathbf n},\mathcal R_{\mathbf n})
 \oplus\operatorname{Ext}(\mathcal I_{\mathbf n},\mathcal P_{\mathbf n})
 \oplus\operatorname{Ext}(\mathcal R_{\mathbf n},\mathcal P_{\mathbf n}).
\end{equation}
The dimensions of these summands are
\begin{equation}\label{glpaper:app:kron:normaldimensions}
\begin{aligned}
 \dim\operatorname{Ext}(\mathcal I_{\mathbf n},\mathcal R_{\mathbf n})
 &=(q-i)(r+s-i),\\
 \dim\operatorname{Ext}(\mathcal I_{\mathbf n},\mathcal P_{\mathbf n})
 &=(p-i)(q-s)+(q-i)(p-r),\\
 \dim\operatorname{Ext}(\mathcal R_{\mathbf n},\mathcal P_{\mathbf n})
 &=(p-i)(r+s-i).
\end{aligned}
\end{equation}
\end{chapterFourLemma}

\begin{proof}
By \eqref{glpaper:app:eq:destns} and \eqref{glpaper:app:kron:complex}, taking the
quotient block by block gives
\[
 N_{S,\mathbf n}
 =\frac{({k}^{p\times q})^2}
       {D_{\mathbf m}+\operatorname{im}\delta_{\mathbf n,\mathbf n}}
 \simeq
 \bigoplus_{\substack{X,Y\in\{I,R,P\}\\X\ne Y}}
 \operatorname{Ext}(\mathcal X_{\mathbf n},\mathcal Y_{\mathbf n}).
\]
Now \eqref{glpaper:app:eq:extvanishing} gives \eqref{glpaper:app:kron:normal}, and
the dimensions follow from Lemmas~\ref{glpaper:app:kron:pencil-dimensions}
and~\ref{glpaper:app:kron:homext}.
\end{proof}

For a vector space $V$, let $1_V$ denote its identity map.
Using \eqref{glpaper:app:eq:decpq}, define group homomorphisms
$h_I,h_P:{k}^\times\rightarrow H$ by
\[
\begin{aligned}
 h_I(t)&:=
 \bigl(t1_{I_2}\oplus1_{R_2}\oplus1_{P_2},\,
       t1_{I_1}\oplus1_{R_1}\oplus1_{P_1}\bigr),\\
 h_P(t)&:=
 \bigl(1_{I_2}\oplus1_{R_2}\oplus t^{-1}1_{P_2},\,
       1_{I_1}\oplus1_{R_1}\oplus t^{-1}1_{P_1}\bigr).
\end{aligned}
\]

\begin{chapterFourLemma}\label{glpaper:app:kron:normal-actions}
For $t\in{k}^\times$, both $h_I(t)$ and $h_P(t)$ fix
$S_{\mathbf m}$ pointwise. For $\mathbf n\in S_{\mathbf m}$, on the three summands
of $N_{S,\mathbf n}$ in the order of \eqref{glpaper:app:kron:normal}, $h_I(t)$ acts by the scalars
$(t^{-1},t^{-1},1)$ and $h_P(t)$ by $(1,t^{-1},t^{-1})$.
In particular, we have
\begin{equation}\label{glpaper:app:kron:normaldet-general}
\begin{aligned}
 |\det(h_I(t)|_{N_{S,\mathbf n}})|_{k}
 &=|t|_{k}^{-[(q-i)(p+s-i)+(p-i)(q-s)]},\\
 |\det(h_P(t)|_{N_{S,\mathbf n}})|_{k}
 &=|t|_{k}^{-[(p-i)(q+r-i)+(q-i)(p-r)]}.
\end{aligned}
\end{equation}
\end{chapterFourLemma}

\begin{proof}
On $\Hom_{k}(X_1,Y_2)^2$, each element acts by its scalar on $Y_2$
divided by its scalar on $X_1$. The formulas then follow from
\eqref{glpaper:app:kron:normal} and \eqref{glpaper:app:kron:normaldimensions}.
\end{proof}

For $u\in{k}^{p\times1}$, write $u=u_I+u_R+u_P$ according to
\eqref{glpaper:app:eq:decpq}, with $u_X\in X_2$ for $X\in\{I,R,P\}$.

\begin{chapterFourLemma}\label{glpaper:app:kron:row-col-components}
For every $\mathbf n=(C,B)\in S_{\mathbf m}$,
$u\in{k}^{p\times1}$, $v\in{k}^{1\times q}=({k}^{q\times1})^\vee$,
and $w\in{k}^{1\times p}=({k}^{p\times1})^\vee$, one has
\begin{equation}\label{glpaper:app:eq:row-col-components}
\begin{aligned}
 u\in\operatorname{col}\mathbf n
 &\quad\Longleftrightarrow\quad u_P=0,\\
 v\in\operatorname{row}\mathbf n
 &\quad\Longleftrightarrow\quad v|_{I_1}=0,\\
 wC,wB\in\operatorname{row}\mathbf n
 &\quad\Longleftrightarrow\quad w|_{I_2}=0.
\end{aligned}
\end{equation}
\end{chapterFourLemma}

\begin{proof}
The first two equivalences follow from
Lemma~\ref{glpaper:app:kron:decomposition-invariants}. Applying the second
to $wC$ and $wB$ gives the third, since $CI_1+BI_1=I_2$.
\end{proof}

\chapterFourHeading{subsection}{C.2}{Local submersions on the extended space}
\label{paper:submersions}
\label{glpaper:app:kron:extended-actions}

Let $V$ be a finite-dimensional $H$-module over ${k}$, with
Nash action in the Archimedean case and locally analytic action
otherwise.
We equip $({k}^{p\times q})^2\times V$ with the diagonal
$H$-action given by
\[
 (b,a)\cdot(C,B,v)
 :=(bCa^{-1},bBa^{-1},(b,a)\cdot v).
\]

Fix \(\mathbf n\in S_{\mathbf m}\) and choose a \(k\)-linear section
\[
 \iota_{\mathbf n}:N_{S,\mathbf n}
 \rightarrow({k}^{p\times q})^2
\]
of the quotient map.
By \eqref{glpaper:app:kron:normal}, we may choose it so that
\[
 \iota_{\mathbf n}\!\left(
 \operatorname{Ext}(\mathcal X_{\mathbf n},
                    \mathcal Y_{\mathbf n})
 \right)
 \subseteq\Hom_{k}(X_1,Y_2)^2
 \qquad
 \bigl((X,Y)\in\{(I,R),(I,P),(R,P)\}\bigr).
\]
Using this section, define the set
\begin{equation}\label{glpaper:app:eq:defUn}
  U_{\mathbf n}:=
 \left\{
 \mathbf n'\in S_{\mathbf m}:
 T_{\mathbf n'}S\oplus
 \iota_{\mathbf n}(N_{S,\mathbf n})
 =({k}^{p\times q})^2
 \right\},
\end{equation}
which is a Zariski-open neighborhood of $\mathbf n$
in $S_{\mathbf m}$.

Define the map
\[
\begin{aligned}
 \Psi_{\mathbf n,V}:\quad
 H\times N_{S,\mathbf n}\times U_{\mathbf n}\times V
 &\rightarrow({k}^{p\times q})^2\times V,\\
 (h,y,\mathbf n',v)
 &\mapsto h\cdot(\mathbf n'+\iota_{\mathbf n}(y),v).
\end{aligned}
\]
By Lemma~\ref{glpaper:app:kron:matrix-data}, we have
\begin{equation}\label{glpaper:app:kron:submersion-cover}
 \bigcup_{\mathbf n\in S_{\mathbf m}}
 \Psi_{\mathbf n,V}
 \bigl(H\times\{0\}\times U_{\mathbf n}\times V\bigr)
 =S\times V.
\end{equation}
The following lemma says that $\Psi_{\mathbf n,V}$ is submersive
from $H\times\{0\}\times U_{\mathbf n}\times V$ to $S\times V$
in the sense of \cite[Definition~5.3]{SunZhuArch}.

\begin{chapterFourLemma}\label{glpaper:app:kron:normal-submersion}
For every $x\in H\times\{0\}\times U_{\mathbf n}\times V$,
the differential of $\Psi_{\mathbf n,V}$ at $x$ is surjective,
and there is an open neighborhood $W_x$ of $x$ in the domain
of $\Psi_{\mathbf n,V}$ such that
\[
 \Psi_{\mathbf n,V}^{-1}(S\times V)\cap W_x
 =
 \bigl(H\times\{0\}\times U_{\mathbf n}\times V\bigr)\cap W_x.
\]
\end{chapterFourLemma}

\begin{proof}
Surjectivity of the differential follows from
Lemma~\ref{glpaper:app:kron:matrix-data} and the definition of $U_{\mathbf n}$.
For the second assertion, consider
\[
 F_{\mathbf n}:N_{S,\mathbf n}\times S\rightarrow({k}^{p\times q})^2,
 \qquad (y,\mathbf n')\mapsto\mathbf n'+\iota_{\mathbf n}(y).
\]
For $\mathbf n'\in U_{\mathbf n}$, its differential at
$(0,\mathbf n')$ is an isomorphism. Since $F_{\mathbf n}(0,\cdot)$
is the inclusion of $S$, the inverse function theorem gives
$F_{\mathbf n}^{-1}(S)=\{0\}\times S$ near $(0,\mathbf n')$.
The assertion follows from the $H$-invariance of $S$.
\end{proof}

Let $\Omega\subseteq({k}^{p\times q})^2$ be an
$H$-invariant open subvariety, and let $\chi$ be a character
of $H$. Put
\[
 H_0:=\{h_I(t)h_P(s):t,s\in{k}^\times\}\subseteq H.
\]
By Lemma~\ref{glpaper:app:kron:normal-actions}, $H_0$ fixes
$S_{\mathbf m}$ pointwise and hence acts on each normal space
$N_{S,\mathbf n}$. We equip
$N_{S,\mathbf n}\times(U_{\mathbf n}\cap\Omega)\times V$
with the diagonal $H_0$-action.

\begin{chapterFourLemma}\label{glpaper:app:kron:normal-descent}\hypertarget{paper.source.lemma.C.6}{}
For every $\mathbf n\in S_{\mathbf m}$, there is a unique linear map
\[
\begin{aligned}
 \operatorname{res}_{\mathbf n,V}^{\chi}:\
 \mathrm C^{-\xi}
 \bigl(\Omega\times V;(S\cap\Omega)\times V\bigr)^\chi
 \rightarrow
 \mathrm C^{-\xi}
 \bigl(N_{S,\mathbf n}\times(U_{\mathbf n}\cap\Omega)\times V;
       \{0\}\times(U_{\mathbf n}\cap\Omega)\times V\bigr)^{\chi|_{H_0}}
\end{aligned}
\]
characterized by
\begin{equation}\label{glpaper:app:eq:normal-descent}
 \Psi_{\mathbf n,V}^*T
 =\chi^{-1}\otimes\operatorname{res}_{\mathbf n,V}^{\chi}(T).
\end{equation}
Here $\Psi_{\mathbf n,V}^*T$ denotes the supported pullback along
$H\times\{0\}\times(U_{\mathbf n}\cap\Omega)\times V$.
Furthermore, for every
$T\in\mathrm C^{-\xi}\bigl(\Omega\times V;(S\cap\Omega)\times V\bigr)^\chi$,
we have
\[
 \operatorname{supp}\operatorname{res}_{\mathbf n,V}^{\chi}(T)
 =
 \{0\}\times
 \bigl(\operatorname{supp}T\cap((U_{\mathbf n}\cap\Omega)\times V)\bigr)
 \qquad(\mathbf n\in S_{\mathbf m}).
\]
In particular,  $\operatorname{res}_{\mathbf n,V}^{\chi}(T)\ne0$ for some
$\mathbf n\in S_{\mathbf m}$ whenever $T\ne0$.
\end{chapterFourLemma}

\begin{proof}
Lemma~\ref{glpaper:app:kron:normal-submersion} verifies the hypotheses
of the \hyperref[lem:supported-schwartz-pullback]{supported pullback in Section~1.7},
working locally where the target support is closed. This defines
\(\Psi_{\mathbf n,V}^*\). Since
$\iota_{\mathbf n}$ is $H_0$-equivariant,
the \hyperlink{paper.source.lemma.2.1}{slice pullback lemma in Section~1.7} gives the unique map
satisfying \eqref{glpaper:app:eq:normal-descent}.
For $(\mathbf n',v)\in(U_{\mathbf n}\cap\Omega)\times V$, the map
$\Psi_{\mathbf n,V}$ sends $(1,0,\mathbf n',v)$ to $(\mathbf n',v)$.
The support formula for that pullback and
\eqref{glpaper:app:eq:normal-descent} give
\[
 (0,\mathbf n',v)\in
 \operatorname{supp}\operatorname{res}_{\mathbf n,V}^{\chi}(T)
 \quad\Longleftrightarrow\quad
 (\mathbf n',v)\in\operatorname{supp}T.
\]
Finally, the third assertion follows from
\eqref{glpaper:app:kron:submersion-cover} and the $H$-invariance of
$\operatorname{supp}T$.
\end{proof}

\begin{chapterFourRemark}\label{glpaper:app:kron:restricted-submersion}\hypertarget{paper.source.remark.C.7}{}
More generally,
let $D$ be an $H_0$-invariant smooth locally closed subvariety of
$(U_{\mathbf n}\cap\Omega)\times V$. Suppose that for every $a\in D$,
\[
 T_a(U_{\mathbf n}\times V)
 \subseteq T_aD+(do_a)_1(T_1H),
\]
where $o_a: H\rightarrow\Omega\times V$ denotes  the orbit map $h\mapsto h\cdot a$. Write $\Phi_D$ for the restriction of
$\Psi_{\mathbf n,V}$ to $H\times N_{S,\mathbf n}\times D$.
Then the construction in Lemma~\ref{glpaper:app:kron:normal-descent}
defines a linear map
\[
 \operatorname{res}_{D}^{\chi}:
 \mathrm C^{-\xi}\bigl(
 \Omega\times V;(S\cap\Omega)\times V\bigr)^\chi
 \rightarrow
 \mathrm C^{-\xi}\bigl(
 N_{S,\mathbf n}\times D;\{0\}\times D\bigr)^{\chi|_{H_0}},
\]
characterized by
\begin{equation} \label{glpaper:app:eq:PhiD}
    \Phi_D^*T=\chi^{-1}\otimes\operatorname{res}_{D}^{\chi}(T),
\end{equation}
where $\Phi_D^*T$ denotes the supported pullback along
$H\times\{0\}\times D$. Moreover, we have
\begin{equation}\label{glpaper:app:eq:suppPhiD}
    \operatorname{supp}\operatorname{res}_{D}^{\chi}(T)
 =\{0\}\times(\operatorname{supp}T\cap D).
\end{equation}
\end{chapterFourRemark}

\chapterFourAppendix{D}{Vanishing of certain equivariant generalized functions}
\label{app:equivariant-vanishing}
\label{glpaper:app:normal:vanishing}

The two pencil arguments in Chapter~4 leave the same question.
Can a nonzero equivariant generalized function and its partial
Fourier transform satisfy the prescribed support conditions on
a singular rank stratum? We show that the answer is negative
when the exponent of the character is less than \(p+1\).

Throughout this appendix \(p=q\) and \(H=\GL_p(k)\times\GL_p(k)\).
Fix a character
$\eta:{k}^\times\rightarrow\mathbb C^\times$, $j\in\{1,2\}$, and an
$H$-invariant open subvariety $\Omega\subseteq({k}^{p\times p})^2$.
Let $s_\eta\in\mathbb R$ be determined by
$|\eta(t)|=|t|_{k}^{s_\eta}$ for all $t\in{k}^\times$,
and define the character $\eta_H$ of $H$ by
\[
 \eta_H(b,a):=\eta(\det b/\det a)
 \qquad((b,a)\in H).
\]
Denote by $F_j$ the $H$-module
${k}^{p\times1}\times{k}^{1\times p}$ with the action given by
\begin{equation}\label{glpaper:app:eq:two-actions}
 (b,a)\cdot(u,v):=
 \begin{cases}
  (bu,va^{-1}),&j=1,\\
  (bu,vb^{-1}),&j=2.
 \end{cases}
\end{equation}

Recall from \eqref{glpaper:eq:defEv} the symmetric bilinear form
\[
 \operatorname{Ev}:
 ({k}^{p\times1}\times{k}^{1\times p})^2\rightarrow{k},
 \qquad ((u,v),(u',v'))\mapsto v'u+vu'.
\]
Write $F'_j$ for the underlying vector space of $F_j$ equipped with
the contragredient $H$-action determined by $\operatorname{Ev}$, so that
\[
 \operatorname{Ev}(w,h\cdot w')
 =\operatorname{Ev}(h^{-1}\cdot w,w')
 \qquad(h\in H,\ w\in F_j,\ w'\in F'_j).
\]
Explicitly, for $(b,a)\in H$ and $(u',v')\in F'_j$, we have
\[
 (b,a)\cdot(u',v')=
 \begin{cases}
  (au',v'b^{-1}),&j=1,\\
  (bu',v'b^{-1}),&j=2.
 \end{cases}
\]
In particular, $F'_2=F_2$ as $H$-modules.
For every $H$-invariant open subvariety
$U\subseteq({k}^{p\times p})^2$, the partial Fourier transform
gives a linear isomorphism
\begin{equation}\label{glpaper:app:eq:FEveta}
 \mathcal F_{\operatorname{Ev}}:
 \mathrm C^{-\xi}(U\times F_j)^{\eta_H}
 \overset{\sim}{\rightarrow}
 \mathrm C^{-\xi}(U\times F'_j)^{\eta'_j},
\end{equation}
where $H$ acts diagonally on both spaces and $\eta'_j$ is the
character of $H$ given by
\[
 \eta'_j(b,a):=
 \begin{cases}
  \eta_H(b,a)|\det a/\det b|_{k},&j=1,\\
  \eta_H(b,a),&j=2.
 \end{cases}
\]

For $0\le i<p$, put
$\Omega_i:=
 \{\mathbf m\in\Omega:\operatorname{rank}\mathbf m\ge i\}$ and
 $S_i:=
 \{\mathbf m\in\Omega:\operatorname{rank}\mathbf m=i\}$. Define
\[
\begin{aligned}
 \mathcal A_{i,1}
 &:=
 \{(\mathbf m,u,v)\in S_i\times F_1:
   u\in\operatorname{col}\mathbf m
   \ \text{or}\ v\in\operatorname{row}\mathbf m\},\\
 \mathcal A'_{i,1}
 &:=
 \{(\mathbf m,u',v')\in S_i\times F_1':
   v'\mathbf m u'=0\},\\
 \mathcal A_{i,2}
 &=\mathcal A'_{i,2}:=
 \{(\mathbf m,u,v)\in S_i\times F_2:
   u\in\operatorname{col}\mathbf m
   \ \text{or}\ v\mathbf m\in(\operatorname{row}\mathbf m)^2\},
\end{aligned}
\]
where $v\mathbf m=(vC,vB)$ and $v\mathbf m u=(vCu,vBu)$
for $\mathbf m=(C,B)$.
The sets $\mathcal A_{i,j}$ and $\mathcal A'_{i,j}$ are closed in
$\Omega_i\times F_j$ and $\Omega_i\times F'_j$, respectively.

In the next theorem the two support conditions refer to the
generalized function and its partial Fourier transform with
respect to \(\operatorname{Ev}\), in that order.

\begin{chapterFourTheorem}\label{glpaper:app:normal:singular-vanishing}
For every $0\le i<p$, if $s_\eta<p+1$, then
\begin{equation}\label{glpaper:app:normal:fixed-rank-vanishing}
 \mathrm C^{-\xi}
 \bigl(\Omega_i\times F_j;\mathcal A_{i,j},\mathcal A'_{i,j}\bigr)^{\eta_H}
 =0.
\end{equation}
\end{chapterFourTheorem}

The proof of Theorem~\ref{glpaper:thm:linear-transpose2} uses
\(j=1\) and \(\Omega=(k^{p\times p})^2\).
The proof of Theorem~\ref{glpaper:thm:linear-transpose1} uses
\(j=2\) and \(\Omega=\{(C,B):\ker C\cap\ker B=0\}\).

The contradiction comes from two estimates for the same
eigenvalue. Fourier support gives a lower bound in Section~D.1.
Equivariance determines the scaling of each normal coefficient
in Section~D.2. In Section~D.3 we choose the variables to which
both estimates apply.

\chapterFourHeading{subsection}{D.1}{An eigenvalue estimate}
\label{paper:eigenvalues}
\label{glpaper:app:normal:main-results}

For convenience, set
\[
 {k}_+^\times:=
 \begin{cases}
  \mathbb R_{>1},&{k}\text{ Archimedean},\\
  \{t\in{k}^\times:|t|_{k}>1\},&{k}\text{ non-Archimedean}.
 \end{cases}
\]
Let $V$ be a $d$-dimensional ${k}$-vector space. For $t\in{k}^\times$,
put
\[
 m_t:V\rightarrow V,\qquad v\mapsto t^{-1}v.
\]
We begin with the case of support at a single point.

\begin{chapterFourLemma}\label{glpaper:app:normal:point-scaling}
For $t\in{k}_+^\times$, every eigenvalue of $m_t^*$ on
$\mathrm C^{-\xi}(V;\{0\})$ has absolute value at least $|t|_{k}^d$.
\end{chapterFourLemma}

\begin{proof}
Let \(f\ne0\) be an eigenvector with eigenvalue \(c\), and choose a
Haar density \(dv\) on \(V\). For \(T(\phi)=\langle f,\phi\,dv\rangle\),
the pullback convention gives
\[
 T(\phi\circ m_{t^n})=(|t|_k^d/c)^n T(\phi)
 \qquad(n\ge1).
\]
If \(|c|<|t|_k^d\), Proposition~\ref{prop:prelim-contraction}
applied along \(t^n\) gives \(T=0\), a contradiction.
\end{proof}

Let $M$ be a Nash manifold if ${k}$ is Archimedean and a locally
analytic ${k}$-manifold otherwise. Let $V'$ and $V''$ be
finite-dimensional ${k}$-vector spaces. For $t\in{k}^\times$, put
\[
 d_t:M\times V'\times V''\rightarrow M\times V'\times V'',
 \qquad (b,v',v'')\mapsto(b,tv',t^{-1}v'').
\]
Let $B:V'\times V'\rightarrow{k}$ be a nondegenerate symmetric bilinear form. Then we have the
partial Fourier transform
\[
 \mathcal F_B:\mathrm C^{-\xi}(M\times V'\times V'')
 \rightarrow\mathrm C^{-\xi}(M\times V'\times V'').
\]

\begin{chapterFourLemma}\label{glpaper:app:normal:vanishing-criterion}
For $t\in{k}_+^\times$, every eigenvalue of $d_t^*$ on
\begin{equation}\label{glpaper:app:eq:vanishingcri}
 \mathrm C^{-\xi}\bigl(M\times V'\times V'';
 M\times V'\times\{0\},M\times\{0\}\times V''\bigr)
\end{equation}
has absolute value at least $|t|_{k}^{\dim V''}$.
\end{chapterFourLemma}

\begin{proof}
Let $f$ be a nonzero eigenvector in \eqref{glpaper:app:eq:vanishingcri}
with eigenvalue $c$. For $\theta\in\mathrm D^{\varsigma}(M)$,
define $f_\theta\in\mathrm C^{-\xi}(V'\times V'')$ by
\[
 \langle f_\theta,\phi\rangle
 :=\langle f,\theta\otimes\phi\rangle,
 \qquad \phi\in\mathrm D^{\varsigma}(V'\times V'').
\]
Choose $\theta$ such that $f_\theta\ne0$. Then
$g_\theta:=\mathcal F_B(f_\theta)=(\mathcal F_Bf)_\theta$ is
nonzero, and the two support conditions on $f$ and $\mathcal{F}_B f$ yield
\[
 \operatorname{supp}g_\theta
 \subseteq(V'\times\{0\})\cap(\{0\}\times V'')=\{(0,0)\}.
\]
Taking $V=V'\times V''$, the Fourier change-of-variables formula of
\hyperref[sec:fourier-tools]{Section~1.9} gives
\[
 |t|_{k}^{-\dim V'}m_t^*g_\theta
 =\bigl(\mathcal F_B(d_t^*f)\bigr)_\theta
 =c\,g_\theta.
\]
Applying Lemma~\ref{glpaper:app:normal:point-scaling}, we get the desired inequality
\[
 |t|_{k}^{\dim V'}|c|
 \ge |t|_{k}^{\dim V'+\dim V''}.
\]
\end{proof}

\chapterFourHeading{subsection}{D.2}{Normal coefficients}
\label{paper:normal-coefficients}
\label{glpaper:app:normal-coefficients}
Fix an equivalence class $S=S_{i,r,s}$ with $0\le i<p$, and let $W$
be an $H$-invariant open subvariety of $\Omega$ such that $S\cap W$
is closed in $W$. Suppose that
\begin{equation}\label{glpaper:app:eq:coefficient-hypotheses}
 0\ne T\in\mathrm C^{-\xi}
 \bigl(W\times F_j;(S\cap W)\times F_j\bigr)^{\eta_H}.
\end{equation}
Fix $\mathbf m\in S\cap W$ together with a Kronecker decomposition
as in \eqref{glpaper:app:kron:decomposition}. By Lemma~\ref{glpaper:app:kron:normal-descent},
we may choose $\mathbf n\in S_{\mathbf m}$ such that
\[
 0\ne\operatorname{res}_{\mathbf n,F_j}^{\eta_H}(T)
 \in\mathrm C^{-\xi}\bigl(
 N_{S,\mathbf n}\times W_{\mathbf n}\times F_j;
 \{0\}\times W_{\mathbf n}\times F_j
 \bigr)^{\eta_H|_{H_0}},
\]
where $W_{\mathbf n}:=W\cap U_{\mathbf n}$ (see \eqref{glpaper:app:eq:defUn}).

Let $V$ be a finite-dimensional ${k}$-vector space with linear
coordinates $y=(y_1,\ldots,y_d)$, taken over $\mathbb R$ in the
Archimedean case and over ${k}$ otherwise. Write $\delta_0$ for
the Dirac generalized function at the origin of $V$ with respect
to the coordinate Haar density. In the Archimedean case, for a
multi-index $\nu=(\nu_1,\ldots,\nu_d)\in\mathbb Z_{\ge0}^d$, put
\[
 |\nu|:=\sum_{a=1}^d\nu_a,\qquad
 \partial_y^\nu:=
 \prod_{a=1}^d\left(\frac{\partial}{\partial y_a}\right)^{\nu_a}.
\]
In the non-Archimedean case, only $\nu=0$ occurs, with $|\nu|=0$
and $\partial_y^0=\mathrm{id}$.

We apply the above notations for $N_{S,\mathbf n}$ and its three summands
in \eqref{glpaper:app:kron:normal}.
Choose coordinates $y_{IR},y_{IP},y_{RP}$
on
$ \operatorname{Ext}(\mathcal I_{\mathbf n},\mathcal R_{\mathbf n})$,
$ \operatorname{Ext}(\mathcal I_{\mathbf n},\mathcal P_{\mathbf n})$, and
$ \operatorname{Ext}(\mathcal R_{\mathbf n},\mathcal P_{\mathbf n})$, respectively.
Write $d_{IR},d_{IP},d_{RP}$ for the numbers
of these coordinates, respectively.
  Then $y=(y_{IR},y_{IP},y_{RP})$ is a system of
$d=d_{IR}+d_{IP}+d_{RP}$ coordinates on $N_{S,\mathbf n}$.
For $\nu\in\mathbb Z_{\ge0}^d$, write
$\nu=(\nu_{IR},\nu_{IP},\nu_{RP})$, where $ \nu_{IR}\in\mathbb Z_{\ge0}^{d_{IR}}$, $\nu_{IP}\in\mathbb Z_{\ge0}^{d_{IP}}$, and $\nu_{RP}\in\mathbb Z_{\ge0}^{d_{RP}}$,
and put
\[
 k_{I,\nu}:=|\nu_{IR}|+|\nu_{IP}|,\qquad
 k_{P,\nu}:=|\nu_{IP}|+|\nu_{RP}|.
\]
In the non-Archimedean case, $k_{I,0}=k_{P,0}=0$.

Since $\operatorname{res}_{\mathbf n,F_j}^{\eta_H}(T)$ is supported
on $\{0\}\times W_{\mathbf n}\times F_j$, the normal expansion of
\hyperref[sec:normal-coefficients]{Section~1.6} gives the unique finite
sum below (see \cite[proof of Lemma~3.1]{SunZhuArch} for this product form).
\begin{equation}\label{glpaper:app:eq:normal-expansion}
 \operatorname{res}_{\mathbf n,F_j}^{\eta_H}(T)
 =
 \sum_{\nu\in \mathbb{Z}_{\ge 0}^d} \partial_y^\nu\delta_0\otimes f_\nu,
 \qquad f_\nu\in\mathrm C^{-\xi}(W_{\mathbf n}\times F_j).
\end{equation}

\begin{chapterFourLemma}\label{glpaper:app:kron:normal-coefficients}
\label{glpaper:app:kron:normal-fourier}
\label{glpaper:app:normal:section3}
Every coefficient $f_\nu$ in \eqref{glpaper:app:eq:normal-expansion} belongs to
\[
 \mathrm C^{-\xi}_{\mathcal{F}_{\mathrm{Ev}}}\bigl(
 W_{\mathbf n}\times F_j;
 \operatorname{supp}T\cap(W_{\mathbf n}\times F_j),
 \operatorname{supp}\mathcal F_{\operatorname{Ev}}T
   \cap(W_{\mathbf n}\times F'_j)
 \bigr)
\]
and satisfies, for every $t\in{k}_+^\times$,
\begin{align}
 h_I(t)^*f_\nu
 &=\eta(t)^{p-i}|t|_{k}^{-(p-i)(2p-i)}t^{-k_{I,\nu}}f_\nu,
 \label{glpaper:app:eq:normal-R-scaling}\\
 h_P(t)^*f_\nu
 &=\eta(t)^{p-i}|t|_{k}^{-(p-i)(2p-i)}t^{-k_{P,\nu}}f_\nu.
 \label{glpaper:app:eq:normal-L-scaling}
\end{align}

\end{chapterFourLemma}
\begin{proof}
In view of Lemma~\ref{glpaper:app:kron:normal-descent}, the
uniqueness of the coefficients in \eqref{glpaper:app:eq:normal-expansion} shows
\[
 \operatorname{supp}f_\nu
 \subseteq\operatorname{supp}T\cap(W_{\mathbf n}\times F_j).
\]
Put \(\delta_j(h)=|\det(h|_{F_j})|_k\). By
\eqref{glpaper:app:eq:two-actions}, \(\delta_1(b,a)=|\det b/\det a|_k\)
and \(\delta_2=1\), so \(\eta'_j=\eta_H\delta_j^{-1}\) in
\eqref{glpaper:app:eq:FEveta}. In the supported pullback along
\(\Psi_{\mathbf n,F_j}\), the base submersion is independent of the
auxiliary variable and its fiber map is \(v\mapsto h\cdot v\).
Partial Fourier transform commutes with pullback along the base
submersion by the product test-space identification of
\hyperref[sec:schwartz-operations]{Section~1.4}. The change of variables
in \hyperref[sec:fourier-tools]{Section~1.9} gives
\[
 \mathcal F_{\operatorname{Ev}}\bigl(\Psi_{\mathbf n,F_j}^*T\bigr)
 =
 \delta_j(h)^{-1}\Psi_{\mathbf n,F'_j}^*
     \bigl(\mathcal F_{\operatorname{Ev}}T\bigr),
\]
where the dual fiber map is the action of \(h\) on \(F'_j\).
The submersion neighborhoods and cutoffs can be chosen in the base,
since the prescribed supports are products with the auxiliary space.
The identity therefore holds for the supported pullbacks.
Inserting \eqref{glpaper:app:eq:normal-descent}
on both sides gives the same factor in the group variable, since
\(\delta_j^{-1}(\eta'_j)^{-1}=\eta_H^{-1}\). Cancelling it gives
\begin{equation}\label{glpaper:app:eq:pullback-fourier}
 \operatorname{res}_{\mathbf n,F'_j}^{\eta'_j}
   (\mathcal F_{\operatorname{Ev}}T)
 =
 \mathcal F_{\operatorname{Ev}}\bigl(
   \operatorname{res}_{\mathbf n,F_j}^{\eta_H}(T)\bigr).
\end{equation}
Partial Fourier transform in the auxiliary variables commutes with
the normal expansion by \hyperref[sec:normal-coefficients]{Section~1.6}.
Thus
\[
 \mathcal F_{\operatorname{Ev}}\bigl(
   \operatorname{res}_{\mathbf n,F_j}^{\eta_H}(T)\bigr)
 =
 \sum_{\mu\in\mathbb Z_{\ge0}^d}
 \partial_y^\mu\delta_0\otimes\mathcal F_{\operatorname{Ev}}f_\mu,
\]
Applying the same support inclusion to $\mathcal F_{\operatorname{Ev}}T$
and using \eqref{glpaper:app:eq:pullback-fourier} and \eqref{glpaper:app:eq:normal-expansion},
we obtain
\[
 \operatorname{supp}\mathcal F_{\operatorname{Ev}}f_\nu
 \subseteq\operatorname{supp}\mathcal F_{\operatorname{Ev}}T
          \cap(W_{\mathbf n}\times F'_j).
\]

For $X\in\{I,P\}$ and $t\in{k}_+^\times$, it follows from
Lemma~\ref{glpaper:app:kron:normal-actions} that
\[
 h_X(t)^*(\partial_y^\nu\delta_0)
 =|t|_{k}^{(p-i)(2p-i)}t^{k_{X,\nu}}\partial_y^\nu\delta_0.
\]
Since $\operatorname{res}_{\mathbf n,F_j}^{\eta_H}(T)$ is
$\eta_H|_{H_0}$-equivariant, applying $h_X(t)^*$ to both sides of  \eqref{glpaper:app:eq:normal-expansion}
yields
\[
 |t|_{k}^{(p-i)(2p-i)}t^{k_{X,\nu}}h_X(t)^*f_\nu
 =\eta_H(h_X(t))^{-1}f_\nu
 =\eta(t)^{p-i}f_\nu.
\]
This proves \eqref{glpaper:app:eq:normal-R-scaling} and
\eqref{glpaper:app:eq:normal-L-scaling}.
\end{proof}

\chapterFourHeading{subsection}{D.3}{Proof of Theorem~\ref*{glpaper:app:normal:singular-vanishing}}
\label{paper:proof-D1}
\label{glpaper:app:normal:stratum-vanishing}
\label{glpaper:app:normal:main-proof}
\noindent\textit{Reduction to one stratum.}
Fix \(0\le i<p\) and \(s_\eta<p+1\).
Suppose that the space in \eqref{glpaper:app:normal:fixed-rank-vanishing}
is nonzero. In the ordering \eqref{glpaper:app:eq:Sk}, choose the
last stratum \(S^{(a)}\) for which some element \(T'\) of this space
has support meeting \((S^{(a)}\cap\Omega_i)\times F_j\). Fix such
a \(T'\). The support condition gives \(S^{(a)}=S_{i,r,s}\)
for some \(r,s\). Set
\[
 S:=S^{(a)},\quad
 \Omega_{i,a}:=\Omega_i\setminus (\cup_{\ell<a}S^{(\ell)}),\quad\text{and}\quad
\Omega^{(a)}_i:=\Omega_i\cap S^{(a)}=\Omega_{i,a}\cap S^{(a)}.
\] By Proposition~\ref{glpaper:app:kron:threepiece},
$\Omega_{i,a}$ is an $H$-invariant open subvariety of $\Omega_i$,
and $\Omega^{(a)}_i$ is closed in $\Omega_{i,a}$.

The restriction \(T=T'|_{\Omega_{i,a}\times F_j}\) is nonzero.
By the choice of \(a\), it is supported on
\(\Omega^{(a)}_i\times F_j\). Partial Fourier transform commutes
with restriction in the base, so its transform is supported on
\(\Omega^{(a)}_i\times F'_j\). Thus \(T\) would contradict the
following vanishing statement, which we now prove.
\begin{equation}\label{glpaper:app:eq:stratum-vanishing}
 \mathrm C^{-\xi}\bigl(
 \Omega_{i,a}\times F_j;
 \mathcal A_{i,j}\cap(\Omega^{(a)}_i\times F_j),
 \mathcal A'_{i,j}\cap(\Omega^{(a)}_i\times F'_j)
 \bigr)^{\eta_H}=0.
\end{equation}

\noindent\textit{The two support conditions.}
Let \(T\) be a nonzero element of the space in
\eqref{glpaper:app:eq:stratum-vanishing}.
For $\mathbf m\in S\cap\Omega_{i,a}$, fix a Kronecker decomposition
$\mathbf m=\mathcal I\oplus\mathcal R\oplus\mathcal P$.
Then we have the decompositions
\[
 {k}^{p\times1}=I_1\oplus R_1\oplus P_1=I_2\oplus R_2\oplus P_2.
\]
For $(u,v)\in F_j$, using ${k}^{1\times p}=({k}^{p\times1})^\vee$,
we write
\[
 u=u_I+u_R+u_P,\qquad v=v_I+v_R+v_P,
\]
where $u_X$ is the projection of $u$ onto $X_2$ and
$v_X:=v|_{X_j}\in X_j^\vee$ for $X\in\{I,R,P\}$.

Recall the open neighborhood $U_{\mathbf m}$ of $\mathbf m$ in
$S_{\mathbf m}$ defined in \eqref{glpaper:app:eq:defUn}. For $j=1,2$, define
$D_j^0\subseteq D_j\subseteq(U_{\mathbf m}\cap\Omega)\times F_j$
by
\[
\begin{aligned}
 D_1
 &:=\{(\mathbf n,u,v)\in(U_{\mathbf m}\cap\Omega)\times F_1:
       v|_{I_1}\ne0\},\\
 D_2
 &:=\{(\mathbf n,u,v)\in(U_{\mathbf m}\cap\Omega)\times F_2:
       u_P\ne0\},\\
 D_1^0
 &:=\{(\mathbf n,u,v)\in D_1:v|_{P_1}=0\},\\
 D_2^0
 &:=\{(\mathbf n,u,v)\in D_2:u_I=0\}.
\end{aligned}
\]
Then $D_j$ is open in $U_{\mathbf m}\times F_j$, and $D_j^0$
is a smooth $H_0$-invariant closed subvariety of $D_j$.

Fix $(\mathbf n,u,v)\in D_j$, with $\mathbf n=(C,B)$. For
$Z=(Z_1,Z_2)\in\Hom(\mathcal P_{\mathbf n},\mathcal I_{\mathbf n})$,
extend $Z_\ell:P_\ell\rightarrow I_\ell$ to an endomorphism of
$I_\ell\oplus R_\ell\oplus P_\ell$ by zero on $I_\ell\oplus R_\ell$
for $\ell=1,2$. Put
\[h_{cZ}:=(I_p+cZ_2,I_p+cZ_1)\] for $c\in{k}$.
Since $Z_2C=CZ_1$ and $Z_2B=BZ_1$, the element $h_{cZ}$ fixes
$\mathbf n$. As $Z_\ell^2=0$, the action in \eqref{glpaper:app:eq:two-actions}
takes the form
\begin{equation}\label{glpaper:app:eq:branch-shear-action}
 h_{cZ}\cdot(\mathbf n,u,v)
 =
 \begin{cases}
  \bigl(\mathbf n,u+cZ_2u_P,v_I+v_R+(v_P-cv_IZ_1)\bigr),&j=1,\\
  \bigl(\mathbf n,(u_I+cZ_2u_P)+u_R+u_P,v-cv_IZ_2\bigr),&j=2.
 \end{cases}
\end{equation}

\begin{chapterFourLemma}\label{glpaper:app:lem:hzdj0} There exists $Z'\in \Hom(\mathcal P_{\mathbf n},\mathcal I_{\mathbf n})$ such that $h_{Z'}\cdot(\mathbf n,u,v)\in D_j^0$.
\end{chapterFourLemma}
\begin{proof}
Taking $c=1$ in \eqref{glpaper:app:eq:branch-shear-action}, Lemma~\ref{glpaper:app:kron:evaluation} allows us to choose
$Z'$ such that $v_IZ'_1=v_P$ if $j=1$ and $Z'_2u_P=-u_I$ if $j=2$.
\end{proof}

By \eqref{glpaper:app:eq:defUn}, $U_{\mathbf m}\subseteq S_{\mathbf m}
\subseteq S^{(a)}=S_{i,r,s}$, and so we have
\[
 U_{\mathbf m}\cap\Omega
 =U_{\mathbf m}\cap\Omega_i
 =U_{\mathbf m}\cap\Omega_{i,a}.
\]

\begin{chapterFourLemma}\label{glpaper:app:kron:branch-tangent}
For $j=1,2$ and every $x\in D_j^0$, one has
\[
 T_x(U_{\mathbf m}\times F_j)
 \subseteq T_xD_j^0+(do_x)_1(T_1H),
\]
where $o_x:H\rightarrow\Omega_{i,a}\times F_j$ is the orbit map
$h\mapsto h\cdot x$.
\end{chapterFourLemma}

\begin{proof}
Consider the coordinate maps
\[
 q_1:D_1\rightarrow P_1^\vee,\
 (\mathbf n,u,v)\mapsto v_P,\quad
 q_2:D_2\rightarrow I_2,\
 (\mathbf n,u,v)\mapsto u_I.
\]
Since each $q_j$ is a coordinate projection and $D_j^0=q_j^{-1}(0)$,
we have the exact sequences
\[
\begin{aligned}
 0\rightarrow T_xD_1^0\rightarrow T_xD_1
 &\xrightarrow{(dq_1)_x} P_1^\vee\rightarrow 0
 &&(x\in D_1^0),\\
 0\rightarrow T_xD_2^0\rightarrow T_xD_2
 &\xrightarrow{(dq_2)_x} I_2\rightarrow 0
 &&(x\in D_2^0).
\end{aligned}
\]
Thus $(dq_j)_x$ identifies $T_xD_j/T_xD_j^0$ with $P_1^\vee$
for $j=1$ and with $I_2$ for $j=2$.

Write $x=(\mathbf n,u,v)\in D_j^0$. For
$Z=(Z_1,Z_2)\in\Hom(\mathcal P_{\mathbf n},\mathcal I_{\mathbf n})$ and $c\in {k}$,
set $\gamma_Z(c):=h_{cZ}\cdot x$.
By \eqref{glpaper:app:eq:branch-shear-action}, $\gamma_Z$ is a curve in
$D_j\cap(H\cdot x)$ through $x$. Lemma~\ref{glpaper:app:kron:evaluation}
shows that the map
\[
 \Hom(\mathcal P_{\mathbf n},\mathcal I_{\mathbf n})\ni Z
 \mapsto (dq_j)_x(\gamma_Z'(0))
\]
is onto $P_1^\vee$ for $j=1$ and onto $I_2$ for $j=2$.
Since $\ker((dq_j)_x)=T_xD_j^0$, every class in $T_xD_j/T_xD_j^0$
is represented by some $\gamma_Z'(0)\in T_x(H\cdot x)$.
This proves the asserted inclusion.
\end{proof}

Taking $D=D_j^0$ and $\chi=\eta_H$ in
Remark~\ref{glpaper:app:kron:restricted-submersion}, we obtain the restriction map
\[
 \operatorname{res}_{D_j^0}^{\eta_H}:
 \mathrm C^{-\xi}\bigl(
 \Omega_{i,a}\times F_j;(S\cap\Omega_{i,a})\times F_j
 \bigr)^{\eta_H}
 \rightarrow
 \mathrm C^{-\xi}\bigl(
 N_{S,\mathbf m}\times D_j^0;\{0\}\times D_j^0
 \bigr)^{\eta_H|_{H_0}}.
\]

\begin{chapterFourLemma}\label{glpaper:app:normal:branch-support}
For every $(\mathbf m,u,v)\in\operatorname{supp}T$, one has
$v\in\operatorname{row}\mathbf m$ if $j=1$ and
$u\in\operatorname{col}\mathbf m$ if $j=2$.
\end{chapterFourLemma}

\begin{proof}
Suppose that the assertion fails at
$(\mathbf m_0,u_0,v_0)\in\operatorname{supp}T$.
Choose the decomposition and the slice above with \(\mathbf m=\mathbf m_0\).
By Lemma~\ref{glpaper:app:kron:row-col-components}, the point lies in
\(D_j\). Its \(H\)-orbit is contained in \(\operatorname{supp}T\)
and meets \(D_j^0\) by Lemma~\ref{glpaper:app:lem:hzdj0}. Thus
$R:=\operatorname{res}_{D_j^0}^{\eta_H}(T)$ is nonzero, and
\eqref{glpaper:app:eq:suppPhiD} gives
\[
 \operatorname{supp}R
 =\{0\}\times(\operatorname{supp}T\cap D_j^0)
 \subseteq\{0\}\times(\mathcal A_{i,j}\cap D_j^0).
\]
For every $(\mathbf n,u,v)\in\mathcal A_{i,j}\cap D_j^0$,
Lemma~\ref{glpaper:app:kron:row-col-components} implies that $u_P=0$
if $j=1$ and $v|_{I_2}=0$ if $j=2$.

Fix $t\in{k}_+^\times$, and take $X=P$ for $j=1$ and $X=I$ for
$j=2$. By \eqref{glpaper:app:eq:two-actions}, the actions of $h_X(t)$ on $D_j^0$ are
\[
\begin{aligned}
 h_P(t):D_1^0&\rightarrow D_1^0,
 &(\mathbf n,u,v)&\mapsto(\mathbf n,u_I+u_R+t^{-1}u_P,v),\\
 h_I(t):D_2^0&\rightarrow D_2^0,
 &(\mathbf n,u,v)&\mapsto(\mathbf n,u,t^{-1}v_I+v_R+v_P),
\end{aligned}
\]
where $v_I=v|_{I_2}$ in the second line.

Let $N_X$ be the $t^{-1}$-eigenspace of $h_X(t)$ on
$N_{S,\mathbf m_0}$. In the decomposition \eqref{glpaper:app:kron:normal},
$h_P(t)$ acts trivially on
$\operatorname{Ext}(\mathcal I_{\mathbf m_0},\mathcal R_{\mathbf m_0})$,
and $h_I(t)$ acts trivially on
$\operatorname{Ext}(\mathcal R_{\mathbf m_0},\mathcal P_{\mathbf m_0})$.
In each case, $N_X$ is the sum of the other two summands and has
${k}$-dimension $(p-i)(2p-i)$ by Lemma~\ref{glpaper:app:kron:normal-actions}.

Put
\[
 V''=
 \begin{cases}
  N_P\oplus P_2,&j=1,\\
  N_I\oplus I_2^\vee,&j=2,
 \end{cases}
 \qquad
 M=\{x\in N_{S,\mathbf m_0}\times D_j^0:h_X(t)\cdot x=x\}.
\]
The above formulas identify $N_{S,\mathbf m_0}\times D_j^0$ with
$M\times V''$, with $h_X(t)$ acting by $t^{-1}$ on $V''$.
For every $(z,\mathbf n,u,v)\in\operatorname{supp}R$,
\eqref{glpaper:app:eq:suppPhiD} gives $z=0$ and
$(\mathbf n,u,v)\in\mathcal A_{i,j}\cap D_j^0$.
Hence $u_P=0$ if $j=1$ and $v_I=0$ if $j=2$ by
Lemma~\ref{glpaper:app:kron:row-col-components}. Thus
$\operatorname{supp}R\subseteq M\times\{0\}$.

Since $R\ne0$ and $h_X(t)^*R=\eta_H(h_X(t))^{-1}R$,
Lemma~\ref{glpaper:app:normal:vanishing-criterion} with $V'=\{0\}$ yields
\[
 |t|_{k}^{(p-i)s_\eta}
 =|\eta_H(h_X(t))|^{-1}
 \ge |t|_{k}^{\dim_{k} V''}
 \ge |t|_{k}^{(p-i)(2p-i)}.
\]
As $|t|_{k}>1$ and $p-i>0$, this implies
$s_\eta\ge 2p-i\ge p+1$, contrary to $s_\eta<p+1$.
\end{proof}

Since $T\ne0$, Lemma~\ref{glpaper:app:kron:normal-descent} allows us to choose
$\mathbf n\in S_{\mathbf m}$ such that
$\operatorname{res}_{\mathbf n,F_j}^{\eta_H}(T)\ne0$.
Take a nonzero coefficient $f_\nu$ in \eqref{glpaper:app:eq:normal-expansion}.
Applying Lemma~\ref{glpaper:app:kron:normal-coefficients} with
$W=\Omega_{i,a}$, so that $W_{\mathbf n}=U_{\mathbf n}\cap\Omega_{i,a}$,
we obtain
\[
 0\ne f_\nu\in\mathrm C^{-\xi}_{\mathcal{F}_{\mathrm{Ev}}}\bigl(
 W_{\mathbf n}\times F_j;
 \operatorname{supp}T\cap(W_{\mathbf n}\times F_j),
 \operatorname{supp}\mathcal F_{\operatorname{Ev}}T
   \cap(W_{\mathbf n}\times F'_j)
 \bigr).
\]

\medskip
\noindent\textit{The case $j=1$.}
For every $(\mathbf n',u,v)\in\operatorname{supp}f_\nu$, we have
$v_I=v|_{I_1}=0$ by Lemmas~\ref{glpaper:app:kron:normal-coefficients},
\ref{glpaper:app:normal:branch-support}, and~\ref{glpaper:app:kron:row-col-components}.
Write $u'=u'_I+u'_R+u'_P$ with $u'_X\in X_1$ for $X\in\{I,R,P\}$.
The pairing in \eqref{glpaper:eq:defEv} is the sum of the evaluation pairing
$(v_I,u'_I)\mapsto v_I(u'_I)$ and the pairing
\[
\begin{aligned}
 \beta:\;({k}^{p\times1}\times R_1^\vee\times P_1^\vee)
 \times(R_1\times P_1\times{k}^{1\times p})&\rightarrow{k},\\
 ((u,v_R,v_P),(u'_R,u'_P,v'))&\mapsto
 v'u+v_R(u'_R)+v_P(u'_P).
\end{aligned}
\]
Put $Y:=W_{\mathbf n}\times R_1\times P_1\times{k}^{1\times p}$.
The partial Fourier transform $\mathcal F_\beta$ in \hyperlink{paper.source.equation.2.6}{(2.6)}
leaves $(\mathbf n',v_I)$ unchanged. Hence
\[
 g_\nu:=\mathcal F_\beta f_\nu
 \in\mathrm C^{-\xi}(Y\times I_1^\vee;Y\times\{0\}).
\]

For each $\theta\in\mathrm D^{\varsigma}(Y)$, define
\[
 g_{\nu,\theta}\in\mathrm C^{-\xi}(I_1^\vee;\{0\}),\qquad
 \langle g_{\nu,\theta},\phi\rangle
 :=\langle g_\nu,\theta\otimes\phi\rangle
 \quad\bigl(\phi\in\mathrm D^{\varsigma}(I_1^\vee)\bigr).
\]
Let $\mathcal F$ denote the Fourier transform for the evaluation
pairing $I_1^\vee\times I_1\rightarrow{k}$. With product Haar measures
chosen as in $\mathcal F_{\operatorname{Ev}}$, the decomposition of
$\operatorname{Ev}$ above gives
\[
 \langle\mathcal F g_{\nu,\theta},\phi'\rangle
 =\langle\mathcal F_{\operatorname{Ev}}f_\nu,\theta\otimes\phi'\rangle
 \qquad\bigl(\phi'\in\mathrm D^{\varsigma}(I_1)\bigr).
\]
By \cite[the remark preceding Theorem~A]{SunZhuRigidity},
$\mathcal F g_{\nu,\theta}$ either vanishes or has support all of $I_1$.
Thus, if $\mathcal F_{\operatorname{Ev}}f_\nu$ vanishes on $O\times J$
for open $O\subseteq Y$ and nonempty open $J\subseteq I_1$, taking
$\theta$ supported in $O$ shows that it vanishes on $O\times I_1$.

Now fix $(\mathbf n',u',v')\in
\operatorname{supp}\mathcal F_{\operatorname{Ev}}f_\nu$ and write
$\mathbf n'=(C,B)$. The preceding observation implies that
\[
 (\mathbf n',u'+w,v')\in
 \operatorname{supp}\mathcal F_{\operatorname{Ev}}f_\nu
 \qquad(w\in I_1).
\]
By Lemma~\ref{glpaper:app:kron:normal-coefficients} and
\eqref{glpaper:app:eq:stratum-vanishing}, both points belong to $\mathcal A'_{i,1}$.
Subtracting its defining equations at $u'$ from those at $u'+w$, we obtain
\[
 v'Cw=v'Bw=0\qquad(w\in I_1).
\]
Since $CI_1+BI_1=I_2$, it follows that $v'|_{I_2}=0$.

\medskip
\noindent\textit{The case $j=2$.}
Here $F'_2=F_2$, $\eta'_2=\eta_H$, and
$\mathcal A'_{i,2}=\mathcal A_{i,2}$ is invariant under
$(\mathbf n',u,v)\mapsto(\mathbf n',-u,-v)$. Hence
\eqref{glpaper:app:eq:FEveta} and Fourier inversion imply that
$\mathcal F_{\operatorname{Ev}}T$ also belongs to the space in
\eqref{glpaper:app:eq:stratum-vanishing}. Applying
Lemma~\ref{glpaper:app:normal:branch-support} to both $T$ and
$\mathcal F_{\operatorname{Ev}}T$, and using
Lemmas~\ref{glpaper:app:kron:normal-coefficients}
and~\ref{glpaper:app:kron:row-col-components}, we obtain
\[
\begin{aligned}
 u_P&=0
 &&\text{for every }(\mathbf n',u,v)\in\operatorname{supp}f_\nu,\\
 u'_P&=0
 &&\text{for every }(\mathbf n',u',v')\in
       \operatorname{supp}\mathcal F_{\operatorname{Ev}}f_\nu.
\end{aligned}
\]

\noindent\textit{Comparison of the bounds.}
In each case one variable vanishes on the support of \(f_\nu\),
and a dual variable vanishes on the support of its Fourier
transform. To apply Lemma~\ref{glpaper:app:normal:vanishing-criterion},
put
\[
 (V',V'',X):=
 \begin{cases}
  (I_2,I_1^\vee,I),&j=1,\\
  (P_2^\vee,P_2,P),&j=2,
 \end{cases}
 \qquad
 M:=W_{\mathbf n}\times
 \prod_{\substack{A\in\{I,R,P\}\\ A\ne X}}(A_2\times A_j^\vee).
\]
Reordering the factors identifies $W_{\mathbf n}\times F_j$ with
$M\times V'\times V''$. By \eqref{glpaper:eq:defEv}, the Fourier variable
dual to $V'$ is $v'|_{I_2}$ for $j=1$ and $u'_P$ for $j=2$.
In each case, this variable is zero at every point of
$\operatorname{supp}\mathcal F_{\operatorname{Ev}}f_\nu$.
Fourier inversion in the other vector variables preserves this
support condition.

Choose a nondegenerate symmetric bilinear form $B'$ on $V'$ to
identify $V'$ with $(V')^\vee$, and let $\mathcal F_{B'}$ denote
the partial Fourier transform in the $V'$-factor as in \hyperlink{paper.source.equation.2.6}{(2.6)}.
The support conditions proved above now read
\[
 \operatorname{supp}f_\nu\subseteq M\times V'\times\{0\},
 \qquad
 \operatorname{supp}\mathcal F_{B'}f_\nu
 \subseteq M\times\{0\}\times V''.
\]

Fix $t\in{k}_+^\times$. By \eqref{glpaper:app:eq:two-actions} and
Lemma~\ref{glpaper:app:kron:normal-actions}, the action of $h_X(t)$ is
\[
 (b,z,w)\mapsto(b,tz,t^{-1}w)
 \qquad\bigl((b,z,w)\in M\times V'\times V''\bigr).
\]
Write $h_X(t)^*f_\nu=c f_\nu$. Since $f_\nu\ne0$,
Lemma~\ref{glpaper:app:normal:vanishing-criterion} gives
$|c|\ge |t|_{k}^{\dim_{k} V''}\ge1$.
On the other hand, \eqref{glpaper:app:eq:normal-R-scaling} for $X=I$ and
\eqref{glpaper:app:eq:normal-L-scaling} for $X=P$ imply that
\[
 |c|\le |\eta(t)|^{p-i}|t|_{k}^{-(p-i)(2p-i)}
      =|t|_{k}^{(p-i)(s_\eta-2p+i)}<1.
\]
The upper bound uses $k_{X,\nu}\ge0$ in the Archimedean case and
$k_{X,\nu}=0$ in the non-Archimedean case. The strict inequality
follows from $s_\eta<p+1\le 2p-i$ and $i<p$.
This contradiction proves \eqref{glpaper:app:eq:stratum-vanishing} and
completes the proof of Theorem~\ref{glpaper:app:normal:singular-vanishing}.

\clearpage
\endgroup

\clearpage
\thispagestyle{thesisopening}
\markboth{\refname}{}
\hypertarget{thesis.references}{}

\end{document}